\documentclass[a4paper]{article}

\usepackage[english]{babel}
\usepackage[utf8]{inputenc}
\usepackage{amsmath,amssymb,amsthm,mathrsfs}
\usepackage{enumitem}
\usepackage{MnSymbol}
\usepackage{sectsty}

\allsectionsfont{\large}
\usepackage[hidelinks]{hyperref}

\newtheorem{thm}{Theorem}[section]
\newtheorem{lem}[thm]{Lemma}
\theoremstyle{definition}
\newtheorem{eg}[thm]{Example}
\newtheorem{cor}[thm]{Corollary}
\newtheorem{rmk}[thm]{Remark}
\newtheorem{prop}[thm]{Proposition}
\newtheorem{Def}[thm]{Definition}
\newtheorem{Question}{Question}
\newtheorem*{Notation}{Notation}

\newtheorem*{Acknowledgement}{Acknowledgement}

\newtheorem*{AI declaration}{AI declaration}

\DeclareMathOperator{\Tr}{Tr}
\DeclareMathOperator{\Vol}{Vol}
\DeclareMathOperator{\Jac}{Jac}
\DeclareMathOperator{\dist}{dist}
\renewcommand{\Re}{\operatorname{Re}}

\DeclareMathOperator{\supp}{supp}
\DeclareMathOperator{\diag}{diag}
\DeclareMathOperator{\SO}{SO}
\DeclareMathOperator{\Div}{div}
\DeclareMathOperator{\grad}{grad}
\DeclareMathOperator{\ad}{ad}
\DeclareMathOperator{\Hess}{Hess}
\DeclareMathOperator{\Id}{Id}
\DeclareMathOperator{\PD}{PD}
\newcommand{\R}{\mathbb{R}}
\newcommand{\Z}{\mathbb{Z}}
\newcommand{\Lap}{\Delta}
\newcommand{\weakto}{\rightharpoonup}
\newcommand{\norm}[1]{\left\lVert#1\right\rVert}
\newcommand{\cf}{\textit{cf.}\ }

\title{Large mass $G_2$ and Calabi-Yau monopoles near a smooth calibrated submanifold}

\author{Yang Li}
\date{\today}

\begin{document}
	\maketitle

	\begin{abstract}
		
		Motivated by the Donaldson-Segal programme, we study large mass 
		$G_2$ monopoles (resp. Calabi-Yau monopoles) with structure group $SU(2)$  on asymptotically conical
		$G_2$ manifolds (resp. Calabi-Yau 3-folds). 
		We assume that
		the limiting calibrated current is $Q\Sigma$, where $\Sigma$ is a smooth
		embedded closed submanifold and $Q\geq1$. Under a topological assumption
		on the relative second Chern class, after suitable normal rescaling, either the fields on the normal fibres converge to a Fueter section of the
		framed charge-$Q$ monopole moduli bundle, or the rescaled energy measures
		determine a nontrivial centred multivalued harmonic
		self-dual 2-form (resp. 1-form).
		Both limits are taken with respect to a suitable choice of reference
		calibrated submanifold in the deformation family of $\Sigma$.
	\end{abstract}

	\section{Introduction}
	\label{sect:intro}

	The Donaldson-Segal programme relates gauge theory on manifolds with
	special holonomy to calibrated submanifolds \cite{DonaldsonSegal}. For large mass
	$G_2$ monopoles (resp. Calabi-Yau monopoles), curvature concentrates
	along closed coassociative (resp. special Lagrangian) integral currents, with
	3-dimensional monopoles appearing as transverse bubbles \cite{Li}.

	In this paper we are interested in the following question.

	\begin{Question}
		Assuming that the concentration locus is smooth, how do these monopole
		bubbles vary along this locus? For instance, are they governed by a Fueter section?
	\end{Question}

	Let $(M^n,\varphi)$ (resp. $(M^n,\omega,\Omega)$) be an asymptotically
	conical torsion-free $G_2$ manifold (resp. Calabi-Yau 3-fold), with
	$n=7$ (resp. $n=6$).
	For a smooth pair $(A,\Phi)$ consisting of a connection on an $SU(2)$
	bundle and an adjoint valued Higgs field, the $G_2$ monopole equation is
	\begin{equation}\label{eqn:G2monopole}
		F_A\wedge*\varphi=*\nabla_A\Phi,
	\end{equation}
	while the Calabi-Yau monopole equation is
	\begin{equation}\label{eqn:CYmonopole}
		\begin{cases}
			F_A\wedge\Re\Omega=*\nabla_A\Phi,\\
			F_A\wedge\omega^2=0.
		\end{cases}
	\end{equation}
	We set
	$\Theta=*\varphi$ (resp.  $\Re\Omega$).
	By the work of Fadel-Nagy-Oliveira
	\cite{FadelNagyOliveira}, a $G_2$ monopole  (resp. Calabi-Yau
	monopole) with finite intermediate energy $\int_M|\nabla_A\Phi|^2 d\Vol_M$
	and bounded curvature has finite mass
	$m=\lim_{x\to\infty}|\Phi(x)|$. If $|F_A|=O(r^{-2})$ and $m>0$,
	the fields approach a parallel Higgs field and a
	$U(1)$ connection on the asymptotic link, whose first Chern class
	is called the \emph{monopole class}. For each fixed $m$,
	\[
	|\nabla_A\Phi|=O_m(r^{1-n}),\qquad
	m-|\Phi|=O_m(r^{2-n}),
	\]
	while $[\Phi,F_A]$ and $[\Phi,\nabla_A\Phi]$ decay exponentially.

	We impose the above \emph{qualitative} hypotheses from the Main Setting of \cite{Li}.
	As $m\to\infty$, we fix the underlying topological rank 2 complex vector bundle
	$E\to M$ together with an asymptotic identification of $E$ with the pullback
	of $L\oplus L^{-1}$, where $L$ is a given line bundle over the link at infinity.
	In particular, the monopole class and the relative second Chern class stay fixed. The analytic problem is to establish enough uniform control
	for a good convergence theory.

	\begin{thm}\label{thm:large-mass-limit}
		\cite{Li}
		After passing to a subsequence, there is a compactly supported closed
		coassociative (resp. special Lagrangian) integral current $T$ of codimension three
		with mass measure $\norm{T }$ such that:
		\begin{enumerate}
			\item The curvature and Higgs energy measures converge weakly on $M$:
			\[
			\frac{|F_A|^2}{2\pi m} d\Vol_M\weakto\norm{T } ,\qquad
			\frac{|\nabla_A\Phi|^2}{2\pi m} d\Vol_M\weakto\norm{T }.
			\]
			\item There are $L^2$ harmonic 2-forms $\theta_m$ on $M$ such that
			\[
			-\frac{1}{2m}\Tr(\Phi F_A)+\theta_m\to f,\qquad
			\frac{|\Phi|^2-m^2}{2m}\to h
			\]
			strongly in $L^1_{\mathrm{loc}}$. The pair $(f,h)$ is a singular abelian
			$G_2$ (resp. Calabi-Yau) monopole satisfying distributionally on $M$ 
			\begin{equation}\label{eqn:abelian-monopole}
				\begin{cases}
					df=2\pi T,\\
					f\wedge*\varphi=*dh,
				\end{cases}
				\qquad\text{resp.}\qquad
				\begin{cases}
					df=2\pi T,\\
					f\wedge\Re\Omega=*dh,\\
					f\wedge\omega^2=0.
				\end{cases}
			\end{equation}
			The pair is smooth away from $\supp T$, and $f/(2\pi)$ has
			integral periods.
		\end{enumerate}
	\end{thm}

	Throughout this paper we assume that $T=Q[\![\Sigma_0]\!]$, where
	$Q\geq1$ and $\Sigma_0$ is a smooth embedded closed submanifold.
	Here $[\![\Sigma_0]\!]$ denotes the integration current over $\Sigma_0$.

	\begin{rmk}
		The singular abelian $G_2$ (resp. Calabi-Yau) monopole has a charge-$Q$
		Dirac singularity along $\Sigma_0$. In particular,
		\[
		h(x)=-\frac{Q}{2\dist(x,\Sigma_0)}+O(1),
		\]
		and $f$ has flux $2\pi Q$ through small linking spheres; see
		Lemma \ref{lem:bounded-reference}. Since
		$[f/(2\pi)]\in H^2(M\setminus\Sigma_0;\R)$ is integral, there is a line
		bundle $L\to M\setminus\Sigma_0$ with a connection with curvature $if$.
		Its degree on each linking sphere is $Q$.
	\end{rmk}

	\subsection{Fueter sections}
	\label{sect:fueter-sections}

	Consider charge-$Q$, mass-one solutions of the Bogomolny equation
	\[
	*_3F_a=\nabla_a\phi
	\]
	on $\R^3$, known as monopoles. A \emph{Dirac framing} identifies the monopole at infinity
	with the standard charge-$Q$ Dirac model,
	\[
	a=a_D+O(r^{-2}),\qquad
	\phi=\left(1-\frac{Q}{2r}\right)\diag(i,-i)+O(r^{-2}),
	\qquad r=|z|\to\infty.
	\]
	The \emph{framed monopole moduli space} $\mathcal M_Q$ is the quotient of the space
	of monopoles by gauge transformations that fix the framing at infinity.
	It is a hyperk\"ahler manifold of dimension $4Q$.
	Fixing the monopole centre at the origin and quotienting by the circle
	action changing the framing gives the \emph{centred monopole moduli space}
	$\mathcal N_Q$, a hyperk\"ahler manifold of dimension $4(Q-1)$
	\cite[Sections 2.7-2.8]{KottkeSinger}.
	Rotations of $\R^3$ act on both moduli spaces and rotate their complex
	structures, while the circle action on $\mathcal M_Q$ preserves its
	complex structures.

	The connection on $L$ induces a framing line bundle with connection over
	$S(N\Sigma_0)$; see Def. \ref{Def:monopole-framing}.
	The fibre of the \emph{framed monopole moduli bundle}
	$\underline{\mathcal M}_Q\to\Sigma_0$ at $x$ consists of framed
	gauge classes of mass-one, charge-$Q$ monopoles on $N_x\Sigma_0$, with
	their asymptotic Dirac line bundles identified with the framing line
	bundle over $S(N_x\Sigma_0)$.
	The normal bundle connection and the framing connection induce the
	covariant derivative $\nabla\sigma$ for sections of
	$\underline{\mathcal M}_Q$.
	Likewise one can define the \emph{centred monopole moduli bundle}
	$\underline{\mathcal N}_Q\to\Sigma_0$, associated to the oriented
	orthonormal frame bundle of $N\Sigma_0$.

	A section $\sigma$ of $\underline{\mathcal M}_Q$ is a \emph{Fueter section} if it
	satisfies the associated nonlinear Dirac equation.
	In compatible local tangent and normal frames, with
	$I_1,I_2,I_3$ the hyperk\"ahler complex structures, this equation is
	\begin{equation}\label{eqn:fueter-equation}
	    \begin{cases}
	        \sum_{j=1}^3 I_j\nabla_j\sigma=0,
	        &\text{Calabi-Yau case},\\
	        \nabla_0\sigma=\sum_{j=1}^3 I_j\nabla_j\sigma,
	        &G_2\text{ case}.
	    \end{cases}
	\end{equation}
	Here $\nabla_i=\nabla_{e_i}$, with tangent frame $(e_0,e_1,e_2,e_3)$
	in the $G_2$ case and $(e_1,e_2,e_3)$ in the Calabi-Yau case.
	The equation is independent of the compatible local frames. By a formal calculation,
	the Fueter equation can be viewed as a leading order compatibility condition for gluing
	a family of framed monopoles along normal fibres into a background $G_2$ (resp. Calabi-Yau) monopole
	\cite[Section 6.3]{DonaldsonSegal}.

	Write $\mathcal A_Q(N\Sigma_0)$ for the bundle of unordered $Q$-tuples
	of normal vectors, allowing the points to collide.
	Contraction with $\varphi$ (resp. $\omega$) identifies $N\Sigma_0$
	with $\Lambda^2_+T^*\Sigma_0$ (resp. $T^*\Sigma_0$).
	Thus a section of $\mathcal A_Q(N\Sigma_0)$ can be viewed as a
	multivalued self-dual 2-form (resp. 1-form). It is \emph{harmonic}
	if it is closed (resp. closed and coclosed), and \emph{centred} if
	$\sum_{j=1}^Q V_j=0$ for the corresponding normal vectors.


	\subsection{Main results}
	\label{sect:main-results}

	By McLean's theorem \cite{McLean}, nearby calibrated deformations
	$\Sigma_a$ of $\Sigma_0$ are smoothly parametrized by Jacobi fields
	$a$ on $\Sigma_0$, identified with harmonic self-dual $2$-forms
	(resp. $1$-forms), with $a=0$ corresponding to $\Sigma_0$.
	Choose a small ball $0\in\mathcal U$ properly contained inside
	the parameter space of deformations.
	Fix a smooth ambient isotopy, supported in a fixed compact set,
	taking $\Sigma_0$ to $\Sigma_a$, and use it to transport $L$ to
	$M\setminus\Sigma_a$. Pull $N\Sigma_a$ back to $\Sigma_0$ using
	the isotopy, and identify it with $N\Sigma_0$ by a smooth family of
	orientation-preserving bundle isometries.
	There is a singular abelian solution $(f^a,h^a)$ for (\ref{eqn:abelian-monopole}) with distributional source
	$T=Q[\![\Sigma_a]\!]$, satisfying $f^a= O(r^{-2})$ at infinity.
	These choices also identify
	the framed monopole moduli bundles over $\Sigma_a$ with those over
	$\Sigma_0$; all identifications are the identity at $a=0$.

	Choose $r_0>0$ small enough that
	$T_{2r_0}(\Sigma_a)=\{\dist(\cdot,\Sigma_a)<2r_0\}$ is a tubular
	neighbourhood for every small $a$.
	To measure the displacement of the monopole cores from $\Sigma_a$, we use the
	nonnegative measure $\mu_\kappa$ obtained from the Laplacian of a
	smooth convex regularisation of $|\Phi|$. It has the same total mass
	and weak limit as $m^{-1}|\nabla_A\Phi|^2 d\Vol_M$, and is negligible in the region where $(A,\Phi)$ is approximately abelian (see
	Section \ref{sect:regularising-higgs-norm}).
	Define the normalised $L^2$ displacement quantity
	\begin{equation}\label{eqn:displacement}
		D_a^2=1+m^2\int_M
		\min\{\dist(\cdot,\Sigma_a)^2,r_0^2\} d\mu_\kappa.
	\end{equation}
	Choose a minimizer $a_m$ of $D_a^2$ over $\overline{\mathcal U}$ and
	write $\Sigma=\Sigma_{a_m}$ and $D=D_{a_m}$.
	For large $m$ the minimizer lies in $\mathcal U$ and $a_m\to0$;
	see Lemma \ref{lem:reference-selection}.

	Let $L\to M\setminus\Sigma_0$ be the line bundle corresponding to the singular abelian solution (\cf   
 Section \ref{sect:existence-local-behaviour}). We denote by $C_{\mathrm{top}}(0)$ the relative second
	Chern class comparing the original bundle $E$ with $L\oplus L^{-1}$, paired with $[\varphi]$ (resp. $[\omega]$),
	using the identification at infinity supplied by the asymptotic $U(1)$ reduction; see Section \ref{sect:relative-energy-chern-class}. Our main result is that under the topological condition $C_{\mathrm{top}}(0)=0$, we can \emph{either extract a $W^{1,2}$ Fueter section of $\underline{\mathcal M}_Q$, or a multivalued Jacobi field} along $\Sigma_0$ which captures the behaviour of the transverse monopole bubbles.

	\begin{Notation}
		For a configuration $(A,\Phi)$ and a monopole $(a,\phi)$ on a
		normal ball $B_R\subset\R^3$, define the gauge invariant $C^k(B_R)$-distance by
		\[
		d_{C^k(B_R)}\bigl((A,\Phi),(a,\phi)\bigr)
		=\inf_g\norm{g\cdot(A,\Phi)-(a,\phi)}_{C^k(B_R)}.
		\]
		Here $g$ ranges over smooth $SU(2)$-bundle
		isomorphisms. In the $C^k$ norm, 
		all covariant derivatives are computed with respect to  $a$. 
	\end{Notation}
	

	\begin{thm}\label{thm:convergence-alternative}
		Assume either $D^2=O(m)$ with $C_{\mathrm{top}}(0)=0$,
		or $D^2/m\to\infty$. With respect to the minimizing reference submanifold
		$\Sigma=\Sigma_{a_m}$ and the fixed bundle identifications above,
		after passing to a subsequence we have the following dichotomy:

		\begin{enumerate}

			\item If $D$ stays bounded, there is a \emph{$W^{1,2}$ Fueter section}
			$\sigma$ of the framed monopole moduli bundle $\underline{\mathcal M}_Q$.
			Write $(\tilde{A}_x,\tilde{\Phi}_x)$ for the normal fibre restrictions after the
			dilation $z=my$ and normalization $\Phi\mapsto\Phi/m$, and let $(a_x,\phi_x)$ represent $\sigma(x)$. For every fixed
			normal radius $R>0$, integer $k\geq0$ and $\delta>0$,
			\[
			\Vol_{\Sigma_0}\!\left\{x:
			d_{C^k(B_R)}\!\left((\tilde{A}_x,\tilde{\Phi}_x),
			(a_x,\phi_x)\right)>\delta\right\}
			\to0.
			\]
			Moreover, 
			there are framing identifications $\iota_x$, for which the framed configurations
			converge in measure on $\Sigma_0$ to $\sigma$ for the distance
			(\ref{eqn:framed-configuration-distance}).
			
			Restrict the measures $m^{-1}|F_A|^2 d\Vol_M$ and
			$m^{-1}|\nabla_A\Phi|^2 d\Vol_M$ to $T_{r_0}(\Sigma)$ and push
			them forward by $y\mapsto my$. Write  $e_m^F,e_m^\Phi$ for their
			densities with respect to $ d\Vol_{\Sigma_0} dz$, which we extend  by
			zero outside $\{|z|<mr_0\}$. Then 
			\[
			e_m^F\to |F_{a_x}|^2,\qquad
			e_m^\Phi\to |\nabla_{a_x}\phi_x|^2
			\quad\text{\emph{strongly in }}L^1(N\Sigma_0).
			\]

			\item If $D\to\infty$, there is a \emph{nontrivial centred multivalued
				harmonic self-dual 2-form (resp. 1-form)}, with corresponding
			normal section $V\in W^{1,2}(\Sigma_0,\mathcal A_Q(N\Sigma_0))$ satisfying
			\[
			2\pi\int_{\Sigma_0}\sum_{j=1}^Q|V_j|^2 d\Vol_{\Sigma_0}=1.
			\]
			The energy density  measures $\frac{1}{2\pi m}|F_A|^2 d\Vol_M$ and
			$\frac{1}{2\pi m}|\nabla_A\Phi|^2 d\Vol_M$, restricted to
			$T_{r_0}(\Sigma)$ and pushed forward by $y\mapsto my/D$,
			both \emph{converge weakly} on $N\Sigma_0$ to the measure
			$d\Vol_{\Sigma_0}(x)\sum_{j=1}^Q\delta_{V_j(x)}$.
		\end{enumerate}

	\end{thm}

	\begin{rmk}\label{rmk:charge-one}
	The $\SO(3)$-equivariant projection $p:\mathcal M_Q\to\mathcal N_Q$
	is a Riemannian submersion whose differential intertwines the complex
	structures; see Section \ref{sect:monopoles-r3}.
	Thus we have a natural bundle projection map
	$\underline{\mathcal M}_Q\to\underline{\mathcal N}_Q$,
	which induces a $W^{1,2}$ Fueter section $p(\sigma)$ in case 1 of
	Thm. \ref{thm:convergence-alternative}.

		When $Q=1$, case~\textup{(2)} of Thm. \ref{thm:convergence-alternative} is impossible, so
		$D$ stays bounded and
		Thm. \ref{thm:exterior-convergence} requires no extra hypothesis on $D$.
		The centred Fueter limit is unique, since
		$\mathcal N_1$ consists of a single point.
	\end{rmk}

	\begin{thm}\label{thm:exterior-convergence}
		Assume $C_{\mathrm{top}}(0)=0$ and $D^2/m=O(1)$. After passing to a
		subsequence and choosing local gauges, the following convergence
		holds in $C^\infty_{\mathrm{loc}}(M\setminus\Sigma_0)$:
		\[
		A\to A_\infty,\qquad
		\Phi/m\to\tau,\qquad
		|\Phi|-m\to h.
		\]
		Here $A_\infty$ is a reducible connection on $L\oplus L^{-1}$,
		$\tau$ is its unit length parallel adjoint valued section, and
		$F_{A_\infty}=\tau f$, where $(f,h)$ satisfies
		(\ref{eqn:abelian-monopole}) with $T=Q[\![\Sigma_0]\!]$.
	\end{thm}


	\begin{rmk}\label{rmk:exterior-convergence}
		Without $C_{\mathrm{top}}(0)=0$, the bound $D^2/m=O(1)$ still implies
		smooth convergence away from a possible subset of codimension four
		in $M\setminus\Sigma_0$; see Cor. \ref{cor:exterior-regularity}.
		If $D^2/m\to\infty$, then conclusion \textup{(2)} in
		Thm. \ref{thm:convergence-alternative} holds without the
		$C_{\mathrm{top}}(0)=0$ assumption; see Prop. \ref{prop:signed-jacobi-bound}.
	\end{rmk}

	\begin{eg}(Symmetric monopoles) \label{eg:oliveira-examples}
		Oliveira's families on the Bryant-Salamon manifold
		$\Lambda^2_-(S^4)$ \cite{OliveiraG2} and $T^*S^3$ with the
		Stenzel metric \cite{OliveiraCY} illustrate the
		$Q=1$ limiting picture. The zero section is coassociative
		(resp. special Lagrangian), and the limiting calibrated current has
		multiplicity one along it. Dilation by $m$ in its normal fibres,
		together with the normalization $\Phi\mapsto\Phi/m$, gives
		convergence to the charge-one BPS monopole on the normal fibres.
		Away from the zero section, the fields converge smoothly to a singular abelian solution
		after subtracting the mass from the Higgs field.
	\end{eg}

	\begin{rmk}\label{rmk:gauge-limits}
		(Related literature) The broader question is to understand the relation between limits of
		gauge fields and minimal submanifolds. For the analogous problem of the \emph{abelian Higgs equation},
		Pigati-Stern \cite{PigatiStern} showed how to extract stationary integral varifolds of
		codimension two from critical points with bounded energy, and in the case of minimizers, 
		Parise-Pigati-Stern \cite{ParisePigatiSternAbelian} proved the $\Gamma$-convergence to
		the mass functional on integral cycles in the class dual to the first
		Chern class.

		The more refined problem concerns global minimizers whose energy concentrates
		along a smooth minimal submanifold with multiplicity $Q$ \cite{LiOrriolsVortices}. After choosing suitable 
		nearby reference submanifolds and rescaling the normal fibres, either
		the fields converge to a section of the charge-$Q$ vortex moduli bundle
		minimizing an effective functional, or the normalized energy measures
		determine a nontrivial centred $Q$-valued Jacobi field.

		In the nonabelian setting, Parise-Pigati-Stern
		\cite{ParisePigatiStern} proved a $\Gamma$-convergence result for the rescaled $SU(2)$ Yang-Mills-Higgs energy
		in a boundary value problem. For $G_2$ and Calabi-Yau monopoles, the main known convergence result is Thm. \ref{thm:large-mass-limit}, and subsequently  
		Fadel-Oliveira \cite{FadelOliveiraCalibrated} related the concentration along
		calibrated submanifolds to the zero locus  of the Higgs field, in analogy with their previous works on 3-dimensional monopoles.

	\end{rmk}

	\subsection{Outline of the proof}

	
	We discuss some core ideas in the paper.
	
	\begin{enumerate}
		\item 
		
		\emph{Choose the reference submanifold.}

		To detect the fine scale information of the monopole bubbles, we need
		to accurately capture the average location of their centres. As in
		the companion paper \cite{LiOrriolsVortices}, we achieve this by choosing a reference
		submanifold $\Sigma_a$ from the deformation family of the calibrated
		submanifold $\Sigma_0$. This plays a role similar to the centre manifold
		in Almgren's regularity theory of minimal surfaces. We choose $\Sigma_a$
		by minimizing a normalised $L^2$ distance quantity $D_a^2$ over this family.
		The minimizing choice makes the multivalued harmonic limit centred.


		\item \emph{Reverse Poincar\'e inequality.}

		As in \cite{LiOrriolsVortices}, we wish to bound the (renormalised)
		horizontal energy $\mathcal E^t$ in terms of the $L^2$ displacement quantity $D=D_a$:
		\[
		\mathcal E^t\leq CD^2.
		\]
		This crucial bound is useful for controlling the horizontal variation of the monopole bubbles, after rescaling the monopole core size to order one. It is significantly stronger than the energy identity proved in \cite{Li}.


		The basic strategy is an \emph{improvement of the Bogomolny trick}.
		The key difficulty is that 	unlike the vortices on $\mathbb C$, the curvature of a monopole on $\R^3$ has a
		Coulomb tail of order $|z|^{-2}$, which disperses the energy away from the monopole core region. Instead, we consider a \emph{regularised} version of the Higgs field, and control the normal flux by comparing with Chern numbers. This leads to a somewhat coarse estimate 
		 $\mathcal E^t\leq C(D^2+m)$, and as a byproduct, the energy on fixed regions bounded away from $\Sigma_0$ is bounded by 
		$O(1+D^2/m)$.

	Further improvement for $D^2\ll m$ is considerably more delicate. However, in this case the uniform $L^2$-curvature bound away from $\Sigma$ allows us to take a $C^\infty_{loc}$ limit on $M\setminus \Sigma_0$ (modulo a possible codimension four subset), to obtain a singular abelian solution, and in particular to make sense of the relative Chern integral $C_{\text{top}}$. We shall \emph{assume $C_{\text{top}}=0$}, which holds in particular if the prescribed identification near infinity in $M$ extends to an isomorphism $E|_{M\setminus\Sigma_0}\cong L\oplus L^{-1}$. This leads to a \emph{relative Chern-Weil formula}. To fully exploit the \emph{cancellation effect}, we subtract off the singular abelian solution from the curvature and Higgs field, and then the proof of the reverse Poincar\'e inequality crucially hinges on a number of algebraic identities involving \emph{completing  the squares}. The same proof controls a number of extra terms such as the excess energy on the normal fibres.



		\item \emph{Extracting $Q$-valued harmonic section.}  
		
		We consider the case $D\to +\infty$ as $m\to +\infty$. As in the abelian Higgs paper \cite{LiOrriolsVortices}, a key idea is to replace the energy density by a \emph{closed current} $(2\pi)^{-1}d\langle\Phi_\kappa,F_A\rangle$, which is more localised to the monopole core region, and satisfies an a priori BV estimate that gives good precompactness properties. Upon rescaling normal distances by $m/D$, the monopole core regions on the normal fibres shrink to points, so we get a $Q$-valued section $V$ of $N\Sigma_0\to \Sigma_0$ recording the limiting position of the monopole centres. The closedness of the current can be interpreted as a \emph{continuity equation}, and upon passing to the limit, this proves that $V\in W^{1,2}$, with an \emph{essentially sharp upper bound} on $\int_{\Sigma_0} |\nabla V|^2$. Combined with some strong $L^2$-convergence statement, one can show that $V$ has non-positive Jacobi energy (\cf the second variation formula for area under $Q$-valued deformation $V$). But the $Q$-valued Weitzenb\"ock formula implies that the Jacobi energy is non-negative, with equality iff $V$ is harmonic, hence $V$ must be a $Q$-valued Jacobi field (Section \ref{sect:harmonic-limit}).





		\item \emph{Extracting the Fueter equation.}

				When $D$ is bounded, we rescale by $y=z/m$ and normalize the Higgs field by $m$. By the energy identity in \cite{Li}, on most of the normal fibres, the restriction of $(A,\Phi)$ is well \emph{approximated by charge-$Q$ monopoles} on $\R^3$. Using radial parallel transport, we can also construct some \emph{framing data} on the annulus region in the normal fibres, and compare it to the Dirac framing coming from the local singularity of the abelian solution on $L\to  M\setminus \Sigma$. Crucially, the bounds from the reverse Poincar\'e inequality provide enough control on the horizontal variation of the fibrewise monopoles, to extract a $W^{1,2}$ section $\sigma$ of 	$\underline{\mathcal M}_Q$ as a limit. Here to get around the problem of gauge fixing, we take a detour by considering certain gauge invariant distance functions, which reduces the convergence problem to scalar valued functions. The $G_2$ (resp. Calabi-Yau) monopole equation then gives the Fueter
				equation for $\sigma$ after passing to the weak limit (Section \ref{sect:fueter-limit}).



		
		
	\end{enumerate}

	\begin{Acknowledgement}
The author  is supported by the Royal Society URF. He would like to thank G. Orriols, Y. Zhang and S. Esfahani for collaborations on related projects, and D. Fadel and G. Oliveira for their interest.
	\end{Acknowledgement}

	\begin{AI declaration}
The authors used Codex Astra for discussions, writing up some details, and editing the paper. This project is conceived as part of a bigger programme  to extract multivalued harmonic normal sections along minimal surfaces from limits of gauge theoretic equations, building on the previous works on the large mass limit for $G_2$ (resp. CY) monopoles \cite{Li}, the compactness problem for Fueter sections \cite{LiOrriols}\cite{EsfahaniLi}, and  the abelian Higgs  companion project \cite{LiOrriolsVortices}. The idea of reference submanifold, reverse Poincar\'e inequality,  Jacobian energy, continuity equation via closed current, and taking $W^{1,2}$-limits via the gauge invariant distance function, were discovered first in the abelian Higgs project. 
The idea to look for a regularisation,  the Bogomolny bound, and the Chern class invariant, are due to the author, but the AI made a substantial contribution in finding a number of algebraic identities that lie at the core of the reverse Poincar\'e inequality which is arguably the most difficult part of the project.

	\end{AI declaration}

	\section{Background}
	\label{sect:background}
	
	We recall some differential identities and energy estimates for $G_2$ (resp. Calabi-Yau) monopoles, introduce a regularisation
	of the Higgs norm, and review harmonic forms on the asymptotically conical end.
	We then discuss the moduli space for monopoles on $\R^3$, including
	clustering behaviour, the $L^2$ metric, estimates for infinitesimal rotations,
	and comparison with framed configurations on finite balls.

	\begin{Notation}
		We use the inner prodcut $\langle a,b\rangle=-\frac{1}{2}\Tr(ab)$ on $\mathfrak{su}(2)$. Thus
	a mass-one charge-$Q$ monopole on $\R^3$ has
		$\int_{\R^3}|F|^2 d z=\int_{\R^3}|\nabla\Phi|^2 d z=2\pi Q$.

		We use the analyst's convention
		$\Lap=\Div\grad$ on functions.
		We view differential forms as currents by integration against
		test forms of complementary degree.
		When the connection is clear, we write $F=F_A$ and $\nabla=\nabla_A$.
		
		We suppress sequential indices in uniform estimates and use them in
		compactness arguments when needed to distinguish a sequence from its limit.
	\end{Notation}

	\subsection{Differential identities and the intermediate energy}
	\label{sect:intermediate-energy}

	The $G_2$ and Calabi-Yau monopole equations imply the Yang-Mills-Higgs equations
	\begin{equation}\label{eqn:yang-mills-higgs-equations}
		\begin{cases}
			\nabla_A^*\nabla_A\Phi=0,\\
			d_A^*F_A=[\nabla_A\Phi,\Phi].
		\end{cases}
	\end{equation}
	See \cite[Lem. 2.1]{Li} and \cite[Lem. 2.7]{FadelNagyOliveira}.
	In particular $|\Phi|\leq m$, and
	\begin{equation}\label{eqn:higgs-norm-squared-poisson}
		\Lap\frac{|\Phi|^2-m^2}{2m}
		=\frac{|\nabla_A\Phi|^2}{m}.
	\end{equation}

	Let $Y$ be the link at infinity, with its boundary orientation.
	For each fixed $m$, the fields converge modulo gauge as $r\to\infty$
	to a connection on $Y$ and a nontrivial Higgs field parallel for this
	connection \cite[Main Thm. 2]{FadelNagyOliveira}; see also \cite[Section 1.2]{Li}.
	The parallel Higgs field determines the asymptotic $U(1)$ reduction;
	the associated line bundle has first Chern class
	$\beta\in H^2(Y;\Z)$, the monopole class.
	With our curvature convention, the real curvature of the induced
	line connection divided by $2\pi$ represents $\beta$ in de Rham cohomology.
	
	The \emph{intermediate energy} is determined by the mass and the
	monopole class \cite[Sections 1.2 and 2.2]{Li}:
	\begin{equation}\label{eqn:intermediate-energy-class}
		\int_M|\nabla_A\Phi|^2 d\Vol_M
		=2\pi m\langle\beta\cup[\Theta|_Y],[Y]\rangle.
	\end{equation}
	This follows by integrating
	$d\langle\Phi,F_A\rangle\wedge\Theta=|\nabla_A\Phi|^2 d\Vol_M$
	and applying Stokes theorem at infinity.
	
	The homology class of the limiting calibrated current is Poincar\'e dual
	to the image of $\beta$ under the connecting map
	$H^2(Y)\to H_c^3(M)$ \cite[Thm. 1.12]{Li}. Since this current is
	$Q[\![\Sigma]\!]$ and $\Theta|_\Sigma=d\Vol_\Sigma$, its calibration
	pairing is
	\[
	\langle\beta\cup[\Theta|_Y],[Y]\rangle
	=Q\int_\Sigma\Theta=Q\Vol(\Sigma).
	\]
	Combining the holonomy decomposition of 2-forms with
	(\ref{eqn:G2monopole}) (resp. (\ref{eqn:CYmonopole})) gives
	\begin{equation}\label{eqn:chern-energy-identity}
		(|F_A|^2-|\nabla_A\Phi|^2) d\Vol_M
		=\begin{cases}
			\frac{1}{2}\Tr(F_A\wedge F_A)\wedge\varphi,
			&G_2\text{ case},\\
			\frac{1}{2}\Tr(F_A\wedge F_A)\wedge\omega,
			&\text{Calabi-Yau case}.
		\end{cases}
	\end{equation}

	\begin{prop}\label{prop:background-energy}
		\cite[Lem. 2.3 and Section 2.3]{Li}
		For every fixed compact domain $K\subset M$ there is a constant $C_K$,
		independent of $m$, such that
		\begin{equation}\label{eqn:curvature-energy-on-compact-sets}
			\int_K|F_A|^2 d\Vol_M\leq 2\pi mQ\Vol(\Sigma)+C_K.
		\end{equation}
		Moreover $\norm{m-|\Phi|}_{L^1(K)}\leq C_K$.
	\end{prop}

	\begin{lem}\label{lem:mass-independent-regularity}
		\cite[Thm. C.4]{FadelOliveiraCalibrated}
		For smooth solutions of (\ref{eqn:yang-mills-higgs-equations}) on sufficiently
		small balls, there is a constant $\varepsilon_0>0$ such that
		\[
		r^{4-n}\int_{B_r(x)}(|F_A|^2+|\nabla_A\Phi|^2) d\Vol_M
		<\varepsilon_0
		\]
		implies, for every $j\geq0$,
		\[
		\sup_{B_{r/8}(x)}
		(|\nabla_A^jF_A|^2+|\nabla_A^{j+1}\Phi|^2)
		\leq C_j r^{-n-2j}
		\int_{B_r(x)}(|F_A|^2+|\nabla_A\Phi|^2) d\Vol_M.
		\]
		The constants depend on the local geometry and are
		independent of the size of $\Phi$.
	\end{lem}
	
	\begin{proof}
		Apply Yang--Mills $\varepsilon$-regularity
		\cite[Lem. 3.1]{Nakajima} and elliptic regularity in Coulomb gauges
		\cite[Thm. 1.3]{Uhlenbeck} to the connection $A+\Phi\,dt$ on
		$B_r(x)\times(-r,r)$, whose curvature is
		$F_A+\nabla_A\Phi\wedge dt$. Note that we do not need any a priori bound on $|\Phi|$.
	\end{proof}


	\subsubsection{Regularising the Higgs norm}
	\label{sect:regularising-higgs-norm}

	For a monopole of positive charge on $\R^3$, the curvature satisfies
	$|F_A|=O(r^{-2})$ as $r\to\infty$, with a Coulomb tail. Its second moment $\int_{\R^3}|z|^2|F_A|^2 d z$ is therefore
	infinite: the integral over $B_R$ grows linearly with $R$.
	Instead, we will replace the energy density by the Laplacian of a regularised Higgs norm, which is more localised near the monopole cores.
	The resulting measure is nonnegative and vanishes on the Dirac
	model where $|\Phi|\geq m/2$, hence outside a ball of radius $O(m^{-1})$.

	Fix a smooth nondecreasing convex function $\kappa:[0,\infty)\to\R$,
	equal to a constant plus a positive multiple of $s^2$ on $[0,\frac{1}{4}]$, such that
	\[
	\kappa(s)=s\quad\text{for }s\geq\frac{1}{2},\qquad
	s\leq\kappa'(s)\leq1\quad\text{for }0\leq s\leq1.
	\]
	We set
	\[
	h_\kappa=m\bigl(\kappa(|\Phi|/m)-1\bigr),\qquad
	d\mu_\kappa=\Lap h_\kappa d\Vol_M.
	\]
	Thus $h_\kappa=|\Phi|-m$ where $|\Phi|\geq m/2$.
	Let
	\[
	\Phi_\kappa=\kappa'(|\Phi|/m)\frac{\Phi}{|\Phi|},
	\]
	where $\Phi_\kappa$ extends smoothly by zero at $\Phi=0$.
	For any fixed $x\in M$, the function $v\mapsto m\kappa(|v|/m)$ on
	the Euclidean space $(\ad E)_x$ is smooth and convex,
	since $\kappa$ is quadratic near zero, nondecreasing and convex.
	Its gradient at $v=\Phi(x)$ is $\Phi_\kappa(x)$, so
	\[
	dh_\kappa=\langle\Phi_\kappa,\nabla_A\Phi\rangle.
	\]
	Its Hessian defines a nonnegative bilinear form on $(\ad E)_x$:
	\begin{equation}\label{eqn:kappa-hessian-form}
		\langle X,Y\rangle_\kappa
		=\left.\Hess_v\bigl(m\kappa(|v|/m)\bigr)
		\right|_{v=\Phi(x)}(X,Y),
		\qquad X,Y\in(\ad E)_x.
	\end{equation}
	We write $|X|_\kappa^2=\langle X,X\rangle_\kappa$.
	For $\Phi\ne0$, its eigenvalues are
	\[
	\frac{\kappa''(|\Phi|/m)}{m}\quad\text{on }\R\Phi,
	\qquad
	\frac{\kappa'(|\Phi|/m)}{|\Phi|}\quad\text{on }\Phi^\perp
	\subset(\ad E)_x.
	\]
	At $\Phi=0$ the form is $m^{-1}\kappa''(0)\langle X,Y\rangle$.
	This bilinear form is nonnegative and bounded above by $C/m$ times the
	ordinary inner product.
	Since $\nabla_A^*\nabla_A\Phi=0$, the chain rule gives
	\[
	d\mu_\kappa=|\nabla_A\Phi|_\kappa^2 d\Vol_M\geq0.
	\]
	The Bianchi identity and
	(\ref{eqn:G2monopole}) (resp. (\ref{eqn:CYmonopole})) give
	\[
	d\langle \Phi_\kappa,F_{A}\rangle\wedge\Theta= d\mu_\kappa.
	\]
	On the locus $|\Phi|\geq m/2$,
	\[
	\langle\Phi,X\rangle_\kappa=0,\qquad
	d\mu_\kappa
	=\frac{|\nabla_A\Phi|^2-|d|\Phi||^2}{|\Phi|} d\Vol_M.
	\]
	For abelian fields, $|\nabla_A\Phi|=|d|\Phi||$, so
	$\mu_\kappa=0$ in this region.
	
	To compute the total mass, fix $m$ and let $M_R$ be the truncation of $M$ at
	radius $R$, with outward unit normal $\nu$. Near infinity,
	$h_\kappa=|\Phi|-m=O_m(R^{2-n})$ and
	$|\nabla_A\Phi|=O_m(R^{1-n})$. The divergence theorem and
	(\ref{eqn:higgs-norm-squared-poisson}), (\ref{eqn:intermediate-energy-class}) give
	\begin{equation}\label{eqn:regularised-measure-total-mass}
		\begin{split}
			\int_M d\mu_\kappa
			&=\lim_{R\to\infty}\int_{\partial M_R}\partial_\nu|\Phi| d S\\
			&=\lim_{R\to\infty}\left(
			\frac{1}{m}\int_{\partial M_R}|\Phi| \partial_\nu|\Phi| d S
			+O_m(R^{2-n})\right)\\
			&=\frac{1}{m}\int_M|\nabla_A\Phi|^2 d\Vol_M
			=2\pi Q\Vol(\Sigma).
		\end{split}
	\end{equation}

	\begin{lem}\label{lem:regularised-source-limit}
		Along the subsequence in Thm. \ref{thm:large-mass-limit},
		\begin{equation}\label{eqn:regularised-higgs-measure-limit}
			h_\kappa\to h\quad\text{in }L^1_{\mathrm{loc}}(M),
			\qquad \mu_\kappa\weakto2\pi Q d\Vol_{\Sigma_0}.
		\end{equation}
	\end{lem}

	\begin{proof}
		The defining properties of $\kappa$ imply
		\begin{equation}\label{eqn:Higgs-scalar-comparison}
			0\leq \frac{|\Phi|^2-m^2}{2m}-h_\kappa
			\leq\frac{2h_\kappa^2}{m}.
		\end{equation}
		Moreover,
		\[
		0\leq-h_\kappa\leq m-|\Phi|
		\leq\frac{m^2-|\Phi|^2}{m}.
		\]
		The last expression converges in $L^1_{\mathrm{loc}}$ by
		Thm. \ref{thm:large-mass-limit}, so $h_\kappa$ is uniformly integrable
		on compact sets. The difference in (\ref{eqn:Higgs-scalar-comparison})
		tends to zero in measure and is bounded by $-h_\kappa$;
		it therefore tends to zero in $L^1_{\mathrm{loc}}$. This proves the
		convergence of $h_\kappa$. Taking distributional Laplacians identifies
		the distributional limit of $\mu_\kappa$; the total mass formula
		(\ref{eqn:regularised-measure-total-mass}) then implies weak convergence as measures, since no mass escapes to infinity in $M$.
	\end{proof}

	\subsection{Harmonic forms on the asymptotically conical end}
	\label{sect:harmonic-forms-ac-end}

	By $L^2$ Hodge theory \cite[Thm. 1A]{HauselHunsickerMazzeo}, the space of global
	$L^2$ harmonic 2-forms is finite dimensional, and the map sending
	a global $L^2$ harmonic $(n-2)$-form to its de Rham class is an
	isomorphism onto $H^{n-2}(M;\R)$, since $n-2>n/2$.

	\begin{lem}\label{lem:ac-harmonic-forms}
		Let $\eta$ be a global $L^2$ harmonic 2-form on $M$. For every
		$0<\delta<1$, there is a 1-form $\alpha$ on the AC end such that
		\begin{equation}\label{eqn:harmonic-form-primitive-decay}
			\eta=d\alpha,\qquad d^*\alpha=0,\qquad
			\alpha=O(r^{2-n+\delta}).
		\end{equation}
		In particular $\eta=O(r^{1-n+\delta})$.
		Moreover $\eta\wedge\Theta=0$, and in the Calabi-Yau case
		$\eta\wedge\omega^2=0$.
		
	\end{lem}

	\begin{proof}[Proof sketch]
		The $L^2$ decay implies that $\eta$ is exact on the link.
		We then construct a coclosed primitive on the AC end and estimate
		its decay as in
		\cite[Appendix, proof of Lem. 6.5]{Li}.
		
		Since the defining forms are parallel, $*(\eta\wedge\Theta)$ is an
		$L^2$ harmonic 1-form and, in the Calabi-Yau case,
		$*(\eta\wedge\omega^2)$ is an $L^2$ harmonic function.
		Both vanish by a standard Bochner formula argument.
	\end{proof}

	\subsection{Monopoles on \texorpdfstring{$\R^3$}{R3}}
	\label{sect:monopoles-r3}
	
	Let $\mathcal M_Q$ be the framed moduli space of mass-one, charge-$Q$
	monopoles, namely the solutions to the Bogomolny equation
	$*_3F_a=\nabla_a\phi$ on $\R^3$ modulo gauge transformations asymptotic to the identity
	at infinity. Let $\mathcal N_Q$ be the centred monopole moduli space
	obtained by fixing the centre at the origin and quotienting by the
	global $S^1$ phase rotation, as in Section \ref{sect:fueter-sections}.
	It is a hyperk\"ahler manifold of dimension $4(Q-1)$
	\cite[Sections 2.7-2.8]{KottkeSinger}.
	For finite energy pairs with this mass and charge, the Bogomolny identity is
	\[
	\frac{1}{2}\int_{\R^3}(|F_a|^2+|\nabla_a\phi|^2) d z
	=2\pi Q+\frac{1}{2}\int_{\R^3}|*_3F_a-\nabla_a\phi|^2 d z.
	\]
	Thus monopoles minimize this energy.
	
	Taubes' estimates \cite[Appendix C]{Taubes} describe the clustering
	behaviour of monopoles. For every $\varepsilon>0$, a mass-one charge-$Q$
	monopole admits disjoint balls $B_i=B_{r_i}(p_i)$, with radii bounded
	by $C_{Q,\varepsilon}$, such that $|\phi|\geq1/2$ outside their union.
	The eigenline bundle of the Higgs field has positive degrees $q_i$ on $\partial B_i$, with
	$\sum_iq_i=Q$, and the balls can be chosen so that
	\begin{equation}\label{eqn:monopole-clusters}
		\begin{gathered}
			\int_{\R^3\setminus\bigcup_iB_i}|\nabla_a\phi|^2 d z\leq\varepsilon,\\
			\left|\int_{B_i}|\nabla_a\phi|^2 d z-2\pi q_i\right|
			+\left|\int_{\partial B_i}\partial_\nu|\phi| d S-2\pi q_i\right|
			\leq\varepsilon.
		\end{gathered}
	\end{equation}
	Here $\nu$ is the outward unit normal. These estimates follow by
	grouping nearby concentration regions and applying Stokes theorem
	with the exterior decay estimates.
	The refinement in \cite[\emph{Strong and weak field regions}]{LiOrriols}
	replaces the real coefficients in Taubes' expansion by the integer
	charges $q_i$:
	\[
	\begin{split}
		\left|1-|\phi|-\sum_i\frac{q_i}{2|z-p_i|}\right|
		&\leq C_{Q,\varepsilon}\sum_i|z-p_i|^{-2},\\
		\left|\langle\phi,\nabla_a\phi\rangle
		+\sum_i\frac{q_i}{2}d\frac{1}{|z-p_i|}\right|
		&\leq C_{Q,\varepsilon}\sum_i|z-p_i|^{-3}.
	\end{split}
	\]
	Thus the exterior fields have the leading terms of Dirac monopoles
	with singularities $p_i$ and charges $q_i$.
	If the centres $p_i$ remain bounded, the monopoles lie in a compact
	subset of $\mathcal M_Q$ \cite[Thm. 1.1]{KottkeSinger}.

	\subsubsection{The \texorpdfstring{$L^2$}{L2} metric and the \texorpdfstring{$SO(3)$}{SO(3)} action}
	
	A tangent vector to $\mathcal M_Q$ at $(a,\phi)$ is represented by a solution
	$(\dot{a},\dot{\phi})$ of the linearized Bogomolny equation in Coulomb
	gauge:
	\[
	*_3d_a\dot{a}=\nabla_a\dot{\phi}+[\dot{a},\phi],\qquad
	d_a^*\dot{a}-[\phi,\dot{\phi}]=0.
	\]
	Its norm is
	\[
	\norm{(\dot{a},\dot{\phi})}^2
	=\int_{\R^3}(|\dot{a}|^2+|\dot{\phi}|^2) d z.
	\]
	This defines the complete hyperk\"ahler metric. The representatives
	depend smoothly on local moduli coordinates and decay as
	$O(|z|^{-2})$, uniformly on compact subsets of $\mathcal M_Q$
	\cite[Section 2.5 and Appendices B-C]{KottkeSinger}.
	
	Let $\widetilde{\mathcal N}_Q$ be the degree $Q$ universal cover
	of $\mathcal N_Q$. There is a Riemannian covering
	of degree $Q$
	\[
	(\R^3\times S^1)\times\widetilde{\mathcal N}_Q\longrightarrow\mathcal M_Q,
	\]
	where the domain carries the product metric
	\cite[Sections 2.7-2.8]{KottkeSinger}. The flat factor $\R^3\times S^1$ is generated
	by translations and the common phase. Its tangent spaces are quaternionic
	and orthogonal to those of $\widetilde{\mathcal N}_Q$. This orthogonal decomposition
	of $T\mathcal M_Q$ is preserved by rotations of $\R^3$ and by the circle action changing the framing.
	Thus the projection
	$p:\mathcal M_Q\to\mathcal N_Q$ satisfies
	\begin{equation}\label{eqn:centred-projection-differential}
		|dp(v)|\leq |v|,\qquad dp(I_jv)=I_jdp(v).
	\end{equation}
	
	Changes of normal frame act by rotations on the monopole moduli space.
	The following estimate controls the resulting terms when comparing
	covariant derivatives with derivatives in a local trivialization.

	\begin{prop}\label{prop:monopole-rotations}
		Let $q=(a,\phi)$ be a monopole of mass one and charge $Q$, with centres
		$p_i$ and charges $q_i$ as in (\ref{eqn:monopole-clusters}) for
		$\varepsilon=1/2$.
		For a unit vector $e\in\R^3$, let $K$ be the vector field on $\mathcal M_Q$ induced
		by the rotation vector field $z\mapsto e\times z$.
		Then
		\begin{equation}\label{eqn:monopole-rotation-bound}
			|K(q)|^2_{\mathcal M_Q}
			\leq C_Q\left(1+\sum_iq_i|p_i|^2\right).
		\end{equation}
		The vector field generated by the circle action changing the framing
		is represented by $(\nabla_a\phi,0)$ and has squared norm $2\pi Q$.
	\end{prop}

	\begin{proof}
		Take $R=C_Q(1+\max_i|p_i|)$ large enough to contain all the balls
		in (\ref{eqn:monopole-clusters}). The rotation estimate in
		\cite[\emph{Infinitesimal rotations of monopoles}]{LiOrriols} implies
		\[
		\int_{\R^3\setminus B_R}|\nabla_a\phi|^2 d z\leq\pi
		\quad\Longrightarrow\quad
		|K(q)|^2_{\mathcal M_Q}\leq C_QR^2.
		\]
		This proves (\ref{eqn:monopole-rotation-bound}). The squared norm of the
		vector field generated by the circle action follows from
		$\int_{\R^3}|\nabla_a\phi|^2 d z=2\pi Q$.
	\end{proof}

	\subsubsection{Comparison of framed configurations}
	\label{sect:framed-configurations}
	
	We introduce an $L^2$ distance on framed field configurations on a ball.
	Near any fixed compact subset of $\mathcal M_Q$, this distance is
	locally bi-Lipschitz equivalent to the monopole metric, provided the
	ball is sufficiently large.
	
	Fix the charge-$Q$ Dirac model on $\R^3\setminus\{0\}$,
	with the normalization in Section \ref{sect:fueter-sections}, and write
	$A_R=B_R\setminus\overline{B_{R/2}}$.
	We compare field configurations $(A,\Phi)$ on $B_R$ (not necessarily
	solutions to the monopole equation), together with an $SU(2)$ bundle
	isomorphism $\iota$ from the fixed Dirac model bundle to the bundle
	carrying $(A,\Phi)$ over $A_R$. This isomorphism is not required to
	preserve the connections. Define the gauge invariant distance
	\begin{equation}\label{eqn:framed-configuration-distance}
		\begin{split}
			&d_{2,R}\bigl((A,\Phi,\iota),(A',\Phi',\iota')\bigr)^2\\
			&\quad=\inf_g\left\{
			\norm{(A,\Phi)-g\cdot(A',\Phi')}_{L^2(B_R)}^2
			+R^{-3}\norm{\iota-g\cdot\iota'}_{L^2(A_R)}^2\right\}.
		\end{split}
	\end{equation}
	The infimum is over smooth gauge transformations on $B_R$, acting
	simultaneously on the fields and the isomorphisms $\iota$.
	The factor $R^{-3}$ normalizes the volume of the annulus.
	Here $\iota$ can be viewed as a finite ball effective version of the framing data.
	
	For a differentiable family of framings $\iota_t$, we represent its
	variation by the adjoint valued section
	\[
	\dot\iota=\left.\frac{d\iota_t}{dt}\right|_{t=0}\iota_0^{-1}.
	\]
	The gauge transformations $g_t=\exp(-t\xi)$ then induce the variation
	$(\mathcal D_q\xi,-\xi|_{A_R})$ of the fields and framing, where
	$\mathcal D_q\xi=(\nabla_A\xi,[\Phi,\xi])$ at $q=(A,\Phi)$.
	For a monopole, its framing at infinity determines $\iota$ on $A_R$
	by radial parallel transport. The next lemma estimates the $L^2$ norm of a
	tangent vector to $\mathcal M_Q$ in terms of the variations of $(A,\Phi)$
	on $B_R$ and of $\iota$ on $A_R$.
	
	\begin{lem}\label{lem:framed-tangent}
		Let $K$ be a compact subset of $\mathcal M_Q$. For $q\in K$,
		represent a tangent vector $k\in T_q\mathcal M_Q$ on $B_R$ by a variation
		$(\dot A,\dot\Phi)$, and let $\dot\iota$ be the corresponding
		variation of $\iota$ on $A_R$. Then
		\[
		(1-C_K/R)|k|_{\mathcal M_Q}
		\leq\norm{(\dot A,\dot\Phi)}_{L^2(B_R)}
		+C_KR^{-3/2}\norm{\dot\iota}_{L^2(A_R)}.
		\]
	\end{lem}
	
	\begin{proof}
		Choose the representative $k=(\dot a,\dot\phi)$ in Coulomb gauge
		on $\R^3$, and let $\zeta$ be the corresponding variation of $\iota$.
		In the given framings, $\iota_t\to\Id$ at infinity for every $t$,
		so $\zeta\to0$.
		The decay estimate $|k(z)|\leq C_K|z|^{-2}\norm{k}_2$ and
		differentiation of radial parallel transport therefore give
		\[
		|\zeta(z)|\leq C_K\norm{k}_2\int_{|z|}^{\infty}s^{-2}d s
		=C_K|z|^{-1}\norm{k}_2.
		\]
		
		The given representative differs from $k$ by an infinitesimal
		gauge transformation $\xi$ on $B_R$, so
		\[
		(\dot A,\dot\Phi)=k+\mathcal D_q\xi,\qquad
		\dot\iota=\zeta-\xi|_{A_R}.
		\]
		Choose a smooth radial cutoff $0\leq\eta_R\leq1$, equal to one
		on $B_{R/2}$ and supported in $B_R$, with $|d\eta_R|\leq C/R$.
		Integration by parts and the Coulomb condition $\mathcal D_q^*k=0$
		give
		\[
		\langle(\dot A,\dot\Phi),\eta_R k\rangle_{B_R}
		=\int_{B_R}\eta_R|k|^2 d z
		+\int_{A_R}\langle\dot\iota-\zeta,\dot a(\grad\eta_R)\rangle d z.
		\]
		
		The decay estimates above imply
		\[
		\begin{gathered}
		\int_{\R^3}(1-\eta_R)|k|^2 d z\leq C_KR^{-1}\norm{k}_2^2,\\
		\norm{\zeta}_{L^2(A_R)}\leq C_KR^{1/2}\norm{k}_2,\qquad
		\norm{\dot a(\grad\eta_R)}_{L^2(A_R)}
		\leq C_KR^{-3/2}\norm{k}_2.
		\end{gathered}
		\]
		Applying the Cauchy--Schwarz inequality to the preceding identity,
		\[
		(1-C_K/R)\norm{k}_2^2
		\leq\left(\norm{(\dot A,\dot\Phi)}_{L^2(B_R)}
		+C_KR^{-3/2}\norm{\dot\iota}_{L^2(A_R)}\right)\norm{k}_2.
		\]
		Hence the result.
	\end{proof}
	
	\begin{lem}\label{lem:finite-ball-moduli}
		Let $K\subset\mathcal M_Q$ be compact and $\eta>0$.
		For sufficiently large $R$, sufficiently close framed monopoles
		$q=(a,\phi,\iota)$ and $q'=(a',\phi',\iota')$ in $K$ satisfy
		\[
		\begin{split}
		&(1-\eta)\dist_{\mathcal M_Q}(q,q')\\
		&\quad\leq\inf_g\left\{
		\norm{(a,\phi)-g\cdot(a',\phi')}_{L^2(B_R)}
		+C_KR^{-3/2}\norm{\iota-g\cdot\iota'}_{L^2(A_R)}\right\}.
		\end{split}
		\]
	\end{lem}
	
	\begin{proof}
		If the estimate failed for arbitrarily close points of $K$,
		compactness would give $q_j,q'_j\to q\in K$, with
		$\varepsilon_j=\dist_{\mathcal M_Q}(q_j,q'_j)>0$, and gauge
		transformations $g_j$ for which the sum in the RHS is less than
		$(1-\eta)\varepsilon_j$.
		Choose smooth representatives in Coulomb gauge about $q$, together
		with their radial identifications \cite[Section 2.6]{KottkeSinger}.
		Writing $q_j=(a_j,\phi_j)$, the framing and connection terms give
		\[
		\norm{g_j-\Id}_{L^2(A_R)}
		+\norm{\nabla_{a_j}(g_j-\Id)}_{L^2(B_R)}
		\leq C_R\varepsilon_j.
		\]
		Kato's inequality and the Poincar\'e inequality then bound
		$(g_j-\Id)/\varepsilon_j$ in $H^1(B_R)$.
		After passing to a subsequence, these sections converge weakly to
		an adjoint valued section $\xi$.
		The differences of the monopole representatives, divided by
		$\varepsilon_j$, converge to a unit tangent vector $k$ at $q$;
		write $\zeta$ for its framing variation.
		Weak lower semicontinuity gives
		\[
		\norm{k+\mathcal D_q\xi}_{L^2(B_R)}
		+C_KR^{-3/2}\norm{\zeta-\xi}_{L^2(A_R)}\leq1-\eta,
		\]
		contradicting Lemma \ref{lem:framed-tangent} for sufficiently large $R$.
	\end{proof}

	\section{Reference submanifold and normal flux}
	\label{sect:reference-submanifold-normal-flux}

	In this section we select the optimal  reference submanifolds $\Sigma_a$ from the deformation family of the given calibrated submanifold $\Sigma_0$, which morally speaking should capture the centre positions of the transverse monopole bubbles. We then derive some coarse bounds on the energy distribution, which suffice when $D^2\gtrsim m$ (see Prop. \ref{prop:normal-flux-energy}). The geometric significance of $D^2\sim m$ is that we expect the $L^2$ horizontal energy contained in the core region of monopole bubbling to be comparable to $m^{-1} D^2\sim O(1)$ (\cf the reverse Poincar\'e inequality in Section \ref{sect:reverse-Poincare}), which is the same order of magnitude as the $L^2$ curvature on fixed compact subsets of $M\setminus \Sigma_0$. For the purpose of extracting Fueter sections, one would need to refine the estimates to be sensitive to the distance scale $m^{-1}$, corresponding to $D=O(1)$, which is the task of the next few Sections.


	The basic strategy is to derive a lower bound for the energy in the normal components of $F$ and $\nabla_A \Phi$, by using (a mollified version of) the \emph{Bogomolny trick } on the normal fibres along $\Sigma_a$. One difficulty is that from the Coulomb tail of the monopoles on $\R^3$, we should expect that $|F|\sim \text{dist}(\cdot, \Sigma_a)^{-2}$,  so a significant amount of energy is dispersed over the normal fibres; the idea is to use the \emph{regularised} version of energy measure $\mu_\kappa$ instead which is more localised near the core regions of the monopole bubbles. For several potential theoretic purposes, one can imagine $\mu_\kappa$ is well approximated by $2\pi Q$ times the volume measure on $\Sigma_a$.
	Passing back and forth between regularised  vs. usual energy requires some Green function estimates.

	Now to control the horizontal variation of the energy, one can use a closed current $J= \frac{1}{2\pi}d\langle\Phi_\kappa,F_A\rangle$ as a substitute for the normal energy, for which one can prove \emph{BV estimates} on flux quantities (see the proof of Lemma \ref{lem:normal-energy-flux}), and moreover the flux is closely related to the \emph{Chern numbers } for a $U(1)$-connection on the spheres in the normal fibres (\cf \cite{Li}), which allows us to compute its dominant term topologically with small error.    In effect, we get a localised version of Bogomolny lower bound for the normal part of the energy, and contrasting this with the energy upper bound in \cite[Lem. 2.3]{Li} yields the required horizontal energy bound, after absorbing a negligible error term.


	\begin{Notation}
		For the tubular neighbourhoods fixed in the introduction, write
		\[
		w_a=\min\{\dist(\cdot,\Sigma_a)^2,r_0^2\}.
		\]
		We identify $(x,y)\in N\Sigma_a$ with $\exp_x(y)$ in these tubular neighbourhoods.
		After choosing the reference submanifold, we suppress the parameter $a$
		in $\Sigma_a$, $w_a$ and $D_a$, and write $T_r$ for $T_r(\Sigma)$.
	\end{Notation}

	\subsection{Choosing the reference submanifold}
	\label{sect:choosing-reference-submanifold}

	On a special Lagrangian (resp. coassociative) submanifold, contraction
	with $\omega$ (resp. $\varphi$) identifies normal Jacobi fields with
	harmonic 1-forms (resp. harmonic self-dual 2-forms).
	Recall that $\mathcal U$ is the small open ball about zero in the space
	of Jacobi fields on $\Sigma_0$ parametrizing the calibrated
	deformations $\Sigma_a$. We choose the reference calibrated submanifold
	by minimizing $D_a^2$ (\cf (\ref{eqn:displacement})) over
	$\overline{\mathcal U}$.

	\begin{lem}\label{lem:reference-selection}
		For all sufficiently large $m$, every minimizer $a$ of $D_a^2$
		over $\overline{\mathcal U}$ belongs to the interior $\mathcal U$.
		Writing $\Sigma=\Sigma_a$ and $D=D_a$, we have
		\[
		\frac{D}{m}\leq\frac{D_0}{m}\to0,\qquad \Sigma\to\Sigma_0
		\quad\text{smoothly as }m\to\infty,
		\]
		and for every Jacobi field $V_\xi$ corresponding to a tangent
		vector $\xi\in T_a\mathcal U$,
		\begin{equation}\label{eqn:reference-orthogonality}
			\int_{T_{r_0}(\Sigma)}\langle y,V_\xi\rangle d\mu_\kappa=0.
		\end{equation}
		
	\end{lem}

	\begin{proof}
		The functions $w_a-r_0^2$ have a common compact support and depend
		uniformly continuously on $a$, so the weak convergence
		(\ref{eqn:regularised-higgs-measure-limit})
		and the fixed total mass of $\mu_\kappa$ imply
		\[
		m^{-2}D_a^2\to
		2\pi Q\int_{\Sigma_0}w_a d\Vol_{\Sigma_0}
		\quad   \text{as }m\to+\infty,
		\]
		uniformly on $ \overline{\mathcal U}$.
		The limit is nonnegative and vanishes only at $a=0$, since
		$w_a|_{\Sigma_0}=0$ forces $\Sigma_a=\Sigma_0$.
		Uniform convergence implies that all minimizers tend to zero, so they
		lie in $\mathcal U$ for large $m$. By minimality, $D\leq D_0$, while
		the limit at $a=0$ shows that $D_0/m\to0$.

		The measure $\mu_\kappa$ has a smooth density, so
		$\mu_\kappa(\partial T_{r_0}(\Sigma))=0$. The uniform Lipschitz bound
		for $w_a$ as a function of $a$ allows us to differentiate $D_a^2$:
		\[
		\partial_\xi D_a^2=-2m^2\int_{T_{r_0}(\Sigma)}
		\langle y,V_\xi\rangle d\mu_\kappa.
		\]
		At a minimizing parameter in $\mathcal U$, this derivative vanishes,
		hence (\ref{eqn:reference-orthogonality}).
	\end{proof}
	
	Under the bundle identifications fixed along the calibrated family, the induced metrics and
	normal bundle connections converge smoothly as $a\to0$. In the following, all displacements and
	tangential-normal splittings refer to the chosen reference submanifold.

	\subsection{Green function estimates}
	\label{sect:Green-estimates}

	Let $G$ be the positive scalar Green operator for $-\Lap$, whose kernel
	satisfies $0<G(p,p')\leq Cd_M(p,p')^{2-n}$ and tends to zero at infinity. We record some elementary Green function estimates.

	\begin{lem}\label{lem:Green-estimates}
		For every finite positive measure $\nu$ on $M$,
		\begin{equation}\label{eqn:weak-Green-bound}
			\Vol\{G\nu>t\}\leq C\left(\frac{\nu(M)}{t}\right)^{n/(n-2)},
			\qquad t>0.
		\end{equation}
		If $G\nu$ is bounded, then
		\begin{equation}\label{eqn:bounded-Green-l2}
			\norm{G\nu}_{L^2(M)}^2
			\leq C\norm{G\nu}_{L^\infty(M)}^{(n-4)/(n-2)}
			\nu(M)^{n/(n-2)}.
		\end{equation}
		
	\end{lem}

	\begin{proof}
		By the upper bound for $G$, every measurable set $U$ of finite volume satisfies
		\[
		\sup_z\int_U G(x,z) d\Vol_M(x)\leq C\Vol(U)^{2/n}.
		\]
		Integrating against $\nu$ and taking $U=\{G\nu>t\}$, we obtain
		\[
		t\Vol(U)\leq C\nu(M)\Vol(U)^{2/n},
		\]
		which proves (\ref{eqn:weak-Green-bound}). Integrating
		$2t\Vol  \{G\nu>t\}$ from zero to $\norm{G\nu}_\infty$ then proves
		(\ref{eqn:bounded-Green-l2}), since $n>4$.
	\end{proof}

	We will need the Poisson solution  $h=-G(2\pi Q d\Vol_\Sigma)$.
	Let $\pi:T_{2r_0}\to\Sigma$ denote  the normal projection, where $r_0>0$ is a sufficiently small fixed constant.
	We now estimate the effect on the Poisson equation when we replace a measure on $T_{2r_0}(\Sigma)$ 
	by its projection to $\Sigma$.

	\begin{lem}\label{lem:Green-comparison}
		
		Let $\nu$ be a positive measure supported in $T_{2r_0}(\Sigma)$, which  satisfies $\pi_*\nu=q d\Vol_\Sigma$ with
		$0\leq q\leq C$. Then
		\[
		\norm{G\nu+h}_{L^2(M)}^2
		\leq\norm{G(q d\Vol_\Sigma)+h}_{L^2(M)}^2
		+C\left(\int_{T_{2r_0}}|y|^2 d\nu\right)^{1/2}.
		\]
		Moreover, if a function $q$ on $\Sigma$ has an $L^\infty $ bound, then
		\begin{equation}\label{eqn:green-potential-submanifold-l2}
			\norm{G(q d\Vol_\Sigma)}_{L^2(M)}^2\leq C\norm{q}_{L^1(\Sigma)}.
		\end{equation}
	\end{lem}

	\begin{proof}
		Write
		\[
		K(p,p')=\int_M G(q,p)G(q,p') d\Vol_M(q).
		\]
		By the upper bound on the Green kernel,  on a fixed compact set,
		\[
		K(p,p')\leq C(1+d_M(p,p')^{4-n}).
		\]
		For nearby points, the  local asymptotics of the Green
		function also give
		\[
		\left|\nabla_p(K(p,p')-c_nd_M(p,p')^{4-n})\right|
		\leq C(1+d_M(p,p')^{4-n}),\qquad c_n>0.
		\]
		Write $p=\exp_x(y)$, $p'=\exp_{x'}(y')$ and $s=d_\Sigma(x,x')$.
		Upon integration along geodesic segments in the normal fibres, we deduce that for $x\ne x'$,
		\[
		|K(p,p')-K(x,x')|
		\leq C(|y|+|y'|)(1+s^{4-n})
		+C\min\bigl(s^{4-n},(|y|^2+|y'|^2)s^{2-n}\bigr).
		\]
		Using that $\dim\Sigma=n-3$, we have
		\[
		\sup_{x\in\Sigma}\int_\Sigma
		\bigl(1+d_\Sigma(x,x')^{4-n}\bigr) d\Vol_\Sigma(x')\leq C.
		\]
		Thus, for a signed measure $\nu$ supported in $T_{2r_0}$ with
		$\pi_*|\nu|\leq C d\Vol_\Sigma$, Fubini theorem implies
		\[
		\norm{G\nu}_2^2-\norm{G(\pi_*\nu)}_2^2 =\iint\bigl(K(p,p')-K(x,x')\bigr) d\nu(p)
		d\nu(p') \leq C\int|y| d|\nu|.
		\]
		Applying this estimate to $\nu-2\pi Q d\Vol_\Sigma$ proves the first
		assertion, using the Cauchy-Schwarz inequality and
		$\nu(M)\leq C\Vol(\Sigma)$.
		Finally, by the Schur test applied to $K$ on $\Sigma\times\Sigma$,
		\[
		\norm{G(q d\Vol_\Sigma)}_{L^2(M)}^2
		\leq C\norm{q}_{L^2(\Sigma)}^2
		\leq C\norm{q}_{L^1(\Sigma)},
		\]
		which proves (\ref{eqn:green-potential-submanifold-l2}).
	\end{proof}

	\subsection{Normal flux and energy estimates}
	\label{sect:normal-flux-energy-estimates}

	\begin{Notation}
		We use superscripts $n$ to denote directions tangent to the normal fibres,
		and $t$ their orthogonal
		complement with respect to the ambient Riemannian metric. As in
		\cite{Li}, write $F=F^{nn}+F^{tn}+F^{tt}$ and
		$\nabla_A\Phi=\nabla_A^n\Phi+\nabla_A^t\Phi$. 
		The Hodge star $*_n$ and volume form $ d\Vol_n$ use the induced
		metric on each fibre. We shall work in the Fermi coordinates,
		using the horizontal lifts of an
		orthonormal tangent frame $\{ e_i\}$,
		and an orthonormal normal frame indexed by
		$\alpha,\beta$. The pullback of the ambient metric under the normal
		exponential map satisfies
		\begin{equation}\label{eqn:fermi-metric}
			\begin{split}
				g_{ij}(x,y)&=\delta_{ij}
				-2\langle\mathrm{II}(e_i,e_j),y\rangle+O(|y|^2),\\
				g_{i\alpha}(x,y)&=O(|y|^2),\qquad
				g_{\alpha\beta}(x,y)=\delta_{\alpha\beta}+O(|y|^2),
			\end{split}
		\end{equation}
		where $\mathrm{II}(X,Y)$ is the second fundamental form.
		Since $\Sigma$ is minimal, the volume forms satisfy
		\[
		d\Vol_M=(1+O(|y|^2)) d\Vol_n d\Vol_\Sigma.
		\]
		These estimates are uniform over the calibrated family. The quantities that vanish in the $m\to \infty$ limit will be denoted as $o(1)$. 
	\end{Notation}

	In this section we study the closed current
	$J=\frac{1}{2\pi}d\langle\Phi_\kappa,F_A\rangle$, which can be viewed as a more manageable substitute for the normal energy density.
	The Bianchi identity implies
	$J=\frac{1}{2\pi}\langle\nabla_A\Phi_\kappa\wedge F_A\rangle$,
	and the flux through a normal sphere is
	\[
	N_R(x)=\frac{1}{2\pi}\int_{S_R(N_x\Sigma)}
	\langle\Phi_\kappa,F_A\rangle
	=\int_{B_R(N_x\Sigma)}J.
	\]
	Using the weighted inner product in (\ref{eqn:kappa-hessian-form}), define
	the normal and (renormalised) horizontal energies by
	\begin{equation}\label{eqn:normal-horizontal-energies}
		\begin{split}
			E^n(x)
			&=\frac{1}{4\pi}\int_{B_{r_0}(N_x\Sigma)}
			\bigl(|\nabla^n\Phi|_\kappa^2
			+|*_nF^{nn}|_\kappa^2\bigr) d\Vol_n,\\
			\mathcal E^t&=m^2\int_{T_{r_0}}\bigl(
			|\nabla^t\Phi|_\kappa^2+
			|F^{tn}|_\kappa^2+|F^{tt}|_\kappa^2\bigr) d\Vol_M.
		\end{split}
	\end{equation}

	\begin{lem}(Normal energy and flux)\label{lem:normal-energy-flux}
		For $0<R\leq r_0$, we have $|N_R|\leq E^n$ and
		$\int_\Sigma E^n d\Vol_\Sigma\leq C$.
		For any fixed $0<r_1<r_2<2r_0$ and all sufficiently large $m$,

		\begin{equation}\label{eqn:normal-flux-quantitative}
			\sup_{R\in[r_1,r_2]}\norm{N_R-Q}_{L^1(\Sigma)}
			\leq C\int_{T_{r_2}\setminus T_{r_1}}
			(|J|+|\nabla_A\Phi_\kappa|^2) d\Vol_M.
		\end{equation}
		Moreover,
		\begin{equation}\label{eqn:fibre-excess}
			\int_\Sigma(E^n-Q)_+ d\Vol_\Sigma
			\leq Cm^{-2}(\mathcal E^t+D^2).
		\end{equation}
	\end{lem}
	
	\begin{proof}
		For $0<R\leq r_0$, the definitions of $J$ and $\Phi_\kappa$ give
		\[
		N_R=\frac{1}{2\pi}\int_{B_R(N_x\Sigma)}
		\langle\nabla^n\Phi,*_nF^{nn}\rangle_\kappa d\Vol_n.
		\]
		Completing the square gives
		\begin{equation}\label{eqn:normal-energy-excess}
			E^n-N_R\geq\frac{1}{4\pi}\int_{B_R(N_x\Sigma)}
			|*_nF^{nn}-\nabla^n\Phi|_\kappa^2 d\Vol_n\geq0.
		\end{equation}

		For a smooth family of three-dimensional domains $B_s$ with
		variation vector field $X_s$, closedness of $J$ implies
		\begin{equation}\label{eqn:closed-form-boundary-variation}
			\frac{d}{ds}\int_{B_s}J=\int_{\partial B_s}\iota_{X_s}J.
		\end{equation}
		Applying this formula to the normal balls and integrating over their
		radii gives
		\begin{equation}\label{eqn:normal-flux-variation}
			\begin{split}
				\int_{r_1}^{r_2}\int_\Sigma|d_\Sigma N_R| d\Vol_\Sigma d R
				&\leq C\int_{T_{r_2}\setminus T_{r_1}}|J| d\Vol_M,\\
				\norm{N_R-N_{R'}}_{L^1(\Sigma)}
				&\leq C\int_{T_{r_2}\setminus T_{r_1}}|J| d\Vol_M,
				\qquad R,R'\in[r_1,r_2].
			\end{split}
		\end{equation}
		
		%
		%
		
		Work on a connected component of $\Sigma$ and let
		\[
		\bar{N}=\frac{1}{(r_2-r_1)\Vol(\Sigma)}
		\int_{r_1}^{r_2}\int_\Sigma N_R d\Vol_\Sigma dR.
		\]
		The $L^1$ Poincar\'e inequality on $\Sigma$, together with
		(\ref{eqn:normal-flux-variation}), yields
		\[
		\sup_{R\in[r_1,r_2]}\int_\Sigma|N_R-\bar{N}| d\Vol_\Sigma
		\leq C\int_{T_{r_2}\setminus T_{r_1}}|J| d\Vol_M.
		\] 		
		On a normal sphere $S_R(N_x\Sigma)$ where $|\Phi|\geq m/2$,
		the unit Higgs field
		$\Phi_\kappa=\Phi/|\Phi|$ defines an $i$-eigenline bundle $L$ in the
		associated rank 2 complex vector bundle. Orthogonal projection of
		$\nabla_A$ onto $L$ defines a $U(1)$ connection $A^L$, whose curvature is
		\cite[Section 3]{Li}
		\[
		F_{A^L}=i\left\langle\Phi_\kappa,
		F_A-\frac{1}{8}[\nabla_A\Phi_\kappa\wedge\nabla_A\Phi_\kappa]
		\right\rangle.
		\]
		Since $c_1(L)[S_R(N_x\Sigma)]=\frac{1}{2\pi i}\int_{S_R(N_x\Sigma)} F_{A^L}\in\Z$, we obtain
		\begin{equation}\label{eqn:sphere-chern-error}
			\left|\frac{1}{2\pi}\int_{S_R(N_x\Sigma)}\langle\Phi_\kappa,F_A\rangle
			-c_1(L)[S_R(N_x\Sigma)]\right|
			\leq C\int_{S_R(N_x\Sigma)}|\nabla_A\Phi_\kappa|^2 d S.
		\end{equation}
		The proof of the energy identity in \cite[Section 5.3, Step 4]{Li}
		shows that $|\Phi|\geq m/2$ and $c_1(L)[S_R(N_x\Sigma)]=Q$
		outside a set of parameters $(x,R)$ of measure $o(1)$.
		Combining the above,
		\[
		|\bar{N}-Q|
		\leq C\int_{T_{r_2}\setminus T_{r_1}}
		(|J|+|\nabla_A\Phi_\kappa|^2) d\Vol_M.
		\]
		Together with the bound for $N_R-\bar{N}$, this proves
		(\ref{eqn:normal-flux-quantitative}).

		We now bound the normal energy excess. 
		On a given normal fibre, the $G_2$-monopole condition (\ref{eqn:G2monopole}) (resp. (\ref{eqn:CYmonopole}))
		and (\ref{eqn:fermi-metric}) give, for sufficiently small $r_0$,
		\begin{equation}\label{eqn:normal-component-bound}
			\begin{split}
				|*_nF^{nn}-\nabla^n\Phi|_\kappa^2
				&\leq C|F^{tt}|_\kappa^2
				+C|y|^4\bigl(|F_A|_\kappa^2+|\nabla_A\Phi|_\kappa^2\bigr),\\
				|F_A|_\kappa^2&\leq C\bigl(
				|\nabla_A\Phi|_\kappa^2+|F^{tn}|_\kappa^2+|F^{tt}|_\kappa^2  \bigr).
			\end{split}
		\end{equation}    
		The second inequality absorbs the $O(|y|^4)|F^{nn}|_\kappa^2$ term.
		The same bounds hold for $|\cdot  |$ in place of
		$|\cdot|_\kappa$.
		Since $ d\mu_\kappa=|\nabla_A\Phi|_\kappa^2 d\Vol_M$, upon integration 
		\[
		\int_\Sigma(E^n-N_{r_0}) d\Vol_\Sigma
		\leq Cm^{-2}\mathcal E^t
		+C\int_{T_{r_0}}|y|^4 d\mu_\kappa
		\leq Cm^{-2}(\mathcal E^t+D^2).
		\]
		The last inequality uses $|y|^4\leq r_0^2|y|^2$ and the definition
		of $D$. Also $\int_\Sigma E^n d\Vol_\Sigma\leq C$, by
		$|X|_\kappa^2\leq Cm^{-1}|X|^2$ together with
		(\ref{eqn:intermediate-energy-class}) and (\ref{eqn:curvature-energy-on-compact-sets}).

		On $T_{r_0}\setminus T_{r_0/2}$, use
		$|J| \leq C|\nabla_A\Phi|_\kappa|F_A|_\kappa$ and
		(\ref{eqn:normal-component-bound}) to obtain
		\[
		\int_{T_{r_0}\setminus T_{r_0/2}}|J| d\Vol_M
		\leq C\mu_\kappa(T_{r_0}\setminus T_{r_0/2})
		+Cm^{-2}\mathcal E^t
		\leq Cm^{-2}(\mathcal E^t+D^2).
		\]
		The bound
		$|\nabla_A\Phi_\kappa|^2 d\Vol_M\leq Cm^{-1} d\mu_\kappa$
		gives the same estimate for its integral on this annulus.
		Apply (\ref{eqn:normal-flux-quantitative}) with $r_1=r_0/2$ and
		$r_2=r_0$. Since
		\[
		(E^n-Q)_+\leq E^n-N_{r_0}+|N_{r_0}-Q|,
		\]
		the preceding bounds prove (\ref{eqn:fibre-excess}).
	\end{proof}

	The Chern number considerations also lead to the following cancellation mechanism.

	\begin{lem} \label{lem:relative-current-vanishing}
		Fix $0<r\leq r_0/2$ and let
		$B\subset T_{4r}\setminus\overline{T_{r/4}}$ be a fixed open subset.
		For every $B'\Subset B$, we have
		\[
		\mu_\kappa(B')+\int_{B'}|J| d\Vol_M
		=o(1)\int_B\bigl(m|\nabla_A\Phi_\kappa|^2
		+m^{-1}|F_A|^2\bigr) d\Vol_M.
		\]
	\end{lem}
	
	\begin{proof}
		The bound $m|\nabla_A\Phi_\kappa|^2 d\Vol_M\leq C d\mu_\kappa$,
		Thm. \ref{thm:large-mass-limit} and
		Lemma \ref{lem:regularised-source-limit} give
		\[
		\delta_m:=\int_B\bigl(m|\nabla_A\Phi_\kappa|^2
		+m^{-1}|F_A|^2\bigr) d\Vol_M\to0,
		\]
		since the reference submanifolds converge smoothly to $\Sigma_0$.
		We first claim that $\int_B J\wedge\xi=o(\delta_m)$ for every
		fixed smooth compactly supported $(n-3)$-form $\xi$ on $B$.
		By a partition of unity, it suffices to work in a small
		coordinate ball and assume that $\xi$ has only a
		$dx_4\wedge\cdots\wedge dx_n$ component.

		For each choice of $(x_4,\ldots,x_n)$, 
		let $D_l(x) \subset \R^3_{x_1,x_2,x_3}\times \{ (x_4,\ldots x_n) \}$ denote the Euclidean 3-ball of radius $l$ centred at $x$.  We work on compact subsets of $B$ and choose $l>0$
		small enough that these balls lie in $B$. Set
		\[
		N_l(x)=\int_{D_l(x)}J
		=\frac{1}{2\pi}\int_{\partial D_l(x)}
		\langle\Phi_\kappa,F_A\rangle.
		\]
		Combining the variation formula (\ref{eqn:closed-form-boundary-variation})
		with the $W^{1,1}$ Sobolev inequality, we obtain, for every $K\Subset B$
		and sufficiently small fixed $l$,
		\[
		\norm{N_l}_{L^{n/(n-1)}(K)}
		\leq C_{K, l}\int_B|J| d\Vol_M 	\leq C_{K, l}\delta_m.
		\]
		Arguing as in \cite[proof of Lemma 3.14]{Li}, for all $x\in K$ except for a subset with volume $o(1)$, on the spheres $\partial D_l(x)$ we have 
		$|\Phi|\geq m/2$, hence the RHS error in
		(\ref{eqn:sphere-chern-error}), integrated over the corresponding centres
		$x\in K$, is at most $C_{K,l}\delta_m/m$.
		Let $\mathcal G\subset K$ consist of the centres such that $\partial D_l(x)$ 
		satisfy $|\Phi|\geq m/2$ and have Chern number zero.
		The preceding error estimate and $\int_K|N_l| \leq C_{K,l}\delta_m$,
		then imply
		$\Vol(K\setminus\mathcal G)\leq C_{K, l}\delta_m+o(1)=o(1)$.
		Hence, by H\"older's inequality,
		\[
		\int_K|N_l| d\Vol_M
		\leq C_{K, l}\delta_m/m
		+C_{K,l}\delta_m\Vol(K\setminus\mathcal G)^{1/n}
		=o(\delta_m).
		\]

		Choose $K\Subset B$ containing the support of $\xi$.
		Define the convolution in the first three coordinates by
		\[
		\tilde{\xi}(x)=\frac{3}{4\pi l^3}
		\int_{\{z\in\R^3: |z|<l\}} \xi(x-(z,0))dz.
		\]
		Then $\norm{ \tilde{\xi}-\xi}_\infty\leq C_\xi l$.
		After exchanging the order of integration,
		$|\int_B J\wedge\tilde{\xi}|
		\leq C_\xi  l^{-3}\int_K|N_l|d\Vol_M$. Thus
		\[
		\left|\int_B J\wedge\xi\right|
		\leq C_\xi l^{-3}\int_K|N_l|d\Vol_M
		+C_\xi l\int_B|J|d\Vol_M.
		\]
		For each fixed $l$, the first term is $o(\delta_m)$, while
		$\int_B|J|d\Vol_M\leq C\delta_m$. Consequently,
		$\limsup_{m\to\infty}\frac{\left|\int_B J\wedge\xi\right|}{\delta_m}\leq C_\xi l$.
		Letting $l\to0$ proves the claim for fixed smooth test forms.
		
		Now choose a smooth compactly supported cutoff $0\leq\eta\leq1$ on
		$B$ with $\eta=1$ on $B'$. Since $2\pi J\wedge\Theta=d\mu_\kappa$,
		\[
		\mu_\kappa(B')\leq\int_B\eta d\mu_\kappa
		=2\pi\int_B J\wedge\eta\Theta=o(\delta_m).
		\]
		The Bianchi identity, the Cauchy-Schwarz inequality and
		$m|\nabla_A\Phi_\kappa|^2 d\Vol_M\leq C d\mu_\kappa$ now give
		\[
		\int_{B'}|J| d\Vol_M
		\leq C\left(\mu_\kappa(B')\frac{1}{m}
		\int_B|F_A|^2 d\Vol_M\right)^{1/2}=o(\delta_m).
		\]
	\end{proof}

	We also get a quantitative estimate for
	test forms whose support meets $\Sigma$.

	\begin{cor}\label{cor:regularised-current-test}
		Fix a compact domain $K$ containing $T_{2r_0}$. For every Lipschitz
		$(n-3)$-form $\xi$ supported in $K$, we have
		\begin{equation}\label{eqn:regularised-current-convergence-rate}
			\left|2\pi\int_M J\wedge\xi-2\pi Q\int_\Sigma\xi\right|
			\leq\frac{C_K}{m}\norm{\xi}_{W^{1,\infty}(M)}
			\sqrt{\mathcal E^t+D^2}.
		\end{equation}
	\end{cor}

	\begin{proof}
		Write $J^{nnn}$ for the purely normal component of $J$.
		The Cauchy-Schwarz inequality, the definition of $D$ and
		Prop. \ref{prop:background-energy} give
		\[
		\int_{T_{r_0}}|y||J| d\Vol_M
		+\int_{K\setminus T_{r_0}}|J| d\Vol_M\leq C_KD/m.
		\]
		Each component of $J-J^{nnn}$ contains a tangential derivative
		of $\Phi$ or a curvature component with a tangential index.
		The definition of $\mathcal E^t$ and the bound for the total
		weighted energy therefore give
		\[
		\int_{T_{r_0}}|J-J^{nnn}| d\Vol_M
		\leq\frac{C}{m}\sqrt{\mathcal E^t}.
		\]
		The proof of Lemma \ref{lem:normal-energy-flux}, applied to
		$T_{r_0}\setminus T_{r_0/2}$, also gives
		$\norm{N_{r_0}-Q}_{L^1(\Sigma)}\leq Cm^{-2}(\mathcal E^t+D^2)$.
		Replace the tangential component of $\xi$ by
		$\pi^*(\xi|_\Sigma)$ and integrate along the normal fibres. We obtain
		\[
		\begin{split}
			\left|\int_M J\wedge\xi-Q\int_\Sigma\xi\right|
			&\leq C_K\norm{\xi}_{W^{1,\infty}(M)}
			\left(\frac{D+\sqrt{\mathcal E^t}}{m}
			+\frac{\mathcal E^t+D^2}{m^2}\right)\\
			&\leq\frac{C_K}{m}\norm{\xi}_{W^{1,\infty}(M)}
			\sqrt{\mathcal E^t+D^2}.
		\end{split}
		\]
		The last inequality uses $\mathcal E^t+D^2\leq Cm^2$, which
		follows from (\ref{eqn:kappa-hessian-form}),
		(\ref{eqn:regularised-measure-total-mass}) and Prop. \ref{prop:background-energy}.
	\end{proof}

	Choose smooth radial cutoff functions $0\leq\chi_r\leq1$
	independently of $m$ and uniformly over the calibrated family, with $\chi_r=1$
	on $T_{r/2}$, supported in $T_r$, and satisfying
	$|d\chi_r|\leq C/r$ and $|\nabla^2\chi_r|\leq C/r^2$.
	Write $\chi=\chi_{r_0}$. The following lemma decomposes the truncated measure $\chi^2 \mu_\kappa$ into its main part and a remainder, and estimates the Green potential of its main term.


	\begin{lem}\label{lem:measure-flux-comparison}
		There is a measure $0\leq\nu\leq\chi^2\mu_\kappa$ whose pushforward
		under $\pi$ has a uniformly bounded density and such that
		\begin{gather}
			(\mu_\kappa-\nu)(M)
			\leq Cm^{-2}(\mathcal E^t+D^2),
			\label{eqn:regularised-measure-truncation}\\
			\norm{G\nu+h}_{L^2(M)}^2
			\leq Cm^{-1}\sqrt{\mathcal E^t+D^2}.
			\label{eqn:measure-Green-comparison}
		\end{gather}
	\end{lem}

	\begin{proof}
		Define $q$ by $\pi_*(\chi^2\mu_\kappa)=q d\Vol_\Sigma$.
		Since $\int|\nabla^n\Phi|_\kappa^2 d\Vol_n\leq  4\pi E^n$ and
		$d\Vol_M\leq2 d\Vol_n d\Vol_\Sigma$ in Fermi coordinates
		for sufficiently small $r_0$, we have
		\[
		q(x)\leq8\pi E^n(x)
		+2\int_{B_{r_0}(N_x\Sigma)}|\nabla^t\Phi|_\kappa^2 d\Vol_n.
		\]
		Set $\tilde{q}=\min\{q,8\pi Q\}$ and
		\[
		d\nu=\begin{cases}
			\left(\frac{\tilde{q}}{q}\circ\pi\right)\chi^2 d\mu_\kappa,
			&\text{on }T_{r_0}\cap\{q\circ\pi>0\},\\
			0,    &\text{elsewhere}.
		\end{cases}
		\]
		Then $\pi_*\nu=\tilde{q} d\Vol_\Sigma$.
		The definition of $D$ and (\ref{eqn:fibre-excess}) therefore give
		\[
		\begin{split}
			(\mu_\kappa-\nu)(M)
			&=\int_M(1-\chi^2) d\mu_\kappa
			+\int_\Sigma(q-8\pi Q)_+ d\Vol_\Sigma\\
			&\leq Cm^{-2}(D^2+\mathcal E^t)
			+C\int_\Sigma(E^n-Q)_+ d\Vol_\Sigma\\
			&\leq Cm^{-2}(\mathcal E^t+D^2),
		\end{split}
		\]
		which proves (\ref{eqn:regularised-measure-truncation}).

		We next compare $q$ with $2\pi Q$. The formula for $N_{r_0}$ and
		(\ref{eqn:normal-energy-excess}) give, by the Cauchy-Schwarz inequality,
		\[
		\left|\int_{B_{r_0}(N_x\Sigma)}|\nabla^n\Phi|_\kappa^2 d\Vol_n
		-2\pi N_{r_0}(x)\right|
		\leq C\sqrt{E^n(x)(E^n(x)-N_{r_0}(x))}.
		\]
		We now estimate the error in replacing
		$\int_{B_{r_0}(N_x\Sigma)}|\nabla^n\Phi|_\kappa^2 d\Vol_n$ by $q(x)$.
		The contribution of
		$\int_{B_{r_0}(N_x\Sigma)}|\nabla^t\Phi|_\kappa^2 d\Vol_n$
		is at most $Cm^{-2}\mathcal E^t$ in $L^1(\Sigma)$. The cutoff and the volume
		error in (\ref{eqn:fermi-metric}) contribute at most $Cm^{-2}D^2$.
		Thus
		\begin{equation}\label{eqn:fibre-density-l1}
			\begin{split}
				\norm{q-2\pi Q}_{L^1(\Sigma)}
				&\leq C\int_\Sigma\sqrt{E^n(E^n-N_{r_0})} d\Vol_\Sigma\\
				&\quad+2\pi\norm{N_{r_0}-Q}_{L^1(\Sigma)}
				+Cm^{-2}(\mathcal E^t+D^2)\\
				&\leq Cm^{-1}\sqrt{\mathcal E^t+D^2}.
			\end{split}
		\end{equation}
		For the last inequality, we applied the Cauchy-Schwarz inequality and the
		bounds for $E^n$, $E^n-N_{r_0}$ and $N_{r_0}-Q$ proved in
		Lemma \ref{lem:normal-energy-flux}; the term $m^{-2}(\mathcal E^t+D^2)$
		is absorbed using $\mathcal E^t+D^2\leq Cm^2$.

		By construction,
		$|\tilde{q}-2\pi Q|\leq|q-2\pi Q|$.
		Also, $\nu\leq\mu_\kappa$ implies
		$\int_{T_{r_0}}|y|^2 d\nu\leq D^2/m^2$.
		Since $h=-G(2\pi Q d\Vol_\Sigma)$, Lemma \ref{lem:Green-comparison}
		implies
		\[
		\norm{G\nu+h}_{L^2(M)}^2 \leq C\norm{\tilde{q}-2\pi Q}_{L^1(\Sigma)}
		+C\left(\int_{T_{r_0}}|y|^2 d\nu\right)^{1/2} \leq Cm^{-1}\sqrt{\mathcal E^t+D^2}.
		\]
		This proves (\ref{eqn:measure-Green-comparison}).
	\end{proof}
	
	Now we prove a crude bound for the horizontal part of the energy, based on a lower bound of the normal energy integral via a mollified version of the Bogomolny trick.

	\begin{prop}\label{prop:normal-flux-energy}
		For every fixed compact set $K\subset M\setminus\Sigma_0$,
		\begin{gather}
			\mathcal E^t\leq C(D^2+m),\notag\\
			\begin{split}
				&\int_{T_{r_0}}\bigl(|F^{tn}|^2+|F^{tt}|^2+|\nabla^t\Phi|^2+|y|^2|F_A|^2\bigr) d\Vol_M\\
				&\qquad+\int_K\bigl(|F_A|^2+|\nabla_A\Phi|^2\bigr) d\Vol_M
				\leq C_K(1+D^2/m).
			\end{split}\label{eqn:coarse-energy}
		\end{gather}
		The constants are uniform for $\Sigma_a$.
		Moreover, for every fixed $0<r\leq r_0/2$,
		\begin{equation}\label{eqn:normal-flux-bound}
			\int_{T_{2r}\setminus T_r}|J| d\Vol_M
			+\sup_{R\in[r,2r]}\norm{N_R-Q}_{L^1(\Sigma)}
			+\mu_\kappa(M\setminus T_r)
			=o(m^{-1}+D^2/m^2).
		\end{equation}
	\end{prop}

	\begin{proof}
		Choose a fixed compact domain $\Omega$ containing $T_{2r_0}$ and
		$K$. Within this proof write
		\[
		\mathcal E=
		\int_{T_{r_0}}\bigl(|F^{tn}|^2+|F^{tt}|^2+|\nabla^t\Phi|^2\bigr) d\Vol_M
		+\int_{\Omega\setminus T_{r_0}}\bigl(|F_A|^2+|\nabla_A\Phi|^2\bigr) d\Vol_M.
		\]
		We prove $\mathcal E\leq C_\Omega(1+D^2/m)$ by subtracting a
		lower bound for the normal energy from the total energy on $\Omega$.

		\noindent\emph{Step 1: Bound the Higgs potential and energy.}
		The idea is to replace the normalised Dirichlet energy density measure
		$m^{-1}|\nabla_A\Phi|^2 d\Vol_M$ by the more localised measure
		$\mu_\kappa$, and then analyse its Green potential through the
		decomposition in Lemma \ref{lem:measure-flux-comparison}.
		The Poisson equation, together with $h_\kappa\to0$ at infinity,
		gives $-h_\kappa=G\mu_\kappa$. Testing the Poisson equations for
		$h_\kappa$ and $(|\Phi|^2-m^2)/(2m)$ against a smooth compactly
		supported test function $\psi$ and integrating by parts, we obtain
		\begin{equation}\label{eqn:Higgs-energy-measure-comparison}
			\begin{split}
				\left|\int_M\psi|\nabla_A\Phi|^2 d\Vol_M
				-m\int_M\psi d\mu_\kappa\right|
				&=m\left|\int_M(\Lap\psi)
				\left(\frac{|\Phi|^2-m^2}{2m}-h_\kappa\right)d\Vol_M\right|\\
				&\leq2\int_M|\Lap\psi|h_\kappa^2 d\Vol_M.
			\end{split}
		\end{equation}
		The last inequality follows from (\ref{eqn:Higgs-scalar-comparison}).
		
		Lemma \ref{lem:measure-flux-comparison} provides $0\leq\nu\leq\mu_\kappa$
		supported in $T_{r_0}$ with bounded pushforward density and
		\[
		(\mu_\kappa-\nu)(M)
		\leq Cm^{-2}(\mathcal E^t+D^2)
		\leq C(m^{-1}\mathcal E+m^{-2}D^2).
		\]
		The second inequality uses $m^{-1}\mathcal E^t\leq C\mathcal E$,
		which follows from $|X|_\kappa^2\leq Cm^{-1}|X|^2$.
		The bounds (\ref{eqn:curvature-energy-on-compact-sets}) and
		(\ref{eqn:regularised-measure-total-mass})   give $\mathcal E\leq C_\Omega m$,
		while the definition of $D$ and (\ref{eqn:regularised-measure-total-mass})
		give $D^2\leq Cm^2$. Thus $\mathcal E^t+D^2\leq Cm^2$, and
		(\ref{eqn:green-potential-submanifold-l2}) and (\ref{eqn:measure-Green-comparison}) give
		\[
		\norm{G\nu}_2\leq\norm{G\nu+h}_2+\norm{h}_2\leq Cm^{-1/2}(\mathcal      E^t+D^2)^{1/4}+C\leq C.
		\]
		Together with $0\leq G(\mu_\kappa-\nu)\leq-h_\kappa\leq m$,
		(\ref{eqn:bounded-Green-l2}) therefore gives
		\begin{equation}\label{eqn:regularised-higgs-global-l2}
			\begin{split}
				\int_Mh_\kappa^2 d\Vol_M
				&\leq C+C m^{(n-4)/(n-2)}
				(m^{-1}\mathcal E+m^{-2}D^2)^{n/(n-2)}\\
				&\leq C+C m^{-2/(n-2)}(\mathcal E+D^2/m),
			\end{split}
		\end{equation}
		where the second inequality uses $\mathcal E+D^2/m\leq C_\Omega m$.
		For a fixed compact set $K\subset M\setminus\Sigma_0$, choose a smooth
		cutoff $0\leq\eta\leq1$ equal to one on $K$ and compactly supported
		in $M\setminus\Sigma_0$. Equations (\ref{eqn:Higgs-energy-measure-comparison})
		and (\ref{eqn:regularised-higgs-global-l2}), together with the definition of $D$, give
		\begin{equation}\label{eqn:higgs-energy-on-compact-sets}
			\begin{split}
				\int_K|\nabla_A\Phi|^2 d\Vol_M
				&\leq m\int_M\eta d\mu_\kappa
				+2\int_M|\Lap\eta|h_\kappa^2 d\Vol_M\\
				&\leq C_Km\int_M w d\mu_\kappa
				+C_K\bigl[1+m^{-2/(n-2)}(\mathcal E+D^2/m)\bigr]\\
				&\leq C_K(1+D^2/m)+C_Km^{-2/(n-2)}\mathcal E.
			\end{split}
		\end{equation}
		For $\psi=\chi^2|y|^2$, the Laplacian is bounded independently of
		$r_0$. Applying (\ref{eqn:Higgs-energy-measure-comparison}) with this test function
		and using (\ref{eqn:regularised-higgs-global-l2}), we obtain
		\begin{equation}\label{eqn:higgs-energy-second-moment}
			\int_{T_{r_0}}\chi^2|y|^2|\nabla_A\Phi|^2 d\Vol_M
			\leq C(1+D^2/m)+C m^{-2/(n-2)}\mathcal E.
		\end{equation}

		\noindent\emph{Step 2: Control the normal flux.}
		For every fixed $0<r\leq r_0/2$, the unweighted inequality
		(\ref{eqn:normal-component-bound}) and
		(\ref{eqn:higgs-energy-on-compact-sets}) give
		\begin{equation}\label{eqn:annular-curvature-bound}
			\int_{T_{4r}\setminus T_{r/4}}|F_A|^2 d\Vol_M
			\leq C_r(1+D^2/m+\mathcal E).
		\end{equation}
		Moreover,
		\[
		m\int_{T_{4r}\setminus T_{r/4}}|\nabla_A\Phi_\kappa|^2 d\Vol_M
		\leq C\mu_\kappa(T_{4r}\setminus T_{r/4})\leq C_rD^2/m^2.
		\]
		Lemma \ref{lem:relative-current-vanishing} and the preceding bounds give
		\[
		\begin{split}
			&\mu_\kappa(T_{2r}\setminus T_{r/2})
			+\int_{T_{2r}\setminus T_{r/2}}|J| d\Vol_M\\
			&\quad\leq o(1)\int_{T_{4r}\setminus T_{r/4}}
			\bigl(m|\nabla_A\Phi_\kappa|^2+m^{-1}|F_A|^2\bigr) d\Vol_M\\
			&\quad=o\bigl((1+\mathcal E)/m+D^2/m^2\bigr).
		\end{split}
		\]
		
		Together with (\ref{eqn:normal-flux-quantitative}), these estimates imply
		\begin{equation}\label{eqn:annular-current-flux-bound}
			\int_{T_{2r}\setminus T_{r/2}}|J| d\Vol_M
			+\sup_{R\in[r/2,2r]}\norm{N_R-Q}_{L^1(\Sigma)}
			=o\bigl((1+\mathcal E)/m+D^2/m^2\bigr).
		\end{equation}

		\noindent\emph{Step 3: Subtract the normal energy.}
		On each normal ball $B_{r_0}$, we apply the Bogomolny trick with a cutoff function:
		\begin{equation}\label{eqn:normal-bogomolny-cutoff-identity}
			\begin{split}
				&\frac{1}{2}\int_{B_{r_0}}\chi^2
				(|F^{nn}|^2+|\nabla^n\Phi|^2) d\Vol_n\\
				&=\frac{1}{2}\int_{B_{r_0}}\chi^2
				|*_nF^{nn}-\nabla^n\Phi|^2 d\Vol_n
				-\int_{B_{r_0}}d(\chi^2)\wedge\langle\Phi,F^{nn}\rangle.
			\end{split}
		\end{equation}
		Replacing $\Phi$ by $m\Phi_\kappa$ in the last term and integrating
		over $\Sigma$ gives
		\[
		\begin{split}
			&-\int_\Sigma\int_{B_{r_0}(N_x\Sigma)}
			d(\chi^2)\wedge\langle m\Phi_\kappa,F^{nn}\rangle d\Vol_\Sigma\\
			&\quad=-2\pi m\int_{r_0/2}^{r_0}
			\frac{d}{dR}\bigl(\chi(R)^2\bigr)
			\int_\Sigma N_R d\Vol_\Sigma d R\\
			&\quad=2\pi mQ\Vol(\Sigma)+o(1+D^2/m+\mathcal E).
		\end{split}
		\]
		Since $|m\Phi_\kappa-\Phi|\leq-2h_\kappa$, Young's inequality,
		(\ref{eqn:regularised-higgs-global-l2}) and the curvature bound in the annulus
		in Step 2 bound the error in this replacement by
		\[
		\varepsilon\mathcal E+C_\varepsilon(1+ D^2/m)
		+C_\varepsilon m^{-2/(n-2)}\mathcal E.
		\]
		By (\ref{eqn:normal-component-bound}), converting intrinsic fibre
		volume to ambient volume has error at most
		\[
		C\int_{T_{r_0}}\chi^2|y|^2|\nabla_A\Phi|^2 d\Vol_M
		+Cr_0^2\mathcal E.
		\]
		Integrating (\ref{eqn:normal-bogomolny-cutoff-identity}) over $\Sigma$ and applying (\ref{eqn:higgs-energy-second-moment}),  we obtain
		\[
		\begin{split}
			&\int_{T_{r_0}}\chi^2\bigl(|F^{nn}|^2+|\nabla^n\Phi|^2\bigr) d\Vol_M\\
			&\quad\geq4\pi mQ\Vol(\Sigma)-C_\varepsilon(1+D^2/m)
			-(Cr_0^2+\varepsilon+o(1))\mathcal E.
		\end{split}
		\]
		The LHS plus $\mathcal E$ is at most the total energy on
		$\Omega$,  hence at most $4\pi mQ\Vol(\Sigma)+C_\Omega$ by
		(\ref{eqn:curvature-energy-on-compact-sets}) and (\ref{eqn:regularised-measure-total-mass}).
		Subtracting the lower bound, we therefore obtain
		\[
		\mathcal E\leq C_\varepsilon(1+D^2/m)
		+(Cr_0^2+\varepsilon+o(1))\mathcal E.
		\]
		With $r_0$ fixed sufficiently small, choose $\varepsilon$ small
		and then $m$ large to absorb the last term.
		
		Together with (\ref{eqn:normal-component-bound}) and
		(\ref{eqn:higgs-energy-on-compact-sets}), this bounds the full energy on
		$K$. 
		The same component estimate and (\ref{eqn:higgs-energy-second-moment})
		bound $\int_{T_{r_0}}|y|^2|F_A|^2 d\Vol_M$; outside
		$T_{r_0/2}$, apply (\ref{eqn:annular-curvature-bound}) with
		$r=r_0/2$ and $\mathcal E\leq C(1+D^2/m)$.
		This proves (\ref{eqn:coarse-energy}).

		
		\noindent\emph{Step 4: The flux and the exterior mass of $\mu_\kappa$.}
		Substituting $\mathcal E\leq C(1+D^2/m)$ into
		(\ref{eqn:annular-current-flux-bound}) proves the claimed bounds
		for $J$ and $N_R-Q$.
		For the remaining estimate, the homotopy formula along the normal fibres
		provides a smooth form
		$\lambda=O(|y|)$ on $T_{2r_0}$ satisfying
		$d\lambda=\Theta-\pi^* d\Vol_\Sigma$.
		Using $2\pi J\wedge\Theta= d\mu_\kappa$ and $dJ=0$, integration
		by parts gives
		\begin{equation}\label{eqn:measure-flux-identity}
			\begin{split}
				\int_M\chi_r^2 d\mu_\kappa
				&=-2\pi\int_{r/2}^r\frac{d}{dR}\bigl(\chi_r(R)^2\bigr)
				\int_\Sigma N_R d\Vol_\Sigma d R\\
				&\quad+2\pi\int_{T_r}d(\chi_r^2)\wedge J\wedge\lambda.
			\end{split}
		\end{equation}
		The second integral is supported in $T_r\setminus T_{r/2}$.
		Since $0\leq\chi_r\leq1$ and $\chi_r=0$ on $M\setminus T_r$,
		the nonnegativity of $\mu_\kappa$ gives the first inequality below:
		\[
		\begin{split}
			\mu_\kappa(M\setminus T_r)
			&\leq\int_M(1-\chi_r^2) d\mu_\kappa\\
			&=2\pi Q\Vol(\Sigma)-\int_M\chi_r^2 d\mu_\kappa\\
			&\leq C_r\left(
			\sup_{R\in[r/2,r]}\norm{N_R-Q}_{L^1(\Sigma)}
			+\int_{T_r\setminus T_{r/2}}|J| d\Vol_M\right).
		\end{split}
		\]
		The equality uses (\ref{eqn:regularised-measure-total-mass}). For the last
		inequality, substitute (\ref{eqn:measure-flux-identity}); the endpoint
		values $\chi_r(r/2)=1$ and $\chi_r(r)=0$ ensure that the constant
		flux $Q$ cancels the term $2\pi Q\Vol(\Sigma)$.
		The bounds in (\ref{eqn:normal-flux-bound}) control both terms and complete the proof.
	\end{proof}

	\begin{rmk}\label{rmk:full-normal-current}
	    Let $0\leq\chi\leq1$ be a smooth cutoff supported in $T_{2r_0}$,
	    and write $d\Vol_M=\Jac_\Sigma d\Vol_n d\Vol_\Sigma$.
	    With $\lambda$ as in the preceding proof, we have
	    \[
	    \begin{aligned}
	    &\int_{T_{2r_0}}\chi^2\Bigl(2\Jac_\Sigma^{-1}
	    \langle\nabla^n\Phi,*_nF^{nn}\rangle-|\nabla_A\Phi|^2\Bigr)d\Vol_M\\
	    &\quad=2\pi mQ\Vol(\Sigma)-\int_M(1-\chi^2)|\nabla_A\Phi|^2d\Vol_M\\
	    &\qquad+2\int_M\langle\nabla_A\Phi\wedge F_A\rangle
	    \wedge d(\chi^2)\wedge\lambda.
	    \end{aligned}
	    \]
	    This follows by integration by parts using
	    $d\lambda=\Theta-\pi^*d\Vol_\Sigma$, the Bianchi identity
	    and the monopole equation, with the total Higgs energy evaluated
	    by (\ref{eqn:regularised-measure-total-mass}).
	\end{rmk}

	\begin{cor}\label{cor:exterior-regularity}
		Assume $D^2/m=O(1)$. After passing to a subsequence, there is a
		relatively closed set $S\subset M\setminus\Sigma_0$ of locally finite
		$\mathcal H^{n-4}$ measure such that, in local gauges on
		$M\setminus(\Sigma_0\cup S)$,
		\[
		A\to A_\infty,\qquad \Phi/m\to\tau
		\quad\text{in }C^\infty_{\mathrm{loc}}.
		\]
		Here $A_\infty$ is reducible and $\tau$ is a unit length parallel
		adjoint valued section. For every compact $K\subset M\setminus(\Sigma_0\cup S)$
		and every $j\geq0$,
		\[
		\sup_K\bigl(|\nabla_A^jF_A|+|\nabla_A^{j+1}\Phi|\bigr)\leq C_{K,j},
		\qquad |\Phi|\geq m-C_K\quad\text{on }K.
		\]
		After a further subsequence, $|\Phi|-m$ also converges in
		$C^\infty_{\mathrm{loc}}(M\setminus(\Sigma_0\cup S))$.
	\end{cor}
	
	\begin{proof}
		By (\ref{eqn:coarse-energy}), the curvature and Higgs energy measures
		have locally bounded mass on $M\setminus\Sigma_0$. After passing to a
		subsequence, their sum converges weakly. Lemma \ref{lem:mass-independent-regularity}
		and standard compactness modulo gauge \cite[Sections 3-4]{Nakajima}
		give smooth local convergence of $A$ outside a relatively closed set $S$.
		At each point of $S$, the limiting energy of every sufficiently small
		ball is at least $\varepsilon r^{n-4}$, where $\varepsilon>0$ is the
		regularity threshold. A covering argument gives locally finite
		$\mathcal H^{n-4}$ measure.
		
		The monopole equation gives smooth convergence of $\nabla_A\Phi$
		on the regular set. Hence the weak energy limit is the sum of the
		limiting energy density and a nonnegative \emph{defect measure}
		supported on $S$.
		
		The bound for $|d|\Phi||$ and Prop. \ref{prop:background-energy}
		give $|\Phi|\geq m-C_K$ on each compact subset of the regular set.
		Differentiating $|\Phi|$ gives uniform bounds for all derivatives of
		$|\Phi|-m$. A diagonal subsequence therefore gives the claimed smooth
		convergence of $\Phi/m$ and $|\Phi|-m$.
		Since $|\Phi|/m\to1$ and $|\nabla_A\Phi|/m\to0$, the limit $\tau$
		has unit length and is parallel, so $A_\infty$ is reducible.
	\end{proof}

	\subsection{Comparison with the abelian Higgs field}
	\label{sect:abelian-higgs-comparison}

	The preceding energy bound gives an $L^2$ estimate for
	$h_\kappa-h$ and $|\Phi|-m-h$.

	\begin{prop}\label{prop:relative-scalar-l2}
		For every $\delta>0$,
		\begin{equation}\label{eqn:relative-scalar-l2}
			\norm{h_\kappa-h}_{L^2(M)}^2
			\leq\delta m^{-1}\mathcal E^t+C_\delta m^{-1}D^2.
		\end{equation}
		The same bound holds with $h_\kappa$ replaced by $|\Phi|-m$.
		If $\mathcal E^t=O(D^2)$ and $D\to\infty$, then
		\[
		\begin{split}
			\norm{h_\kappa-h}_{L^2(M)}^2+\norm{|\Phi|-m-h}_{L^2(M)}^2&=o(D^2/m),\\
			\norm{h_\kappa+m-|\Phi|}_{L^1(M)}&=o(D^2/m^2).
		\end{split}
		\]
	\end{prop}
	
	\begin{proof}
		Recall from the proof of Prop. \ref{prop:normal-flux-energy} that
		$\mathcal E^t+D^2\leq Cm^2$.
		Let $\nu$ be the measure in Lemma \ref{lem:measure-flux-comparison}.
		Since $-h_\kappa=G\mu_\kappa$, we have
		\[
		\begin{split}
			\norm{h_\kappa-h}_{L^2(M)}^2
			&\leq2\norm{G\nu+h}_{L^2(M)}^2
			+2\norm{G(\mu_\kappa-\nu)}_{L^2(M)}^2\\
			&\leq\frac{C}{m}\sqrt{\mathcal E^t+D^2}
			+C m^{-2/(n-2)}\frac{\mathcal E^t+D^2}{m}.
		\end{split}
		\]
		Here the first term is bounded by (\ref{eqn:measure-Green-comparison});
		the second uses (\ref{eqn:regularised-measure-truncation}), (\ref{eqn:bounded-Green-l2})
		and the bounds $0\leq G(\mu_\kappa-\nu)\leq m$ and $\mathcal E^t+D^2\leq Cm^2$.
		Young's inequality and $D\geq1$ prove (\ref{eqn:relative-scalar-l2})
		for sufficiently large $m$. If $\mathcal E^t=O(D^2)$ and $D\to\infty$,
		the same calculation gives
		\[
		\frac{m}{D^2}\norm{h_\kappa-h}_{L^2(M)}^2
		\leq\frac{C}{D}+Cm^{-2/(n-2)}\to0.
		\]
		
		To pass from $h_\kappa$ to $|\Phi|-m$, it suffices to consider
		$\{|\Phi|\leq m/2\}$, where $h_\kappa\leq-m/2$.
		On its intersection with $\{h\geq-m/4\}$, we have
		$|h_\kappa-h|\geq m/4$. The remaining part lies in
		$\{h<-m/4\}\subset T_{C/m}$, which has volume $O(m^{-3})$. Thus
		\begin{equation}\label{eqn:small-Higgs-volume}
			\Vol\{|\Phi|\leq m/2\}
			\leq\frac{C}{m^3}+\frac{C}{m^2}\norm{h_\kappa-h}_{L^2(M)}^2
			\leq\frac{C}{m^3}(\mathcal E^t+D^2).
		\end{equation}
		Since $0\leq h_\kappa+m-|\Phi|\leq m$ and this difference vanishes
		where $|\Phi|\geq m/2$,
		\[
		\begin{split}
			&\norm{h_\kappa+m-|\Phi|}_{L^2(M)}^2
			+m\norm{h_\kappa+m-|\Phi|}_{L^1(M)}\\
			&\quad\leq2m^2\Vol\{|\Phi|\leq m/2\}
			\leq C\norm{h_\kappa-h}_{L^2(M)}^2+C/m.
		\end{split}
		\]
		Together with $|\Phi|-m-h=(h_\kappa-h)-(h_\kappa+m-|\Phi|)$,
		this proves the stated $L^2$ bound for $|\Phi|-m-h$, after adjusting
		$\delta$ and using $D\geq1$. If $\mathcal E^t=O(D^2)$ and $D\to\infty$,
		the additional $C/m$ is $o(D^2/m)$, so the same estimate also gives
		both remaining limits.
	\end{proof}
	
	Away from the zero locus of $\Phi$, we define the real 2-form $F_\Phi$ by
	\[
	F_\Phi=-\frac{1}{2|\Phi|}\Tr(\Phi F_A).
	\]
	The volume estimate
	(\ref{eqn:small-Higgs-volume}) allows us to remove the regularisation
	in Cor. \ref{cor:regularised-current-test}.

	\begin{cor}\label{cor:current-test}
		Assume $D^2/m=O(1)$ and fix a compact domain $K$ containing
		$T_{2r_0}$. For every Lipschitz $(n-3)$-form $\xi$ supported in $K$,
		\begin{equation}\label{eqn:abelian-curvature-current-convergence}
			\left|\int_M(dF_\Phi-2\pi Q[\![\Sigma]\!])\wedge\xi\right|
			\leq\frac{C_K}{m}\norm{\xi}_{W^{1,\infty}(M)}
			\sqrt{\mathcal E^t+D^2}.
		\end{equation}
		The LHS is understood in the distributional sense.
	\end{cor}
	
	\begin{proof}
		The difference $F_\Phi-\langle\Phi_\kappa,F_A\rangle$ is supported
		where $|\Phi|\leq m/2$ and is bounded in norm by $|F_A|$.
		By the Cauchy-Schwarz inequality, (\ref{eqn:small-Higgs-volume}) and
		Prop. \ref{prop:background-energy},
		\[
		\norm{F_\Phi-\langle\Phi_\kappa,F_A\rangle}_{L^1(K)}
		\leq\Vol\{|\Phi|\leq m/2\}^{1/2}\norm{F_A}_{L^2(K)}
		\leq\frac{C_K}{m}\sqrt{\mathcal E^t+D^2}.
		\]
		Pairing this difference with $d\xi$ and applying
		Cor. \ref{cor:regularised-current-test} proves the assertion.
	\end{proof}

	\begin{lem}\label{lem:exterior-small-Higgs-volume}
		For every fixed $0<r\leq r_0$,
		\begin{equation}\label{eqn:exterior-small-higgs-volume}
			\Vol\bigl(\{|\Phi|\leq m/2\}\setminus T_r\bigr)
			\leq C_r(D^2/m^3)^{n/(n-2)}.
		\end{equation}
	\end{lem}
	
	\begin{proof}
		Write
		\[
		-h_\kappa(x)=\int_{T_{r/2}}G(x,z)d\mu_\kappa(z)
		+\int_{M\setminus T_{r/2}}G(x,z)d\mu_\kappa(z).
		\]
		The first integral is uniformly bounded outside $T_r$, while the
		measure in the second has mass at most $C_rD^2/m^2$ by the definition
		of $D$. Since $-h_\kappa\geq m/2$ where $|\Phi|\leq m/2$, the second
		integral exceeds $m/4$ on $\{|\Phi|\leq m/2\}\setminus T_r$ for large $m$.
		Applying (\ref{eqn:weak-Green-bound}) proves the assertion.
	\end{proof}

	\section{Singular abelian $G_2$ and Calabi-Yau monopoles}
	\label{sect:singular-abelian-monopoles}

	Now we study the case $D^2\lesssim m$. The coarse energy bound gives smooth local convergence modulo gauge away from $\Sigma_0$ and a possible exceptional set. We show that the limiting abelian connection extends to a line bundle $L$ over $M\setminus\Sigma_0$.  
	This fits into a family of abelian solutions with Dirac singularity along  each member $\Sigma_a$
	of the deformation family of calibrated submanifolds.  This provides the local framing data needed to define Fueter sections.

	We then discuss the relative second Chern class, and prove a relative Chern-Weil formula, which captures the total energy after subtracting off the contribution from the abelian solutions.  This formula identifies a topological quantity $C_{top}$, and we give a vanishing  criterion in terms of the bundle data, which in particular applies to the expected gluing situation of Donaldson-Segal programme.

	
	\subsection{Existence and local behaviour}
	\label{sect:existence-local-behaviour}

	When $D^2/m=O(1)$, Cor. \ref{cor:exterior-regularity} supplies a
	limiting circle bundle and connection on $M\setminus(\Sigma_0\cup S)$,
	where $S$ is the exceptional set. We identify its curvature with a
	singular abelian solution and then extend the bundle and connection
	across $S$.

	\begin{prop}\label{prop:exterior-identification}
		Assume $D^2/m=O(1)$. After passing to a subsequence, the limiting
		circle bundle and connection in Cor. \ref{cor:exterior-regularity}
		extend to a line bundle $L\to M\setminus\Sigma_0$ with a unitary
		connection with curvature $if^0$, where $(f^0,h^0)$ is a singular
		abelian solution with source $2\pi Q[\![\Sigma_0]\!]$.
		On $L$, the connection is determined by $f^0$ up to unitary gauge.
	\end{prop}
	
	\begin{proof}
		By Prop. \ref{prop:normal-flux-energy}, the energy is bounded on compact subsets of
		$M\setminus\Sigma_0$ when
		$D^2/m=O(1)$. Write $\theta_m$ for the harmonic corrections in
		Thm. \ref{thm:large-mass-limit}. On a fixed exterior
		open set, both $-\frac{1}{2m}\Tr(\Phi F_A)$ and
		$-\frac{1}{2m}\Tr(\Phi F_A)+\theta_m$ have bounded $L^1$ norm.
		Since all norms on the finite dimensional space of global $L^2$
		harmonic 2-forms are equivalent, $\theta_m$ is bounded in $L^2(M)$.
		After passing to a subsequence, these harmonic corrections converge
		in this finite dimensional space. Thm. \ref{thm:large-mass-limit}
		therefore gives
		\[
		-\frac{1}{2m}\Tr(\Phi F_A)\to f^0,\qquad
		\frac{|\Phi|^2-m^2}{2m}\to h^0
		\quad\text{in }L^1_{\mathrm{loc}}.
		\]
		Subtracting the limiting harmonic form preserves the singular
		abelian equations by Lemma \ref{lem:ac-harmonic-forms}.
		On $M\setminus(\Sigma_0\cup S)$,
		$f^0$ is the real curvature of the limiting circle connection.
		Compact 2-cycles in $M\setminus\Sigma_0$ can be perturbed off $S$,
		so $[f^0/(2\pi)]$ is integral.
		
		Since $S$ has codimension at least four and $\Sigma_0$ has
		codimension three,
		\[
		\pi_1(M\setminus(\Sigma_0\cup S))\cong\pi_1(M\setminus\Sigma_0)\cong\pi_1(M).
		\]
		Choose a line bundle on $M\setminus\Sigma_0$ with a unitary
		connection with curvature $if^0$. On the regular set, it differs from
		the limit by a flat unitary line bundle, which extends across $S$
		by the first isomorphism. Tensoring with this flat bundle gives the desired extension $L$.
		
		Since $M$ is Ricci-flat with
		Euclidean volume growth, $\pi_1(M)$ is finite \cite{AndersonRicci}.
		Thus $H^1(M\setminus\Sigma_0;\R)=0$, so on $L$ the curvature $if^0$
		determines the connection up to unitary gauge.
	\end{proof}
	
	We transport $L$ and its connection by the fixed ambient isotopy, which
	is the identity outside a compact set.


	\begin{prop}\label{prop:abelian-existence}
		For each small deformation $\Sigma_a$ of the calibrated submanifold, there are
		real 2-forms
		$f^a$ and functions $h^a$, smooth on $M\setminus\Sigma_a$, satisfying
		\begin{equation}\label{eqn:abelian-family}
			\begin{cases}
				df^a=2\pi Q[\![\Sigma_a]\!],\\
				f^a\wedge*\varphi=*dh^a,
			\end{cases}
			\qquad\text{resp.}\qquad
			\begin{cases}
				df^a=2\pi Q[\![\Sigma_a]\!],\\
				f^a\wedge\Re\Omega=*dh^a,\\
				f^a\wedge\omega^2=0
			\end{cases}
		\end{equation}
		distributionally on $M$, with $h^a\to0$ at infinity.
		Here $f^a$ is the real curvature and $h^a$ the Higgs field of a
		singular abelian monopole on the transported line bundle.
		After pullback by the fixed isotopy, the solutions and the coefficients
		in their local expansions depend smoothly on $a$.
	\end{prop}
	
	\begin{proof}
		Set
		\[
		h^a=-G(2\pi Q d\Vol_{\Sigma_a}),\qquad
		\Lap h^a=2\pi Q d\Vol_{\Sigma_a}.
		\]
		This is the unique solution of the scalar equation tending to zero
		at infinity.
		
		\noindent\emph{Step 1: Construct the curvature form.}
		Let $k^a$ be the pullback of $f^0$ by the inverse of the ambient
		isotopy fixed in the introduction. Then
		$dk^a=2\pi Q[\![\Sigma_a]\!]$ and $k^a-f^0$ is supported in a compact set independent of $a$. It is locally $L^p$ for $1<p<3/2$.
		Let $\Lap_H=dd^*+d^*d$, so $\Lap_H=-\Lap$ on functions.
		For fixed sufficiently small $\delta>0$, we solve
		\[
		\Lap_H\alpha^a=d^*(k^a-f^0),\qquad
		\alpha^a=O(r^{2-n+\delta})\quad\text{at infinity},
		\]
		where $r$ is the radial coordinate on the asymptotically conical end.
		To handle the distributional source, apply a local elliptic
		parametrix on a fixed neighbourhood of its support. This produces a
		compactly supported $W^{1,p}$ 1-form satisfying the equation up to a
		smooth compactly supported error. We correct this error by solving the Hodge
		Laplace equation on 1-forms in weighted spaces, applying
		\cite[Lem. 6.4]{Li} with weight $-n+\delta$.
		
		Since $d^*$ commutes with the Hodge Laplacian, $d^*\alpha^a$
		is harmonic and hence smooth by elliptic regularity. Since
		$d^*\alpha^a\to0$ at infinity, the maximum principle gives
		$d^*\alpha^a=0$. Hence
		\[
		f^a=k^a-d\alpha^a,\qquad
		df^a=2\pi Q[\![\Sigma_a]\!],\qquad d^*f^a=0.
		\]
		Since $f^a-k^a$ is exact, $f^a$ and $k^a$ have the same periods. Subtracting
		$i\alpha^a$ from the transported connection on the line bundle yields a connection
		with curvature $if^a$.
		
		\noindent\emph{Step 2: Recover the abelian monopole equations.}
		Write $\delta_{\Sigma_a}$ for the scalar distribution defined by
		$\langle\delta_{\Sigma_a},u\rangle=\int_{\Sigma_a}u d\Vol_{\Sigma_a}$.
		Thus $\Lap_Hh^a=-2\pi Q\delta_{\Sigma_a}$.
		In the $G_2$ case, we claim
		\[
		*\bigl(d^*[\![\Sigma_a]\!]\wedge*\varphi\bigr)
		=-d\delta_{\Sigma_a}.
		\]
		Indeed, for a smooth   compactly supported test 1-form $\eta$, write
		$X=\eta^\sharp$ and let $\nu_1,\nu_2,\nu_3$ be a local orthonormal
		normal frame along $\Sigma_a$. Then
		\[
		\begin{aligned}
			\bigl\langle *(d^*[\![\Sigma_a]\!]\wedge*\varphi),\eta\bigr\rangle
			&=\int_{\Sigma_a}\sum_{\alpha=1}^3
			\langle\nabla^M_{\nu_\alpha}X,\nu_\alpha\rangle d\Vol_{\Sigma_a}\\
			&=\int_{\Sigma_a}(\Div_M X-\Div_{\Sigma_a}X^t)d\Vol_{\Sigma_a}\\
			&=\int_{\Sigma_a}\Div_M X d\Vol_{\Sigma_a}
			=\langle-d\delta_{\Sigma_a},\eta\rangle.
		\end{aligned}
		\]
		Here $X^t$ is the tangential component of $X$ along $\Sigma_a$.
		The first equality uses the coassociative condition and
		$\nabla^M\varphi=0$. The second equality follows from minimality,
		and the third from integration by parts on the closed submanifold $\Sigma_a$.
		The Hodge Laplacian commutes with the bundle map
		$f\mapsto*(f\wedge*\varphi)$ induced by the parallel form $*\varphi$.
		Since $d^*f^a=0$, we obtain
		\[
		\Lap_H\bigl(*(f^a\wedge*\varphi)-dh^a\bigr)
		=2\pi Q*\bigl(d^*[\![\Sigma_a]\!]\wedge*\varphi\bigr)
		+2\pi Qd\delta_{\Sigma_a}=0.
		\]
		This distributional   1-form is smooth by elliptic regularity and
		tends to zero at infinity. Ricci flatness and the Bochner formula
		make its squared norm subharmonic, so the maximum principle implies
		$*(f^a\wedge*\varphi)-dh^a=0$, as required.
		
		In the Calabi-Yau case the corresponding identities are
		\[
		*\bigl(d^*[\![\Sigma_a]\!]\wedge\Re\Omega\bigr)
		=d\delta_{\Sigma_a},\qquad
		\bigl\langle d^*[\![\Sigma_a]\!],\omega\bigr\rangle=0.
		\]
		The same argument makes $*(f^a\wedge\Re\Omega)+dh^a$
		and $\langle f^a,\omega\rangle$ vanish. These are precisely the
		abelian monopole equation and the primitivity condition.
		
		Smooth dependence on $a$ follows by applying these fixed linear
		inverses to the smoothly varying sources, using the isotopy to identify
		the neighbourhoods of the singular sets.
	\end{proof}

	Let $\Sigma=\Sigma_a$ be our reference calibrated submanifold and write
	$(f,h)=(f^a,h^a)$.
	The standard local asymptotics of the Green function give the following bounds
	along the smooth minimal submanifold $\Sigma$.

	\begin{lem}\label{lem:bounded-reference}
		There is $h_0\in C^1(\Sigma)$ such that, for small
		$y\in N_x\Sigma\setminus\{0\}$,
		\begin{equation}\label{eqn:dirac-asymptotics}
			\begin{split}
				h(\exp_x(y))
				&=-\frac{Q}{2|y|}+h_0(x)+O(|y|),\\
				f^{nn}&=-*_n d^n\frac{Q}{2|y|}+O(1),\qquad
				f^{tn}=O(1),\quad f^{tt}=O(1).
			\end{split}
		\end{equation}
		Moreover $|\nabla(h+Q/(2|y|))|\leq C$.
		In local normal coordinates, the $O(1)$ curvature remainders in
		(\ref{eqn:dirac-asymptotics}) remain uniformly bounded after any number
		of derivatives along $\Sigma$ and in the angular variable $y/|y|$.
		The bounds are uniform in $a$ after pulling back to the fixed normal bundle.
	\end{lem}
	
	The abelian connection determines the \emph{Dirac framing} on each normal
	fibre, as follows.

	\begin{lem}\label{lem:dirac-framing}
		Let $L\to T_{r_0}(\Sigma)\setminus\Sigma$ be a line bundle with a
		unitary connection with curvature $if$. After radial parallel transport,
		the restricted connections on $L|_{\partial T_\rho(\Sigma)}$ converge
		smoothly on $S(N\Sigma)$ as $\rho\to0$. On each fibre $S(N_x\Sigma)$,
		the limiting connection is gauge equivalent to the degree-$Q$ Dirac connection.
	\end{lem}
	
	\begin{proof}
		Radial parallel transport defines a family of connections $a_\rho$
		on a fixed line bundle over $S(N\Sigma)$, where $\rho=|y|$.
		Lemma \ref{lem:bounded-reference} bounds all tangential and angular
		derivatives of the curvature remainder uniformly as $\rho\to0$.
		The leading term satisfies $\iota_{\partial_\rho}(-*_n d^n\frac{Q}{2\rho})=0$,
		so only the remainder contributes to $\partial_\rho a_\rho$.
		Hence, for every $k\geq0$ and $0<\rho_1<\rho_2$,
		\[
		\norm{a_{\rho_2}-a_{\rho_1}}_{C^k}
		\leq\int_{\rho_1}^{\rho_2}\norm{\partial_s a_s}_{C^k}d s
		\leq C_k(\rho_2-\rho_1).
		\]
		Thus $a_\rho$ converges smoothly to a connection $a_0$ as $\rho\to0$.
		
		By (\ref{eqn:dirac-asymptotics}), the restriction of $a_0$ to
		each fibre $S(N_x\Sigma)$ is gauge equivalent to the degree-$Q$
		Dirac connection. The mixed tangential and angular components of
		its curvature vanish.
	\end{proof}

	\begin{Def}\label{Def:monopole-framing}
		The limiting line bundle with connection over $S(N\Sigma)$ is the
		\emph{framing line bundle}. The fibre of the associated \emph{framed monopole moduli bundle}
		over $x\in\Sigma$ consists of gauge equivalence classes of monopoles
		of mass one and charge $Q$ on $N_x\Sigma$, with their asymptotic
		Dirac line bundles identified with the framing line bundle over
		$S(N_x\Sigma)$. The gauge transformations are required to approach the identity
		at infinity with respect to this framing.
	\end{Def}
	
	The normal bundle connection and the framing connection canonically
	induce the covariant derivative on the framed monopole moduli bundle
	used to define Fueter sections by (\ref{eqn:fueter-equation}).
	The $\SO(3)$-equivariant projection $\mathcal M_Q\to\mathcal N_Q$
	induces a projection from the framed monopole moduli bundle to
	$\underline{\mathcal N}_Q$.

	\subsection{Relative energy and the second Chern class}
	\label{sect:relative-energy-chern-class}
	
	Since the pullback of
	$\varphi$ to $\Sigma$ vanishes, radial integration gives a smooth form
	$\gamma$ on $T_{2r_0}(\Sigma)$ with
	\begin{equation}\label{eqn:calibration-primitive}
		d\gamma=\varphi,\qquad |\gamma|\leq C|y|.
	\end{equation}
	In the Calabi-Yau case replace $\varphi$ by $\omega$.
	To define $C_{\mathrm{top}}$, let $M_R$ be the truncation of $M$ at a
	large radius $R$. For a sufficiently small radius $\rho>0$, set
	$X=M_R\setminus T_\rho(\Sigma)$, with outer
	boundary $Y_R$ and inner boundary $S_\rho=\partial T_\rho(\Sigma)$.
	The prescribed identification of $E$ with $L\oplus L^{-1}$ on $Y_R$
	defines a relative Chern class
	\[
	\delta c_2(E,L\oplus L^{-1})\in H^4(X,Y_R;\Z).
	\]
	The primitive in (\ref{eqn:calibration-primitive}) determines the relative
	class $[(\varphi,\gamma)]\in H^3(X,S_\rho;\R)$.
	In the Calabi-Yau case this is
	$[(\omega,\gamma)]\in H^2(X,S_\rho;\R)$.
	The cup product lies in $H^n(X,\partial X;\R)$; its value on the
	relative fundamental class is $C_{\mathrm{top}}$.
	The definition is independent of the truncation radii and requires
	neither a connection nor an extension across $\Sigma$.
	For the reference submanifold $\Sigma_a$, write this pairing as
	$C_{\mathrm{top}}(a)$; when the reference submanifold is fixed,
	we suppress $a$.

	\begin{rmk}\label{rmk:chern-reference-dependence}
		The relative Chern class is fixed by the isotopy, while
		$[(\varphi,\gamma)]$ depends  smoothly on $a$, so $C_{\mathrm{top}}(a)$
		also depends smoothly on $a$.
		The class $[(\varphi,\gamma)]$ records periods over chains whose boundaries lie
		on $\Sigma_a$. Let $F_t$ be an ambient isotopy with
		$F_t(\Sigma_0)=\Sigma_{a(t)}$, $F_0=\Id$, and velocity $V$ at $t=0$.
		For a compact 3-chain $C$ with $\partial C\subset\Sigma_0$,
		the Cartan formula and Stokes theorem imply
		\[
		\left.\frac{d}{dt}\right|_{t=0}\int_{F_t(C)}\varphi
		=\int_C d(\iota_V\varphi)
		=\int_{\partial C}(\iota_V\varphi)|_{\Sigma_0}.
		\]
		The boundary integrand is the harmonic self-dual 2-form corresponding
		to the normal Jacobi field of this variation. Its integral need not
		vanish, even though the ambient variation $d(\iota_V\varphi)$ is exact.
		In the Calabi-Yau case, replace $\varphi$ by $\omega$ and use 2-chains.
		On the other hand, under the bundle isomorphism hypothesis of
		Prop. \ref{prop:filling-chern}, $C_{\mathrm{top}}(a)=0$ for all
		sufficiently small $a$.
	\end{rmk}
	
	We write
	\[
	c_2(A)=\frac{1}{8\pi^2}\Tr(F_A\wedge F_A),
	\]
	and show a relative version of the Chern-Weil formula for $C_{\mathrm{top}}$.
	As a caveat, the integrands below are only integrable due to cancellation effects.

	\begin{prop}\label{prop:reference-energy-identity}
		Let $(f,h)$ be the singular abelian solution associated with the
		line bundle $L$ chosen in Section \ref{sect:existence-local-behaviour}. Then
		\begin{equation}\label{eqn:reference-energy-identity}
			\int_M\bigl(|F_A|^2+|\nabla_A\Phi|^2-|f|^2+|dh|^2\bigr) d\Vol_M
			=4\pi mQ\Vol(\Sigma)+4\pi^2C_{\mathrm{top}}.
		\end{equation}
	\end{prop}
	
	\begin{proof}
		Near $\Sigma$, one  has $f^{nn}\wedge f^{nn}=0$, since the  normal
		fibres have dimension three. The estimates in
		Lemma \ref{lem:bounded-reference} therefore give $|f\wedge f|\leq C|y|^{-2}$.
		Together with (\ref{eqn:calibration-primitive}) and  smoothness of the
		original connection, this yields, for fixed $m$,
		\begin{equation}\label{eqn:inner-chern-boundary}
			\left|\int_{\partial T_\rho}
			\left\{\frac{1}{2}\Tr(F_A\wedge F_A)+f\wedge f\right\}
			\wedge\gamma\right|
			=O_m(\rho)\to0.
		\end{equation}
		
		On the asymptotically conical end, \cite[Section 2.5 and Thm. 4.3]{Li}
		and (\ref{eqn:harmonic-form-primitive-decay}) give
		$-\frac{1}{2|\Phi|}\Tr(\Phi F_A)-f^0=o(r^{-2})$.
		Moreover, \cite[Lem. 2.23]{Li} and the decay estimates for fixed $m$ imply
		\[
		(d+d^*)\left(-\frac{1}{2|\Phi|}\Tr(\Phi F_A)-f^0\right)=O_m(r^{-n-1}).
		\]
		The limiting Ricci flat cone has no nontrivial homogeneous closed
		and coclosed 2-forms of order in $(1-n,-2)$. Weighted elliptic theory
		on the AC end \cite[Appendices A--B]{FoscoloHaskinsNordstrom} therefore gives
		$-\frac{1}{2|\Phi|}\Tr(\Phi F_A)-f^0=O_m(r^{1-n+\delta})$
		for sufficiently small $\delta>0$.
		Finally, $f-f^0=O(r^{1-n+\delta})$ by
		Prop. \ref{prop:abelian-existence}, hence
		\[
		-\frac{1}{2|\Phi|}\Tr(\Phi F_A)-f=O_m(r^{1-n+\delta}).
		\]
		Since $|F_A|+|f|=O_m(r^{-2})$ and the components orthogonal to
		$\Phi$ decay exponentially, the difference $|F_A|^2-|f|^2$ is
		$O_m(r^{-n-1+\delta})$. Together with $|\nabla_A\Phi|=O_m(r^{1-n})$
		and $|dh|=O(r^{1-n})$, this proves
		\[
		\int_{\{r>R\}}\left(\bigl||F_A|^2-|f|^2\bigr|
		+|\nabla_A\Phi|^2+|dh|^2\right)d\Vol_M<\infty.
		\]
		In radial gauge, integrating the curvature difference from infinity
		shows that the original connection differs from the reducible connection
		induced by $L$ by an $O_m(r^{2-n+\delta})$ term and the pullback of a
		closed 1-form on $Y$. Since $H^1(Y;\R)=0$, this 1-form is exact and
		can be removed by a $U(1)$ gauge transformation. The Chern--Simons transgression 3-form is
		then $O_m(r^{-n+\delta})$, so its integral against $\varphi$ over
		$Y_R$ is $O_m(R^{-1+\delta})\to0$.
		
		The vanishing boundary integrals justify the Chern-Weil formula
		for the relative pairing:
		\begin{equation}\label{eqn:relative-chern}
			C_{\mathrm{top}}=\frac{1}{4\pi^2}
			\int_M\left\{\frac{1}{2}\Tr(F_A\wedge F_A)
			+f\wedge f\right\}\wedge\varphi.
		\end{equation}
		The abelian solution $(f,h)$ satisfies
		\[
		(|f|^2-|dh|^2) d\Vol_M=  -f\wedge f\wedge\varphi.
		\]
		Subtracting this identity from (\ref{eqn:chern-energy-identity}),
		integrating and applying (\ref{eqn:relative-chern}), we obtain
		\[
		\int_M\bigl(|F_A|^2-|\nabla_A\Phi|^2-|f|^2+|dh|^2\bigr) d\Vol_M
		=4\pi^2C_{\mathrm{top}}.
		\]
		Adding twice the Higgs energy to both sides and applying
		(\ref{eqn:regularised-measure-total-mass}) proves
		(\ref{eqn:reference-energy-identity}).
	\end{proof}
	
	The following topological condition ensures $C_{\mathrm{top}}=0$.

	\begin{prop}\label{prop:filling-chern}
		Suppose $E|_{M\setminus\Sigma_0}$ is isomorphic to $L\oplus L^{-1}$
		by an isomorphism extending the prescribed identification at infinity.
		Then $C_{\mathrm{top}}(a)=0$ for every sufficiently small $a$.
	\end{prop}
	
	\begin{proof}
		The ambient isotopy preserves $E$ up to a bundle isomorphism fixed
		at infinity, and transports the given isomorphism to the complement
		of $\Sigma_a$. Hence the relative second Chern class defining
		$C_{\mathrm{top}}(a)$ is zero, so its pairing is zero as well.
	\end{proof}

	\begin{rmk}[Gluing and the topological condition]\label{rmk:gluing-chern}
		The Donaldson-Segal programme also asks the converse question: given a  calibrated submanifold and a
		Fueter section of its monopole  moduli bundle, can one construct
		large mass $G_2$ (resp. Calabi-Yau) monopoles \cite[Section 6.3]{DonaldsonSegal}?
		
		The gluing data consist of the singular abelian solution $(f,h)$,
		a family of mass-one charge-$Q$ monopoles on the normal fibres
		representing the Fueter section, and identifications of their Dirac
		framings with the framing line bundle. Suppose these data define a
		smooth $SU(2)$ bundle $E_0$ extending
		$L\oplus L^{-1}\to M\setminus\Sigma$, which carries the reducible
		configuration with curvature $\diag(if,-if)$ and Higgs field
		$(m+h)\diag(i,-i)$.
		Prop. \ref{prop:filling-chern} gives $C_{\mathrm{top}}=0$ for $E_0$.
		The analytic problem is to match this configuration with the monopoles
		rescaled to mass $m$ near $\Sigma$, and perturb the resulting fields
		to an exact monopole.
		
		Adding a family of charge-$k$ transverse instantons along a compact
		associative submanifold $A$ changes the relative second Chern class
		by $k\PD[A]$, where
		$\PD[A]\in H_c^4(M;\Z)$ is the compactly supported Poincar\'e dual.
		Consequently,
		\[
		\Lap C_{\mathrm{top}} =k\int_A\varphi=k\Vol(A)>0.
		\]
		This is the contribution from codimension-four instanton bubbling
		\cite{NaberValtorta,Tian,Walpuski}. In the Calabi-Yau case, replace
		the associative submanifold $A$ by a compact complex curve and
		$\varphi$ by $\omega$.
		
	\end{rmk}


	\section{The reverse Poincar\'e inequality}
	\label{sect:reverse-Poincare}

	The main goal of this Section is to prove the following \emph{reverse Poincar\'e} type inequality, which bounds the horizontal part of the energy in terms of the normalised $L^2$-displacement  when $C_{\mathrm{top}}=0$.  (In fact, the proof controls many more technical terms which we suppress for now.) This is the crucial estimate that allows one to pass the rescaled  gauge theoretic solutions to the limit $m\to +\infty$ with uniform $W^{1,2}$-control. Similar estimates also play a central role in the companion paper \cite{LiOrriolsVortices} on the abelian Higgs equation, which in turn is inspired by the Caccioppoli estimate in \cite[Prop. 7.3]{DePhilippisHalavatiPigati}, but is instead proved by an energy competitor strategy.

	\begin{prop}\label{prop:relative-energy-bound}
		Assume $D^2=O(m)$. There are constants $c,C>0$, independent of $m$, such that
		\begin{equation}\label{eqn:horizontal-energy-topological-bound}
			c\mathcal E^t\leq mC_{\mathrm{top}}+CD^2.
		\end{equation}
	\end{prop}

	\begin{rmk}\label{rmk:coarse-reverse-poincare}
		If $D^2\geq m$, Prop. \ref{prop:normal-flux-energy} gives
		$\mathcal E^t\leq C(D^2+m)\leq CD^2$.
		Thus the reverse Poincar\'e inequality holds in this regime without
		any topological assumption.
	\end{rmk}

	
	In the abelian Higgs equation analogue, the proof of the reverse Poincar\'e inequality crucially depends on the \emph{exponential decay} of the curvature away from its concentration region near the limiting minimal surface.  This allows one to localise the error estimates and discard boundary effects, so that the concentration region is essentially decoupled from the rest of the manifold.  A major new difficulty in our case is that, unlike vortices on $\mathbb C$, monopoles on $\R^3$ have only \emph{Coulomb decay} at infinity, which is reflected in the Dirac singularity of the abelian solution along $\Sigma$ (\cf Lemma  \ref{lem:bounded-reference}):
	\[
	h=-\frac{Q}{2|y|}+O(1),\qquad
	dh=\frac{Q}{2|y|^2}d|y|+O(1),\qquad
	f=*_n d^nh+O(1).
	\]
	This means that a significant amount of energy is in fact dispersed over the rest of the  manifold, and the problem is therefore inherently more global.

	More quantitatively, if we expect to extract a Fueter section with renormalised $L^2$-displacement scale $D\sim 1$, then the reverse Poincar\'e inequality suggests that $\mathcal E^t=O(1)$, and hence
	\[
	\int_{T_{r_0}\cap\{|\Phi|\leq \frac{m}{4}\}}
	\bigl(|\nabla^t\Phi|^2+|F^{tn}|^2+|F^{tt}|^2\bigr) d\Vol_M
	=O(m^{-1}).
	\]
	This is considerably smaller than the energy in a given ball bounded away from $\Sigma$, which is of order $O(1)$. Hence to detect this effect, one must rely on very delicate \emph{cancellation mechanisms}. 

	To motivate the approach in the case $D^2=O(m)$, note that since the singular abelian solution arises as the limit of the $G_2$ (resp. CY) monopoles in $C^\infty_{\mathrm{loc}}$ away from $\Sigma_0$ and the possible exceptional set, we have the asymptote as $m\to +\infty$,
	\[
	\begin{cases}
		|\Phi| \approx    m+  h,
		\\
		F_\Phi \approx  f,
	\end{cases}
	\]
	where $F_\Phi$ is the part of $F$ along the $\Phi$ direction in the decomposition of the Lie algebra.
	Thus one should expect a lot of cancellation for $(|\Phi|-m-h, F_\Phi- f)$. Several techniques go into exploiting this cancellation:

	\begin{enumerate}
		\item  
		From the subharmonicity of $| \Phi|$, and by potential theoretic comparison between $|\Phi |-m$ and its regularised version $ h_\kappa$, one can control  the energy of $|\Phi|-m-h$, weighted by
		the squared distance to $\Sigma$, in terms of 
		$\delta\mathcal E^t/m+C_\delta D^2/m$ for some $\delta \ll 1$.  The smallness of the coefficient allows the $\delta\mathcal E^t/m$ term to be eventually absorbed.

		\item  By decomposing the geometric quantities in the Lie algebra into components parallel and orthogonal to $\Phi$, which morally can be viewed as the abelian vs. nonabelian part of the solution,  and further decomposing into tangential and normal components, 
		one can derive some Bogomolny type bounds, by taking integrals  in very special combinations which allows for singularity cancellation, \cf Prop. \ref{prop:global-normal-completion}
		and the identity in Lemma \ref{lem:relative-quadratic}, and the completing square argument in Lemma   \ref{lem:relative-energy-comparison}.

		\item The relative Chern-Weil identity from Section \ref{sect:singular-abelian-monopoles} supplies a precise cancellation between the energy of the $G_2$ (resp. CY) monopole and the singular abelian solution, modulo the topological term $C_\mathrm{top}$. We note that while both energies are infinite, their difference is well defined.

		\item  We consider some combined energy quantity $\mathcal E$, that incorporates the nonabelian part of the energy $\tilde{\mathcal E}$, as well as measuring various components of $F_\Phi- f$. This $\mathcal E$ controls $m^{-1}\mathcal E^t$ up to an error of order $D^2/m$, essentially because the regularised energy density is concentrated near the monopole cores.

		By combining the ingredients above, and absorbing the small multiple of $m^{-1}\mathcal E^t$, one can control $\mathcal E$ in terms of $C_{\mathrm{top}}$,  $D^2/m$, and a linear pairing of $F_\Phi-f $ with a special 2-form built from the singular abelian solution that makes the leading singularity cancel. This linear pairing is in turn estimated via the special cancellation features of $dF_\Phi$, which is mainly based on comparing with the Chern numbers of the $U(1)$-connection on the eigenline bundle induced by $\Phi$  (\cf Cor. \ref{cor:current-test}).

		This linear term has a sublinear bound in $\mathcal E^t$, so Young's inequality allows us to absorb it.

	\end{enumerate}




	\subsection{Weighted estimates for the Higgs norm}
	\label{sect:weighted-higgs-norm-estimates}
	
	Recall 
	that
	$h=-G(2\pi Q d\Vol_\Sigma)$ is the nonpositive Higgs field of the
	singular abelian solution.
	The equation $\nabla_A^*\nabla_A\Phi=0$ and Kato's inequality imply
	that $|\Phi|$ is subharmonic, so  $\mu=\Lap|\Phi|$ defines a nonnegative measure, which agrees with $\mu_\kappa$ outside a compact set
	for each fixed $m$ and has the same total mass $2\pi Q\Vol(\Sigma)$.

	\begin{lem}\label{lem:norm-source-moment}
		We have
		\begin{equation}\label{eqn:higgs-norm-laplacian-measure}
			|\Phi| d\mu=(|\nabla_A\Phi|^2-|d|\Phi||^2) d\Vol_M,
		\end{equation}
		and
		\begin{equation}\label{eqn:higgs-norm-measure-moment}
			\int_M w d\mu\leq Cm^{-2}D^2.
		\end{equation}
	\end{lem}

	\begin{proof}
		To justify (\ref{eqn:higgs-norm-laplacian-measure}) at zeros, apply the Higgs equation
		to $s_\varepsilon=(|\Phi|^2+\varepsilon^2)^{1/2}$:
		\[
		s_\varepsilon\Lap s_\varepsilon
		=|\nabla_A\Phi|^2-|ds_\varepsilon|^2\geq0.
		\]
		The positive measures $\Lap s_\varepsilon$ have locally bounded
		mass and converge weakly to $\mu$.  Uniform convergence of
		$s_\varepsilon$ and strong local $L^2$ convergence of its
		derivatives imply (\ref{eqn:higgs-norm-laplacian-measure}).
		
		To compare the moments of $\mu$ and $\mu_\kappa$, we introduce the  weight function
		$
		\tilde{w}=(1-h)^{-2} 
		$
		which extends continuously by zero to $\Sigma$. 
		By (\ref{eqn:dirac-asymptotics}) and the decay of $h$ at infinity,
		$\tilde{w}$ is uniformly equivalent to $w$ on $M$. Since $h$ is harmonic away from
		$\Sigma$,
		\[
		\Lap\tilde{w}=6(1-h)^{-4}|dh|^2\geq0.
		\]
		This Laplacian is bounded, and the formula holds distributionally on $M$.
		
		The difference $h_\kappa+m-|\Phi|$ is nonnegative and compactly
		supported for fixed $m$.  Therefore
		\[
		\int\tilde{w}( d\mu- d\mu_\kappa)
		=-\int(h_\kappa+m-|\Phi|)\Lap\tilde{w} d\Vol_M\leq0.
		\]
		Comparability with $w$ proves (\ref{eqn:higgs-norm-measure-moment}).
	\end{proof}

	From the Dirac singularity model, one expects 
	$|\Phi|\approx m-Q/(2|y|)$ outside the monopole core region.
	Since $h=-Q/(2|y|)+O(1)$ near $\Sigma$, we can compensate for this singularity by considering 
	\begin{equation}\label{eqn:Higgs-error}
		u=|\Phi|-m-h.
	\end{equation}
	Intuitively, one expects that $u$ is localised to the fully nonlinear region of $(A, \Phi)$.
	The following identity combines the weighted
	energy of $du$ with the difference
	$|\nabla_A\Phi|^2-|d|\Phi||^2$.

	\begin{lem}\label{lem:scalar-cancellation}
		Let $\psi$ be a bounded smooth real function on $M\setminus\Sigma$,
		with bounded Laplacian, such that $\psi=O(|y|^2)$ and
		$|d\psi|=O(|y|)$ near $\Sigma$, and $|d\psi|=O(r^{-1})$
		at infinity. Then
		\begin{equation}\label{eqn:scalar-cancellation}
			\begin{split}
				&\int_M \psi\left\{|du|^2+
				|\nabla_A\Phi|^2-|d|\Phi||^2\right\} d\Vol_M
				\\
				&\hspace{1cm}=\int_M \psi(m+h) d\mu
				+\frac{1}{2}\int_M(\Lap \psi)u^2 d\Vol_M.
			\end{split}
		\end{equation}
	\end{lem}
	
	\begin{proof}
		First suppose that $\psi\in C_c^\infty(M\setminus\Sigma)$.
		Since $\Lap u=\mu$ there, Green's formula yields
		\[
		\int_M\psi|du|^2 d\Vol_M
		=-\int_M\psi u d\mu
		+\frac{1}{2}\int_M(\Lap\psi)u^2 d\Vol_M.
		\]
		The approximation in the proof of Lemma \ref{lem:norm-source-moment}
		justifies this formula across the zeros of $\Phi$.
		By (\ref{eqn:higgs-norm-laplacian-measure}),
		\[
		\int_M\psi\bigl(|\nabla_A\Phi|^2-|d|\Phi||^2\bigr)d\Vol_M
		=\int_M\psi|\Phi| d\mu.
		\]
		Adding these identities cancels the term
		$-\int_M\psi|\Phi| d\mu$ contained in $-\int_M\psi u d\mu$.
		Since $-u+|\Phi|=m+h$, this proves
		(\ref{eqn:scalar-cancellation}).
		
		The general case follows by approximation with cutoffs at distance $r$
		from $\Sigma$ and at radius $R$ on the asymptotically conical end.
		The hypotheses on $\psi$, the local expansion of $h$
		and the decay at infinity give errors $O_m(r)$ and $O_m(R^{2-n})$,
		respectively, which vanish as $r\downarrow0$ and $R\to\infty$
		for fixed $m$.
	\end{proof}
	
	The second moment bound in Lemma \ref{lem:norm-source-moment} and the
	integral  identity (\ref{eqn:scalar-cancellation}) give the  following weighted
	estimate. 

	\begin{lem}
		For every $\delta>0$,
		\begin{equation}\label{eqn:weighted-relative-scalar}
			\int_M w\{ |du|^2+
			|\nabla_A\Phi|^2-|d|\Phi||^2\} d\Vol_M
			\leq\delta m^{-1}\mathcal E^t+C_\delta m^{-1}D^2.
		\end{equation}
	\end{lem}
	
	\begin{proof}
		Applying Lemma \ref{lem:scalar-cancellation} with $\psi=\tilde{w}$,
		\[
		\begin{split}
			&\int_M\tilde{w}\bigl(|du|^2+|\nabla_A\Phi|^2-|d|\Phi||^2\bigr) d\Vol_M\\
			&\quad=\int_M\tilde{w}(m+h) d\mu
			+\frac{1}{2}\int_M(\Lap\tilde{w})u^2 d\Vol_M\\
			&\quad\leq Cm^{-1}D^2+C\norm{u}_{L^2(M)}^2
			\leq\delta m^{-1}\mathcal E^t+C_\delta m^{-1}D^2.
		\end{split}
		\]
		The first inequality uses $h\leq0$ and the bounds
		$\int_M\tilde{w} d\mu\leq Cm^{-2}D^2$ and $|\Lap\tilde{w}|\leq C$
		from the proof of Lemma \ref{lem:norm-source-moment}. 
		The second follows from Prop. \ref{prop:relative-scalar-l2}.
		Since the integrand on the LHS is nonnegative and $\tilde{w}$ is
		comparable to $w$, this proves (\ref{eqn:weighted-relative-scalar})
		after adjusting $\delta$.
	\end{proof}

	\subsection{Comparison with the abelian energy}
	\label{sect:abelian-energy-comparison}
	
	We first decompose $F_A$ and $\nabla_A\Phi$ into components parallel
	and orthogonal to $\Phi$ in the Lie algebra, and estimate the nonabelian
	contribution to the energy. We then compare the remaining energy with
	that of the singular abelian solution $(f,h)$.

	\subsubsection{Estimate on nonabelian energy}
	\label{sect:nonabelian-energy-estimate}

	Recall that $	F_\Phi=-\frac{1}{2|\Phi|}\Tr(\Phi F_A)$ is the part of $F_A$ along the direction of $\Phi$. 
	Away from the zero locus of $\Phi$, we define the orthogonal projection $P$ to the complement of $\Phi$ in the Lie algebra, by
	\[
	P=1-\frac{\Phi\otimes\Phi}{|\Phi|^2}.
	\]
	The Bianchi identity and the chain rule for $|\Phi|$ give
	\begin{equation}\label{eqn:projected-curvature-current-identity}
		d\langle\Phi,F_A\rangle-d|\Phi|\wedge F_\Phi
		=\langle P\nabla_A\Phi\wedge F_A\rangle.
	\end{equation}
	Both sides are locally bounded. Equation (\ref{eqn:G2monopole})
	(resp. (\ref{eqn:CYmonopole}))  shows
	$F_\Phi\wedge\Theta=*d|\Phi|$, hence $dF_\Phi\wedge\Theta= d\mu$
	distributionally.
	
	Write
	\[
	\tilde{e}=|P(*_nF^{nn}-\nabla^n\Phi)|^2
	+|PF^{tn}|^2+|PF^{tt}|^2+|P\nabla^t\Phi|^2.
	\]
	Using the primitive $\lambda$ satisfying $d\lambda=\Theta-\pi^*d\Vol_\Sigma$,
	as in the proof of Prop. \ref{prop:normal-flux-energy}, and the cutoff
	$\chi=\chi_{2r_0}$ from Section \ref{sect:normal-flux-energy-estimates}, set
	\begin{equation}\label{eqn:normal-calibration}
		\tilde{\Theta}=\Theta-d(\chi^2\lambda).
	\end{equation}
	The closed form $\tilde{\Theta}$ equals $\pi^*d\Vol_\Sigma$ on $T_{r_0}(\Sigma)$ and $\Theta$ outside $T_{2r_0}(\Sigma)$.
	Define the nonnegative integral
	\begin{equation}\label{eqn:nonabelian-energy}
		\tilde{\mathcal E}=\int_M
		\left\{\chi^2\tilde{e}+(1-\chi^2)
		(|F_A|^2+|\nabla_A\Phi|^2-|F_\Phi|^2-|d|\Phi||^2)\right\} d\Vol_M.
	\end{equation}
	This quantity measures the nonabelian effect in the energy, coming
	from the components orthogonal to $\Phi$ in the Lie algebra.
	We shall aim to bound $\tilde{\mathcal E}$ from above.

	\begin{prop}\label{prop:global-normal-completion}
		We have
		\begin{equation}\label{eqn:nonabelian-energy-lower-bound}
			\begin{split}
				&\int_M\bigl(|F_A|^2+|\nabla_A\Phi|^2-|F_\Phi|^2-|d|\Phi||^2
				+2\langle F_\Phi,*(d|\Phi|\wedge\tilde{\Theta})\rangle\bigr) d\Vol_M\\
				&\qquad\geq4\pi mQ\Vol(\Sigma)
				+\frac{1}{2}\tilde{\mathcal E}-Cm^{-1}D^2.
			\end{split}
		\end{equation}
	\end{prop}
	
	\begin{proof}
		Put $\nu_n=\langle P\nabla^n\Phi,*_nF^{nn}\rangle$. The identity
		$P+\Phi\otimes\Phi/|\Phi|^2=1$ shows
		\begin{equation}\label{eqn:projected-energy-decomposition}
			|F_A|^2+|\nabla_A\Phi|^2
			=|F_\Phi|^2+|d|\Phi||^2+2\nu_n+\tilde{e}.
		\end{equation}
		By (\ref{eqn:projected-energy-decomposition}) and the definition of $\tilde{\mathcal E}$,
		\[
		\int_M\bigl(|F_A|^2+|\nabla_A\Phi|^2-|F_\Phi|^2-|d|\Phi||^2
		-2\chi^2\nu_n\bigr) d\Vol_M=\tilde{\mathcal E}.
		\]
		The  LHS is integrable because
		$|F_A|^2-|F_\Phi|^2$ decays exponentially at infinity,
		$|\nabla_A\Phi|^2+|d|\Phi||^2\in L^1(M)$, and $\chi^2\nu_n$
		is bounded and compactly supported.
		
		Recall the relation between ambient volume and intrinsic fibre and base volume:
		\begin{equation}\label{eqn:tubular-volume}
			d\Vol_M=\Jac_\Sigma d\Vol_n d\Vol_\Sigma,\qquad \Jac_\Sigma=1+O(|y|^2).
		\end{equation}
		There is no $O(|y|)$ error due to the minimality of $\Sigma$.
		By the definition of $\tilde{\Theta}$,
		\begin{equation}\label{eqn:normal-flux-jacobian-correction}
			\begin{split}
				*\bigl(\langle P\nabla_A\Phi\wedge F_A\rangle \wedge\tilde{\Theta}\bigr)
				-\chi^2\nu_n
				&= (1-\chi^2)|P\nabla_A\Phi|^2\\
				&\quad-*\bigl(\langle P\nabla_A\Phi\wedge F_A\rangle
				\wedge d(\chi^2)\wedge\lambda\bigr)\\
				&\quad+\chi^2(\Jac_\Sigma^{-1}-1)\nu_n.
			\end{split}
		\end{equation}
		We integrate (\ref{eqn:projected-curvature-current-identity}) against
		$\tilde{\Theta}$. Since $\tilde{\Theta}-\Theta$ is compactly supported and exact,
		and $\langle\Phi,F_A\rangle$ is smooth across $\Sigma$,
		\[
		\int_Md\langle\Phi,F_A\rangle\wedge\tilde{\Theta}
		=\int_Md\langle\Phi,F_A\rangle\wedge\Theta
		=\int_M|\nabla_A\Phi|^2 d\Vol_M=2\pi mQ\Vol(\Sigma).
		\]
		Equation (\ref{eqn:projected-curvature-current-identity}) therefore gives
		\[
		\int_M\langle P\nabla_A\Phi\wedge F_A\rangle\wedge\tilde{\Theta}
		=2\pi mQ\Vol(\Sigma)
		-\int_M\langle F_\Phi,*(d|\Phi|\wedge\tilde{\Theta})\rangle d\Vol_M.
		\]
		Combining this with (\ref{eqn:normal-flux-jacobian-correction}) and the identity
		for $\tilde{\mathcal E}$ above gives the exact identity
		\begin{equation}\label{eqn:nonabelian-energy-identity}
		\begin{aligned}
		\text{LHS of (\ref{eqn:nonabelian-energy-lower-bound})}
		&=4\pi mQ\Vol(\Sigma)+\tilde{\mathcal E}\\
		&\quad-2\int_M(1-\chi^2)|P\nabla_A\Phi|^2d\Vol_M\\
		&\quad+2\int_M\langle P\nabla_A\Phi\wedge F_A\rangle
		\wedge d(\chi^2)\wedge\lambda\\
		&\quad-2\int_M\chi^2(\Jac_\Sigma^{-1}-1)\nu_n d\Vol_M.
		\end{aligned}
		\end{equation}
		
		We estimate the three integrals on the RHS of
		(\ref{eqn:nonabelian-energy-identity}). For the first,
		(\ref{eqn:higgs-norm-laplacian-measure}) gives
		\[
		\begin{split}
			\int_M(1-\chi^2)|P\nabla_A\Phi|^2 d\Vol_M
			&=\int_M(1-\chi^2)|\Phi| d\mu\\
			&\leq m\mu(M\setminus T_{r_0})
			\leq\frac{m}{r_0^2}\int_M w d\mu\leq CD^2/m.
		\end{split}
		\]
		The first inequality uses $|\Phi|\leq m$ and $\chi=1$ on $T_{r_0}$.
		The second uses $w=r_0^2$ outside $T_{r_0}$, and the last follows
		from (\ref{eqn:higgs-norm-measure-moment}).
		Since $0\leq\chi\leq1$ and its second derivatives are bounded,
		$|d(\chi^2)|^2\leq C\chi^2(1-\chi^2)$.
		Using $|PF_A|^2=|F_A|^2-|F_\Phi|^2$, Young's inequality controls the second term
		\[
		\begin{split}
			\left|\int_M\langle P\nabla_A\Phi\wedge F_A\rangle
			\wedge d(\chi^2)\wedge\lambda\right|
			&\leq\delta\tilde{\mathcal E}
			+C_\delta\int_{\supp d\chi}|P\nabla_A\Phi|^2 d\Vol_M
			\\
			& 
			\leq\delta\tilde{\mathcal E}+C_\delta D^2/m.
		\end{split}
		\]
		To estimate the last integral in
		(\ref{eqn:nonabelian-energy-identity}), we observe that
		\[
		\nu_n=|P\nabla^n\Phi|^2+
		\langle P\nabla^n\Phi,*_nF^{nn}-\nabla^n\Phi\rangle.
		\]
		Since $\Jac_\Sigma^{-1}-1=O(|y|^2)$, Young's inequality and
		(\ref{eqn:higgs-norm-laplacian-measure}) give
		\[
		\left|\int_M\chi^2(\Jac_\Sigma^{-1}-1)\nu_n d\Vol_M\right| \leq\delta\int_M\chi^2\tilde{e}
		d\Vol_M +C_\delta m\int_{T_{2r_0}}|y|^2 d\mu \leq\delta\tilde{\mathcal E}+C_\delta
		D^2/m.
		\]
		The second inequality uses (\ref{eqn:higgs-norm-measure-moment}).
		Substituting these three estimates into
		(\ref{eqn:nonabelian-energy-identity}), we obtain
		\[
		\tilde{\mathcal E}
		\leq\text{LHS of (\ref{eqn:nonabelian-energy-lower-bound})}
		-4\pi mQ\Vol(\Sigma)+4\delta\tilde{\mathcal E}+C_\delta D^2/m.
		\]
		Choosing $\delta=1/8$, we absorb $4\delta\tilde{\mathcal E}$ into the LHS,
		hence (\ref{eqn:nonabelian-energy-lower-bound}).
	\end{proof}


	\subsubsection{Comparison with the abelian monopole}

	Assume $D^2/m=O(1)$.  We compare $F_\Phi$ and $|\Phi|-m$ with the
	singular abelian solution $(f,h)$, using the closed form
	$\tilde{\Theta}$ from (\ref{eqn:normal-calibration}).
	The leading order singularity $O(|y|^{-2})$ along $\Sigma$ cancels in
	\[
	K_0=f-*(dh\wedge\tilde{\Theta}),
	\]
	so that this  form is bounded near $\Sigma$, and $*K_0=*f-d(h\tilde{\Theta})$
	is closed distributionally on $M$.

	
	\begin{lem}\label{lem:relative-quadratic}
		We have
		\begin{equation}\label{eqn:relative-quadratic}
			\begin{split}
				&\int_M
				(|F_\Phi|^2+|d|\Phi||^2-2\langle F_\Phi,*(d|\Phi|\wedge\tilde{\Theta})\rangle-|f|^2+|dh|^2) d\Vol_M\\
				&\quad=\int_M\bigl\{|F_\Phi-f|^2+|du|^2-
				2\langle F_\Phi-f,*\bigl(du\wedge\tilde{\Theta}\bigr)\rangle\bigr\} d\Vol_M
				\\
				&\qquad+2\int_M\langle F_\Phi-f,K_0\rangle d\Vol_M.
			\end{split}
		\end{equation}
	\end{lem}
	
	\begin{proof}
		We note that the integrands in (\ref{eqn:relative-quadratic}) are integrable, by the cancellation of leading singularity along $\Sigma$, and 
		the decay estimates near infinity as in the
		proof of Prop. \ref{prop:reference-energy-identity}.
		
		Since $d\tilde{\Theta}=0$, the abelian $G_2$ monopole
		(resp. Calabi-Yau monopole) equation gives, on $M\setminus\Sigma$,
		\[
		d^*\bigl(-dh+(-1)^{n-1}*(f\wedge\tilde{\Theta})\bigr)
		=\Lap h-*(df\wedge\tilde{\Theta})=0.
		\]
		The 1-form on the LHS equals
		$(-1)^{n-1}*\bigl(f\wedge(\tilde{\Theta}-\Theta)\bigr)$.
		It is bounded near $\Sigma$ and vanishes outside $T_{2r_0}$.
		Approximating the locally Lipschitz function $|\Phi|$ by smooth
		functions justifies integration by parts on $M\setminus T_r(\Sigma)$:
		\[
		\begin{split}
			&\int_{M\setminus T_r(\Sigma)}\left\langle d|\Phi|,
			-dh+(-1)^{n-1}*(f\wedge\tilde{\Theta})\right\rangle d\Vol_M\\
			&\quad=(-1)^n\int_{\partial T_r(\Sigma)}|\Phi|
			\left\langle *(f\wedge(\tilde{\Theta}-\Theta)),d|y|\right\rangle dS = O(m\Vol(\partial T_r(\Sigma)))=O(mr^2).
		\end{split}
		\]
		Letting $r\downarrow0$ for fixed $m$ gives
		\[
		\int_M\left\langle d|\Phi|,
		-dh+(-1)^{n-1}*(f\wedge\tilde{\Theta})\right\rangle d\Vol_M=0.
		\]
		Expanding the squares using $du=d|\Phi|-dh$ and the definition of
		$K_0$, the LHS of (\ref{eqn:relative-quadratic}) minus its RHS equals
		\[
		2\int_M\bigl(\langle d|\Phi|,dh\rangle
		-\langle f,*(d|\Phi|\wedge\tilde{\Theta})\rangle\bigr) d\Vol_M.
		\]
		This vanishes by the preceding identity, proving
		(\ref{eqn:relative-quadratic}).
	\end{proof}

	\begin{Notation}
		Define
		\begin{equation}\label{eqn:relative-energy}
			\begin{split}
				\mathcal E=\tilde{\mathcal E}
				&+\int_{T_{r_0}}\Bigl(
				|(F_\Phi-f)^{nn}-*\bigl(d^nu\wedge\tilde{\Theta}\bigr)|^2\\
				&\hspace{19mm}+|(F_\Phi-f)^{tn}|^2+|(F_\Phi-f)^{tt}|^2
				+|d^tu|^2\Bigr) d\Vol_M\\
				&+\int_{M\setminus T_{r_0}}|F_\Phi-f|^2 d\Vol_M.
			\end{split}
		\end{equation}
		Here $\tilde{\mathcal E}$ is defined in
		(\ref{eqn:nonabelian-energy}).
	\end{Notation}


	\begin{lem}\label{lem:relative-energy-comparison}
		The energy $\mathcal E$ satisfies
		\begin{equation}\label{eqn:relative-horizontal-control}
			m^{-1}\mathcal E^t\leq C\mathcal E+CD^2/m,
		\end{equation}
		and
		\begin{equation}\label{eqn:relative-energy-linear-term-bound}
			\begin{split}
				\frac{1}{2}\mathcal E
				&  \leq4\pi^2C_{\mathrm{top}}+CD^2/m
				\\
				&\quad+C\int_Mw|du|^2 d\Vol_M
				+2\left|\int_M\langle F_\Phi-f,K_0\rangle d\Vol_M\right|.
			\end{split}
		\end{equation}
	\end{lem}
	
	\begin{proof}
		We first bound the horizontal energy. By (\ref{eqn:kappa-hessian-form}), every $X\in(\ad E)_x$ satisfies
		\[
		m|X|_\kappa^2\leq C|PX|^2
		+C\mathbf1_{\{|\Phi|\leq m/2\}}
		|\langle\Phi/|\Phi|,X\rangle|^2.
		\]
		Apply this to the components of $F^{tn}$, $F^{tt}$ and $\nabla^t\Phi$.
		Their projections under $P$ occur in $\tilde{\mathcal E}$, while their
		components along $\Phi$ differ from the corresponding terms in
		$\mathcal E$ by $f^{tn}$, $f^{tt}$ and $d^th$,
		which are bounded by Section \ref{sect:existence-local-behaviour}.
		Now Prop. \ref{prop:background-energy} gives
		\[
		\Vol(T_{r_0}\cap\{|\Phi|\leq m/2\})
		\leq\frac{2}{m}\int_{T_{r_0}}(m-|\Phi|) d\Vol_M\leq C/m.
		\]
		Since $D\geq1$, integration proves (\ref{eqn:relative-horizontal-control}).

		On $T_{r_0}(\Sigma)$, recall that
		$\tilde{\Theta}=\pi^*d\Vol_\Sigma$ is a tangential form of top degree.
		Thus $d^tu\wedge\tilde{\Theta}=0$, and
		$*(d^nu\wedge\tilde{\Theta})$ is a purely normal 2-form, hence pairs only with $(F_\Phi-f)^{nn}$.
		By (\ref{eqn:tubular-volume}),
		\[
		|\tilde{\Theta}|=\Jac_\Sigma^{-1},\qquad
		|*(d^nu\wedge\tilde{\Theta})|^2=\Jac_\Sigma^{-2}|d^nu|^2.
		\]
		\emph{Completing the square in the normal component}, we obtain
		\[
		\begin{aligned}
			&|(F_\Phi-f)^{nn}|^2+|d^nu|^2
			-2\langle(F_\Phi-f)^{nn},*(d^nu\wedge\tilde{\Theta})\rangle\\
			&\quad=|(F_\Phi-f)^{nn}-*(d^nu\wedge\tilde{\Theta})|^2
			+|d^nu|^2-|*(d^nu\wedge\tilde{\Theta})|^2\\
			&\quad=|(F_\Phi-f)^{nn}-*(d^nu\wedge\tilde{\Theta})|^2
			+(1-\Jac_\Sigma^{-2})|d^nu|^2.
		\end{aligned}
		\]
		Adding the remaining tangential components yields
		\begin{equation}\label{eqn:relative-energy-square-completion}
			\begin{split}
				&|F_\Phi-f|^2+|du|^2-2\langle F_\Phi-f,*\bigl(du\wedge\tilde{\Theta}\bigr)\rangle\\
				&\quad=|(F_\Phi-f)^{nn}-*\bigl(d^nu\wedge\tilde{\Theta}\bigr)|^2\\
				&\qquad+|(F_\Phi-f)^{tn}|^2+|(F_\Phi-f)^{tt}|^2
				+|d^tu|^2\\
				&\qquad +(1-\Jac_\Sigma^{-2})|d^nu|^2.
			\end{split}
		\end{equation}
		The singular terms of $f^{nn}$ and $d^nh$ cancel inside the first
		square. The last coefficient is $O(|y|^2)$ by 
		(\ref{eqn:tubular-volume}). Outside $T_{r_0}$, Young's inequality
		bounds the same quadratic expression below by
		$\frac{1}{2}|F_\Phi-f|^2-C|du|^2$.
		
		Since $w$ is comparable to $|y|^2$ near $\Sigma$ and bounded
		below away from it, upon integration we obtain
		\begin{equation}\label{eqn:relative-quadratic-lower-bound}
			\begin{split}
				&\int_M\bigl(|F_\Phi-f|^2+|du|^2
				-2\langle F_\Phi-f,*\bigl(du\wedge\tilde{\Theta}\bigr)\rangle\bigr) d\Vol_M\\
				&\qquad\geq\frac{1}{2}(\mathcal E-\tilde{\mathcal E})
				-C\int_Mw|du|^2 d\Vol_M.
			\end{split}
		\end{equation}
		Adding (\ref{eqn:relative-quadratic}) to
		(\ref{eqn:nonabelian-energy-lower-bound}), and then applying
		(\ref{eqn:relative-quadratic-lower-bound}) and the energy formula
		(\ref{eqn:reference-energy-identity}), proves
		(\ref{eqn:relative-energy-linear-term-bound}).
	\end{proof}

	\begin{rmk}
		Adding (\ref{eqn:relative-quadratic}) to
		(\ref{eqn:nonabelian-energy-identity}), applying
		(\ref{eqn:reference-energy-identity}), and completing the square
		as in (\ref{eqn:relative-energy-square-completion}), we obtain the energy formula
		\begin{equation}\label{eqn:exact-relative-energy}
		\begin{aligned}
		&\mathcal E+\int_{T_{r_0}}(1-\Jac_\Sigma^{-2})|d^nu|^2d\Vol_M
		-2\int_M\chi^2(\Jac_\Sigma^{-1}-1)
		\langle P\nabla^n\Phi,*_nF^{nn}\rangle d\Vol_M\\
		&\quad=4\pi^2C_{\mathrm{top}}
		-2\int_M\langle F_\Phi-f,K_0\rangle d\Vol_M
		+2\int_M(1-\chi^2)|P\nabla_A\Phi|^2d\Vol_M\\
		&\qquad-2\int_M\langle P\nabla_A\Phi\wedge F_A\rangle
		\wedge d(\chi^2)\wedge\lambda\\
		&\qquad+\int_{M\setminus T_{r_0}}\Bigl\{
		2\langle F_\Phi-f,*(du\wedge\tilde{\Theta})\rangle-|du|^2
		\Bigr\}d\Vol_M.
		\end{aligned}
		\end{equation}
	\end{rmk}


	\subsection{The linear term}
	\label{sect:linear-term}

	Assume $D^2/m=O(1)$. We aim to bound $\mathcal E$ and hence
	$\mathcal E^t$ using Lemma \ref{lem:relative-energy-comparison}.
	The weighted integral $\int_M w|du|^2 d\Vol_M$ is already controlled by
	(\ref{eqn:weighted-relative-scalar}), so it remains to estimate the linear
	term $\int_M\langle F_\Phi-f,K_0\rangle d\Vol_M$.
	Cor. \ref{cor:current-test} controls the pairing with $dF_\Phi-df$
	on compact sets. The following estimate treats the contribution at infinity.

	\begin{lem}\label{lem:exterior-current-test}
		Let $\xi$ be a Lipschitz $(n-3)$-form vanishing on $T_{2r_0}$,
		with $|\xi|=O(r^{-1})$ and $|d\xi|=O(r^{-2})$ at infinity. Then
		\[
		\left|\int_M dF_\Phi\wedge\xi\right|
		\leq\frac{C_\xi D}{m^{3/2}}\mathcal E^{1/2}.
		\]
		The pairing is defined by integration by parts against $F_\Phi-f$.
	\end{lem}
	
	\begin{proof}
		Since $\langle\Phi_\kappa,F_A\rangle=|\Phi_\kappa|F_\Phi$ and $df=0$
		on $M\setminus\Sigma$, the Bianchi identity and the product rule give
		\[
		\begin{aligned}
			d\bigl(|\Phi_\kappa|(F_\Phi-f)\bigr)
			&=d\langle\Phi_\kappa,F_A\rangle-d|\Phi_\kappa|\wedge f\\
			&=\langle\nabla_A\Phi_\kappa\wedge PF_A\rangle
			+d|\Phi_\kappa|\wedge(F_\Phi-f).
		\end{aligned}
		\]
		Split $F_\Phi-f$ into $|\Phi_\kappa|(F_\Phi-f)$ and
		$(1-|\Phi_\kappa|)(F_\Phi-f)$. Upon integration by parts, we obtain
		\begin{equation}\label{eqn:exterior-current-test}
			\begin{split}
				\int_M dF_\Phi\wedge\xi 
				&=\int_M\langle\nabla_A\Phi_\kappa\wedge PF_A\rangle\wedge\xi\\
				&\quad+\int_M d|\Phi_\kappa|\wedge(F_\Phi-f)\wedge\xi\\
				&\quad-\int_M(1-|\Phi_\kappa|)(F_\Phi-f)\wedge d\xi.
			\end{split}
		\end{equation}
		The last two integrands are supported where $|\Phi|\leq m/2$.
		The identity holds distributionally since
		$|\Phi_\kappa|(F_\Phi-f)=\langle\Phi_\kappa,F_A\rangle-|\Phi_\kappa|f$ is locally
		Lipschitz;  the decay of $F_\Phi-f$ makes the boundary term at infinity vanish.

		By  $|\nabla_A\Phi_\kappa|^2 d\Vol_M\leq Cm^{-1}d\mu_\kappa$
		and the definition of $D$,
		\[
		\int_{M\setminus T_{2r_0}}|\nabla_A\Phi_\kappa|^2 d\Vol_M
		\leq CD^2/m^3.
		\]
		By Lemma \ref{lem:exterior-small-Higgs-volume}, and the assumption $D^2/m=O(1)$,
		\[
			\Vol\bigl(\{|\Phi|\leq m/2\}\setminus T_{2r_0}\bigr)
			\leq C(D^2/m^3)^{n/(n-2)}\leq CD^2/m^3.
		\]
		Since
		$|d|\Phi_\kappa||\leq|\nabla_A\Phi_\kappa|$ and
		$0\leq1-|\Phi_\kappa|\leq1$, applying  the Cauchy-Schwarz inequality to
		(\ref{eqn:exterior-current-test}) yields
		\[
		\left|\int_M dF_\Phi\wedge\xi\right|
		\leq\frac{C_\xi D}{m^{3/2}}
		\left(\int_{M\setminus T_{2r_0}}
		(|PF_A|^2+|F_\Phi-f|^2) d\Vol_M\right)^{1/2}
		\leq\frac{C_\xi D}{m^{3/2}}\mathcal E^{1/2}.
		\]
		Here $\chi=0$ outside $T_{2r_0}$, so both curvature terms are
		included in $\mathcal E$.
	\end{proof}
	
	We now combine these estimates with a comparison of the integrals of
	$F_\Phi$ and $f$ over closed surfaces, to bound the linear term in
	(\ref{eqn:relative-energy-linear-term-bound}).

	\begin{lem}\label{lem:linear-comparison}
		With the singular abelian solution chosen in
		Prop. \ref{prop:exterior-identification},
		\[
		\left|\int_M\langle F_\Phi-f,K_0\rangle d\Vol_M\right|
		\leq\frac{C}{m}\sqrt{\mathcal E^t+D^2}
		+\frac{CD}{m^{3/2}}\mathcal E^{1/2}.
		\]
	\end{lem}
	
	\begin{proof}
		By the results of Section \ref{sect:harmonic-forms-ac-end} and
		Poincar\'e duality, we can write
		\[
		*K_0=\gamma+d\zeta,
		\]
		where $\gamma$ is a linear combination of Thom forms of compact
		oriented surfaces. Since $\Sigma_0\cup S$ has codimension at least
		three, we may choose $\gamma$ supported away from this set and all
		sufficiently small deformations $\Sigma$.
		The link satisfies $H^{n-2}(Y;\R)\simeq H^1(Y;\R)^*=0$.
		On the AC end, $K_0=O(r^{-2})$, so the Poincar\'e lemma allows us to
		choose $\zeta=O(r^{-1})$ and $d\zeta=O(r^{-2})$.
		Near $\Sigma$, the key point is that the Dirac singularities cancel
		in $K_0$, so that $K_0=O(1)$. The tangential and angular derivative
		bounds in the proof of Lemma \ref{lem:dirac-framing} ensure that
		radial integration in the normal fibres gives a Lipschitz primitive $\zeta$.
		
		Upon integration by parts,
		\[
		\int_M\langle F_\Phi-f,K_0\rangle d\Vol_M
		=\int_M(F_\Phi-f)\wedge\gamma
		-\int_M(dF_\Phi-df)\wedge\zeta.
		\]
		The boundary term at infinity vanishes by the decay established in
		Prop. \ref{prop:reference-energy-identity}.
		
		Write $F_{U(1)}$ for the real curvature of the eigenline bundle of the Higgs field,
		as in the proof of Lemma \ref{lem:normal-energy-flux}.
		By Prop. \ref{prop:exterior-identification} and \ref{prop:abelian-existence},
		$F_{U(1)}$ and $f$ are cohomologous near $\supp\gamma$ for large $m$.
		By the subbundle curvature formula,
		\[
		F_\Phi-F_{U(1)}=\frac{1}{8}\left\langle
		\frac{\Phi}{|\Phi|},
		\left[\nabla_A\frac{\Phi}{|\Phi|}\wedge
		\nabla_A\frac{\Phi}{|\Phi|}\right]\right\rangle.
		\]
		By Cor. \ref{cor:exterior-regularity}, this is $O(m^{-2})$ near $\supp\gamma$.
		Since $\gamma$ is closed,
		\begin{equation}\label{eqn:dual-period-rate}
			\begin{aligned}
				\int_M(F_{U(1)}-f)\wedge\gamma&=0,\\
				\int_M(F_\Phi-f)\wedge\gamma
				&=\int_M(F_\Phi-F_{U(1)})\wedge\gamma=O(m^{-2}).
			\end{aligned}
		\end{equation}
		
		Decompose $\zeta$ using a fixed smooth compactly supported cutoff equal
		to one near $\overline{T_{2r_0}}$. Estimating the compactly supported
		contribution by Cor. \ref{cor:current-test} and the exterior contribution
		by Lemma \ref{lem:exterior-current-test} yields
		\[
		\left|\int_M(dF_\Phi-df)\wedge\zeta\right|
		\leq\frac{C}{m}\sqrt{\mathcal E^t+D^2}
		+\frac{CD}{m^{3/2}}\mathcal E^{1/2}.
		\]
		Together with (\ref{eqn:dual-period-rate}) and $D\geq1$, this proves the lemma.
	\end{proof}
	
	\begin{proof}[Proof of Prop. \ref{prop:relative-energy-bound}]
		The weighted $L^2$ bound for $du$ in (\ref{eqn:weighted-relative-scalar})
		and Lemma \ref{lem:linear-comparison} bound the last two terms in
		(\ref{eqn:relative-energy-linear-term-bound}) by
		\[
		\delta m^{-1}\mathcal E^t+C_\delta D^2/m
		+\frac{C}{m}\sqrt{\mathcal E^t+D^2}
		+\frac{CD}{m^{3/2}}\mathcal E^{1/2}.
		\]
		By (\ref{eqn:relative-horizontal-control}) and Young's inequality,
		we can absorb the terms involving $\mathcal E$ by choosing $\delta$
		sufficiently small. Using $D\geq1$ and $m\geq1$, we obtain
		\begin{equation}\label{eqn:relative-energy-topological-bound}
			c\mathcal E\leq4\pi^2C_{\mathrm{top}}+CD^2/m.
		\end{equation}
		Together with (\ref{eqn:relative-horizontal-control}), this proves
		(\ref{eqn:horizontal-energy-topological-bound}) and bounds all the nonnegative
		terms in (\ref{eqn:relative-energy}).
	\end{proof}
	

	\begin{cor}\label{cor:reference-energy}\label{lem:annular-filling}
		Assume $D^2=O(m)$ and $C_{\mathrm{top}}(0)=0$, and let $\Sigma=\Sigma_{a_m}$ and
		$D=D_{a_m}$ be chosen as in Lemma \ref{lem:reference-selection}.
		For all sufficiently large $m$,
		\begin{equation}\label{eqn:reference-reverse-poincare}
			\mathcal E\leq CD^2/m.
		\end{equation}
		If $\liminf_{m\to\infty}D^2/m=0$, then $L\oplus L^{-1}$
		extends to a smooth $SU(2)$ bundle on $M$, with the prescribed identification
		at infinity, and $C_{\mathrm{top}}(a)=0$ for every sufficiently small $a$.
	\end{cor}
	
	\begin{proof}
		Since $a_m\to0$, we have
		$C_{\mathrm{top}}(a_m)\to C_{\mathrm{top}}(0)=0$.
		If $\liminf_{m\to\infty}D^2/m>0$, then
		$mC_{\mathrm{top}}(a_m)/D^2\to0$, and
		(\ref{eqn:relative-energy-topological-bound}) gives the required energy bound.
		
		Otherwise, pass to a subsequence with $D^2/m\to0$. Equations
		(\ref{eqn:relative-energy-topological-bound}), (\ref{eqn:relative-horizontal-control})
		and (\ref{eqn:weighted-relative-scalar}) imply
		\[
		\mathcal E+\int_M w|du|^2 d\Vol_M\to0.
		\]
		Since the tubular radius can be taken arbitrarily small, these estimates
		rule out a defect measure on $M\setminus\Sigma_0$. The
		$\varepsilon$-regularity argument in Cor. \ref{cor:exterior-regularity}
		therefore yields $C^\infty_{\mathrm{loc}}$ convergence modulo gauge there.
		
		The smooth convergence and Prop. \ref{prop:exterior-identification}
		identify $E|_{M\setminus\Sigma_0}$ with $L\oplus L^{-1}$,
		compatibly with the prescribed identification at infinity.
		Thus the filling condition in Prop. \ref{prop:filling-chern} holds,
		and $C_{\mathrm{top}}(a)=0$ for every sufficiently small $a$.
		The energy bound now follows from (\ref{eqn:relative-energy-topological-bound}).
	\end{proof}
	
	Henceforth, unless otherwise indicated, we consider either
	$D^2=O(m)$ with $C_{\mathrm{top}}(0)=0$, or $D^2/m\to\infty$,
	so that the reverse Poincar\'e inequality holds.


	\section{The multivalued harmonic limit}
	\label{sect:harmonic-limit}

	Let $\Sigma$ be the minimizing reference submanifold from
	Lemma \ref{lem:reference-selection}. Then $\Sigma\to\Sigma_0$ as $m\to\infty$. By the $L^2$-energy convergence theorem  \cite[Prop. 5.1 and Cor. 5.2]{Li}, for each fixed sufficiently small
	$r_0$ we have in $L^1(\Sigma)$:
	\begin{equation}\label{eqn:fibrewise-energy-l1}
		\begin{gathered}
			\frac{1}{2\pi m}\int_{B_{r_0}(N_x\Sigma)}|F^{nn}|^2 d\Vol_n\to Q,
			\qquad
			\frac{1}{2\pi m}\int_{B_{r_0}(N_x\Sigma)}|\nabla^n\Phi|^2 d\Vol_n\to Q,\\
			\frac{1}{2\pi m}\int_{B_{r_0}(N_x\Sigma)}
			\bigl(|F^{tn}|^2+|F^{tt}|^2+|\nabla^t\Phi|^2
			+|*_nF^{nn}-\nabla^n\Phi|^2\bigr) d\Vol_n\to0,
		\end{gathered}
	\end{equation}
	and furthermore one can prove an energy identity (\cf \cite{Li}), which intuitively means that on most normal fibres, the restriction of $(A,\Phi)$ is well approximated by a charge-$Q$ monopole on $\R^3$. One question left open by \cite{Li} is how the energy density on the normal fibres varies along $\Sigma$.

	Suppose $D\to\infty$ and dilate by the normalised $L^2$-displacement scale
	$r_m=D/m \to 0$.	The task of this Section is to prove case \textup{(2)} of Thm. \ref{thm:convergence-alternative}, namely to extract a $Q$-valued harmonic self-dual 2-form (resp. 1-form) out of the fibrewise rescaled  weak limit of energy density measures in the  normal bundle.

	The strategy here has strong parallel to our companion project on the abelian Higgs equation \cite{LiOrriolsVortices}. We first extract a \emph{multivalued normal section} $V\in W^{1,2}$ from  the weak limit of the energy density. Here by the energy identity in \cite{Li} and the clustering behaviour of monopoles around their centres, in the $r_m$-rescaled coordinates, the energy profile on most normal fibres should be highly concentrated with characteristic length scale of order  $r_m^{-1}m^{-1}= D^{-1}\to 0$, which explains why it converges to a sum of point masses at $Q$ points, counted with multiplicity.  To mitigate the issue of the Coulomb tail of the monopoles, and to gain some BV control along $\Sigma$, it is useful to exploit the closed current $J$ which provides a continuity equation. This BV estimate implies some uniform integrability along $\Sigma$, which controls even those normal fibres which are not well approximated by monopoles. Together with some work to deal with the tail region, this establishes strong $L^1(\Sigma)$ convergence of the second moments of $J$ in the rescaled normal fibres.

	To show that the $L^2$ limit $V$ belongs to $W^{1,2}$, we need to bound its horizontal derivative. The foundation of this is the \emph{reverse Poincar\'e inequality} which controls the horizontal energy, as well as various other auxiliary quantities, and morally one tries to \emph{pass the continuity equation to the limit}, so that certain components of the current give rise to the velocity of the $Q$-valued normal section in the limit.  Some extra care is needed to get an essentially \emph{sharp upper bound} for $\int_{\Sigma_0} |\nabla V|^2$, see Lemma \ref{lem:centre-dirichlet}.  Since strong $L^2$ convergence identifies the curvature term in the Jacobi energy (Lemma \ref{lem:scalar-energy-moment}), this entails an upper bound  	$\mathcal J_\Sigma(V)\leq 0$. On the other hand, the $Q$-valued Weitzenb\"ock formula in Lemma \ref{lem:multivalued-calibrated-weitzenbock} expresses $\mathcal J_\Sigma(V)$ in terms of the Hodge theoretic energy of the corresponding $Q$-valued self-dual 2-form (resp. 1-form), which is in particular nonnegative, we are forced to have equality everywhere, so this limit $V$ must be harmonic. Harmonicity and the minimizing choice of $\Sigma$ then imply that $V$ is centred.

		\subsection{The continuity equation and normal moments}
		
		We adapt the continuity equation argument for the abelian Higgs equation in
		\cite{LiOrriolsVortices}, using the closed current $J$ from
		Section \ref{sect:normal-flux-energy-estimates} to control horizontal derivatives of the
		normal moments.
		By Cor. \ref{cor:reference-energy} in the case of $D^2=O(m)$ and
		Remark \ref{rmk:coarse-reverse-poincare} in the case of $D^2/m\to\infty$,
		\begin{equation}\label{eqn:rescaled-horizontal-energy-bound}
			m^{-2}(D^2+\mathcal E^t)\leq Cr_m^2.
		\end{equation}
		
		\begin{Notation}
		In the Fermi coordinates (\ref{eqn:fermi-metric}), let
		$\rho_m(x,z)=(x,r_mz)$ and define the rescaled current
		$J_m=\rho_m^*J$ for $|z|<r_0/r_m$.
		The normal bundle connection defines horizontal lifts $e_i$ of a
		local orthonormal tangent frame on $\Sigma$. In the original coordinates,
		the normal component of each $e_i$ with respect to the ambient orthogonal
		splitting is $O(|y|^2)$, by (\ref{eqn:fermi-metric}).
		Write $\partial_i^{\mathrm h}$ for differentiation along $e_i$ and
		$\partial_i$ for differentiation along the corresponding tangent vector
		on $\Sigma$. Parallel transport preserves the fibre volume $dz$.
		\end{Notation}

		The normal current density $\nu_m$ and flux $j_{m,i}$ are defined by
		\[
		J_m|_{N_x\Sigma}=\nu_m dz,\qquad
		(\iota_{e_i}J_m)|_{N_x\Sigma}=-\iota_{j_{m,i}}dz.
		\]
		The second moment of $\nu_m$ is
		\[
		\int_{N_x\Sigma}\chi(r_mz)^2z\otimes z \nu_m(x,z) dz,
		\]
		where $\chi=\chi_{r_0}$ is the cutoff from
		Section \ref{sect:normal-flux-energy-estimates}.
		
		Under the change of variables $y=r_mz$, the normal and horizontal
		energy measures
		\[
		\frac{|F^{nn}|_\kappa^2+|\nabla^n\Phi|_\kappa^2}{4\pi} d\Vol_n,
		\qquad
		\frac{\sum_i|\nabla_i\Phi|_\kappa^2+\sum_{i,\alpha}|F_{i\alpha}|_\kappa^2}{2\pi r_m^2} d\Vol_n,
		\]
		take the form $e_m^n dz$ and $e_m^t dz$, respectively. Thus $\int e_m^n dz=E^n(x)$.
		For integration on $N\Sigma$, extend these densities by zero outside
		$|z|<r_0/r_m$. The normal energy identity
		(\ref{eqn:normal-energy-excess}) implies
		\[
		|\nu_m|\leq e_m^n,\qquad
		\int(e_m^n-\nu_m) dz=E^n(x)-N_{r_0}(x)\geq0.
		\]
		
		On $|z|<r_0/r_m$, closedness of $J_m$ implies the
		\emph{continuity equation}
		\begin{equation}\label{eqn:monopole-continuity}
			\partial_i^{\mathrm h}\nu_m+\Div_z j_{m,i}=0.
		\end{equation}

		\begin{lem}\label{lem:normal-current-moments}
			The rescaled densities satisfy
			\begin{equation}\label{eqn:rescaled-normal-moment-bounds}
				\begin{split}
					&\int_{N\Sigma}e_m^n dz d\Vol_\Sigma\leq C,\qquad
					\int_{N\Sigma}|z|^2e_m^n dz d\Vol_\Sigma\leq C,\\
					&\int_{N\Sigma}(e_m^n-\nu_m) dz d\Vol_\Sigma\leq Cr_m^2.
				\end{split}
			\end{equation}
			For each smooth test function $\psi$ on $N\Sigma$ with compact support
			in the normal direction,  the pairings
			$\int\psi\nu_m d z$ are \emph{uniformly bounded} in $W^{1,1}(\Sigma)$. The second
			moments are also \emph{uniformly bounded} in
			$W^{1,1}(\Sigma)$ and hence \emph{precompact} in $L^1(\Sigma)$.
		\end{lem}
		
		\begin{proof}
			The mass bound is Lemma \ref{lem:normal-energy-flux} after dilation.
			For the remaining two bounds, the component estimates
			(\ref{eqn:normal-component-bound}), the normal energy identity
			(\ref{eqn:normal-energy-excess}), and the volume comparison
			(\ref{eqn:tubular-volume}) give
			\[
			\begin{split}
				\int_{N\Sigma}\bigl\{r_m^2|z|^2e_m^n+(e_m^n-\nu_m)\bigr\} dz d\Vol_\Sigma
				&\leq C\int_{T_{r_0}}|y|^2 d\mu_\kappa+Cm^{-2}\mathcal E^t\\
				&\leq Cm^{-2}(D^2+\mathcal E^t)\leq Cr_m^2.
			\end{split}
			\]
			Here we used (\ref{eqn:normal-horizontal-energies}) to bound the horizontal terms,
			and (\ref{eqn:displacement}) and (\ref{eqn:rescaled-horizontal-energy-bound})
			for the last two inequalities.
			The mixed metric estimate $g_{i\alpha}=O(|y|^2)$ in
			(\ref{eqn:fermi-metric}) also gives
			\[
			\int_{N\Sigma}e_m^t dz d\Vol_\Sigma
			\leq Cr_m^{-2}m^{-2}\mathcal E^t
			+Cr_m^2\int_{N\Sigma}|z|^4e_m^n dz d\Vol_\Sigma\leq C,
			\]
			since   $r_m^2|z|^4\leq r_0^2|z|^2$ on the support of $e_m^n$.
			The Cauchy-Schwarz inequality shows that
			$\sum_i|j_{m,i}|^2\leq C e_m^n e_m^t$.
			For each test function $\psi$ as in the statement, the continuity
			equation and integration   by parts in the normal fibres imply
			\[
			\partial_i\int\psi\nu_m dz
			=\int\bigl((\partial_i^{\mathrm h}\psi)\nu_m
			+\langle d_z\psi,j_{m,i}\rangle\bigr) dz.
			\]
			There is no boundary term for large $m$, since $\psi$ has compact
			support in the normal direction. The preceding bounds therefore imply
			\[
			\begin{split}
				\norm{\int\psi\nu_m dz}_{W^{1,1}(\Sigma)}
				&\leq C_\psi\int_{N\Sigma}e_m^n dz d\Vol_\Sigma\\
				&\quad+C_\psi\left(\int_{N\Sigma}e_m^n dz d\Vol_\Sigma\right)^{1/2}
				\left(\int_{N\Sigma}e_m^t dz d\Vol_\Sigma\right)^{1/2}
				\leq C_\psi,
			\end{split}
			\]
			where $C_\psi$ depends on $\psi$ and its first derivatives, but not on $m$.
			By the same argument and the second moment bound in
			(\ref{eqn:rescaled-normal-moment-bounds}), the second moments are uniformly
			bounded in $W^{1,1}(\Sigma)$.
			Rellich compactness makes these moments precompact in $L^1(\Sigma)$,
			hence uniformly integrable.
			
		\end{proof}

		\begin{prop}\label{prop:centre-compactness}
			After passing to a subsequence, there is a section
			$V\in L^2(\Sigma_0,\mathcal A_Q(N\Sigma_0))$ satisfying
			\begin{equation}\label{eqn:limiting-section-l2-normalisation}
				2\pi\int_{\Sigma_0}\sum_a|V_a|^2 d\Vol_{\Sigma_0}=1.
			\end{equation}
			After restriction to $T_{r_0}(\Sigma)$ and pushforward by
			$\rho_m^{-1}$, both $|F_A|^2 d\Vol_M/(2\pi m)$ and
			$|\nabla_A\Phi|^2 d\Vol_M/(2\pi m)$ converge weakly to
			\[
			d\Vol_{\Sigma_0}(x)\sum_{a=1}^Q\delta_{V_a(x)}(z).
			\]
			Moreover, for every Jacobi   field $\xi$ on $\Sigma_0$,
			\begin{equation}\label{eqn:limiting-section-jacobi-orthogonality}
				\int_{\Sigma_0}\left\langle\sum_jV_j,\xi\right\rangle d\Vol_{\Sigma_0}=0.
			\end{equation}
		\end{prop}

		
		\begin{proof}
			\noindent\emph{Step 1: Approximation by $Q$-tuples.}
			
			By the energy identity \cite[Thm. 5.5]{Li}, for each $\delta>0$,
			outside a subset of $\Sigma$ with volume at most $\delta$, there are
			finitely many balls $B_i=B_{s_i}(p_i)$ in the rescaled normal fibre,
			with
			\[
			s_i\leq\frac{C_\delta}{mr_m},\qquad
			Q_i\in\Z_{>0},\qquad \sum_iQ_i=Q.
			\]
			The normalized curvature energies of the balls differ from their
			charges $Q_i$ by errors whose absolute values sum to $O(\delta)$.
			The normalized curvature energy outside their union is also
			$O(\delta)$. On this complement,
			$|\Phi|\geq m/2$. Combining balls whose doubles intersect, we may
			assume that $2B_i=B_{2s_i}(p_i)$ are pairwise disjoint.
			
			Since $mr_m\to\infty$, choose $\delta\to0$ slowly enough that the
			maximum rescaled radius $s_m$ tends to zero. Each ball with
			$Q_i>0$ carries a definite amount of normalized energy, so concentration
			along $\Sigma$ allows us to arrange $\chi(r_mp_i)=1$ for these balls,
			after excluding a further subset of $\Sigma$ of volume $o(1)$.
			On the remaining set $\mathcal G_m$, define $V_m$ as the unordered
			$Q$-tuple containing each $p_i$ with multiplicity $Q_i$.
			Extend $V_m$ by $Q[\![0]\!]$ on $\Sigma\setminus\mathcal G_m$.
			
			On each rescaled normal fibre, write
			\[
			f_m=\frac{1}{2\pi}\rho_m^*\langle\Phi_\kappa,F^{nn}\rangle,
			\qquad c_m=\frac{1}{2\pi}\rho_m^*F_{U(1)}^{nn},
			\]
			where $F_{U(1)}$ is the real curvature of the induced connection on the
			eigenline bundle of the Higgs field. Then $d_zf_m=\nu_m dz$,
			while $c_m$ is closed   outside the balls and $\int_{\partial B_i}c_m=Q_i$.
			The curvature formula in the proof of Lemma \ref{lem:normal-energy-flux},
			pulled back by $\rho_m$, gives
			\[
			|f_m-c_m|\leq\frac{C}{mr_m}e_m^n.
			\]
			To compare the second moments, set $\psi_m(z)=\chi(r_mz)^2z\otimes z$. Choose
			cutoffs $\theta_i$ supported in $2B_i$, equal to one near $B_i$,
			with $|d\theta_i|\leq C/s_i$, and set
			$g=\psi_m+\sum_i\theta_i(\psi_m(p_i)-\psi_m)$.
			Since $g=\psi_m(p_i)$ near each $B_i$, Stokes theorem gives
			\[
			\int g\nu_m d z
			=\sum_iQ_i p_i\otimes p_i
			-\int_{B_{r_0/r_m}(N_x\Sigma)\setminus\bigcup_iB_i}dg\wedge(f_m-c_m).
			\]
			Here we used $\chi(r_mp_i)=1$ whenever $Q_i>0$.
			The bound $|d_z\psi_m|\leq C\chi(r_mz)|z|$ implies
			$|\psi_m(z)-\psi_m(p_i)|\leq Cs_i(\chi(r_mz)|z|+s_i)$ on $2B_i$.
			These estimates and $|\nu_m|\leq e_m^n$ give
			\[
			\begin{split}
				&\left|\int\chi(r_mz)^2z\otimes z \nu_m d z
				-\sum_iQ_i p_i\otimes p_i\right|\\
				&\quad\leq C\left(s_m+\frac{1}{mr_m}\right)
				\int\bigl(\chi(r_mz)|z|+s_m\bigr)e_m^n d z\\
				&\quad\leq C\left(s_m+\frac{1}{mr_m}\right)
				\left(\int\chi(r_mz)^2|z|^2e_m^n d z\int e_m^n d z\right)^{1/2}\\
				&\qquad+C\left(s_m^2+\frac{s_m}{mr_m}\right)\int e_m^n d z.
			\end{split}
			\]
			In the last inequality, we applied the Cauchy-Schwarz inequality.
			The RHS tends to zero in $L^1(\mathcal G_m)$ by
			(\ref{eqn:rescaled-normal-moment-bounds}). The uniform integrability in
			Lemma \ref{lem:normal-current-moments} implies that the contribution
			from $\Sigma\setminus\mathcal G_m$ also tends to zero. Hence
			\[
			\norm{\int\chi(r_mz)^2z\otimes z \nu_m d z
				-\sum_jV_{m,j}\otimes V_{m,j}}_{L^1(\Sigma)}\to0.
			\]
			Likewise, for each fixed   smooth compactly supported test function $\psi$,
			\[
			\norm{\int\psi\nu_m dz-\sum_j\psi(V_{m,j})}_{L^1(\Sigma)}\to0.
			\]

			\noindent\emph{Step 2: Strong convergence.}
			
			By Lemma \ref{lem:normal-current-moments} and Step 1, pass to a
			subsequence for which $\sum_jV_{m,j}\otimes V_{m,j}$ converges in
			$L^1$ and almost everywhere, and $\sum_j\psi(V_{m,j})$ converges
			almost everywhere for a countable dense family of test functions $\psi$.
			The second moments bound the $Q$-tuples at almost every base point,
			and the test functions determine a unique limit $V$.
			Uniform integrability of $\sum_j|V_{m,j}|^2$ then gives $V_m\to V$
			in $L^2$ with respect to the Almgren distance. In particular,
			\begin{equation}\label{eqn:second-moment-tensor-limit}
				\int\chi(r_mz)^2z\otimes z \nu_m d z
				\to\sum_j V_j\otimes V_j
				\quad\text{strongly in }L^1(\Sigma_0).
			\end{equation}
			The test function comparison in Step 1 identifies the weak limit of
			$\nu_m dz d\Vol_\Sigma$ as the asserted atomic measure.
			The rescaled curvature energy measures converge weakly to the same limit
			by Step 1 and (\ref{eqn:fibrewise-energy-l1}).
			Here the $L^1$ convergence of the fibre integrals makes the contribution
			from $\Sigma\setminus\mathcal G_m$ tend to zero.
			The estimates in (\ref{eqn:fibrewise-energy-l1}) also give
			\[
			\frac{1}{m}\int_{T_{r_0}}
			\bigl||F_A|^2-|\nabla_A\Phi|^2\bigr|d\Vol_M\to0,
			\]
			so the rescaled Higgs energy measures converge to the same limit.
			Also,
			\[
			\frac{|F^{nn}|^2+|\nabla^n\Phi|^2}{4\pi m}
			-\frac{\langle\nabla^n\Phi,*_nF^{nn}\rangle}{2\pi m}
			=\frac{|*_nF^{nn}-\nabla^n\Phi|^2}{4\pi m}
			\]
			shows that the normal component of
			$\frac{1}{2\pi m}\rho_m^*d\langle\Phi,F_A\rangle$, wedged with
			$\pi^*d\Vol_\Sigma$, shares the same limit.

			\noindent\emph{Step 3: Normalization and orthogonality.}
			
			We first show that, for fixed $\ell>0$ and compact $K\subset M\setminus\Sigma_0$,
			\begin{equation}\label{eqn:exterior-regularised-decay}
				\mu_\kappa(M\setminus T_\ell)+\int_K|J|d\Vol_M=o(r_m^2).
			\end{equation}
			If $D^2/m$ is bounded below, this  follows from
			(\ref{eqn:normal-flux-bound}), (\ref{eqn:coarse-energy}) and the
			Cauchy-Schwarz inequality. If $D^2/m\to0$, the proof of
			Cor. \ref{cor:reference-energy} gives $|F_A|\leq C_K$ and
			$|\Phi|\geq m-C_K$ on compact subsets of $M\setminus\Sigma_0$.
			The same curvature formula as in Step 1 gives
			$|F_\Phi-F_{U(1)}|d\Vol_M\leq(C/m)d\mu_\kappa$ there.
			For a smooth compactly supported test function $\eta\geq0$ on
			$M\setminus\Sigma_0$, closedness of $F_{U(1)}$ shows that
			\[
			\int_M\eta d\mu_\kappa
			=-\int_M d\eta\wedge(F_\Phi-F_{U(1)})\wedge\Theta
			\leq\frac{C}{m}\int_M|d\eta|d\mu_\kappa
			\leq C_\eta D^2/m^3.
			\]
			Choosing $\eta=1$ on $K$, the  Bianchi identity and the Cauchy-Schwarz
			inequality give
			\[
			\int_K|J|d\Vol_M
			\leq C\left(\frac{\mu_\kappa(K)}{m}
			\int_K|F_A|^2d\Vol_M\right)^{1/2}
			\leq C_KD/m^2=o(r_m^2).
			\]
			Equations (\ref{eqn:normal-flux-quantitative}) and
			(\ref{eqn:measure-flux-identity}), applied on fixed tubular annuli,
			give the estimate for $\mu_\kappa(M\setminus T_\ell)$.
			
			To prove (\ref{eqn:limiting-section-l2-normalisation}), we compare
			$r_m^{-2}\int_M w d\mu_\kappa$ with the second moments in
			(\ref{eqn:second-moment-tensor-limit}). Fix $0<\ell<r_0$.
			By (\ref{eqn:exterior-regularised-decay}), inserting $\chi_\ell^2$ in this
			integral changes it by $o_\ell(1)$. The same estimate for $J$ allows
			$\chi_\ell$ to replace $\chi$ in (\ref{eqn:second-moment-tensor-limit}),
			with an $o_\ell(1)$ error in $L^1(\Sigma)$.

			We estimate the difference of the truncated moments as follows:
			\[
			\begin{aligned}
			&\left|\frac{1}{r_m^2}\int_{T_\ell}\chi_\ell^2|y|^2d\mu_\kappa
			-2\pi\int_{N\Sigma}\chi_\ell(r_mz)^2|z|^2\nu_m dz d\Vol_\Sigma\right|\\
			&\leq C\left(\int_{N\Sigma}|z|^2e_m^n dz d\Vol_\Sigma\right)^{1/2}
			\left(\int_{N\Sigma}\chi_\ell(r_mz)^2|z|^2(e_m^n-\nu_m)
			dz d\Vol_\Sigma\right)^{1/2}+C\ell^2\\
			&\leq C\ell.
			\end{aligned}
			\]
			Here we applied the Cauchy-Schwarz inequality to bound the contribution of
			$\langle\nabla^n\Phi,\nabla^n\Phi-*_nF^{nn}\rangle_\kappa$.
			The $C\ell^2$ term accounts for the horizontal energy, using
			$m^{-2}\mathcal E^t\leq Cr_m^2$ from (\ref{eqn:rescaled-horizontal-energy-bound}),
			and the volume correction $\Jac_\Sigma=1+O(|y|^2)$ in
			(\ref{eqn:tubular-volume}). For the last inequality, we used
			(\ref{eqn:rescaled-normal-moment-bounds}) and $|z|\leq \ell/r_m$ on the support of
			$\chi_\ell(r_mz)$. Thus
			\[
			\begin{aligned}
			1-D^{-2}&=r_m^{-2}\int_M w d\mu_\kappa\\
			&=2\pi\int_{N\Sigma}\chi_\ell(r_mz)^2|z|^2\nu_m dz d\Vol_\Sigma
			+O(\ell)+o_\ell(1).
			\end{aligned}
			\]
			Applying (\ref{eqn:second-moment-tensor-limit}) and letting $m\to\infty$,
			then $\ell\downarrow0$, proves (\ref{eqn:limiting-section-l2-normalisation}).

			Fix a direction in the deformation parameter space and let
			$\xi$ and $\xi_m$ be the corresponding Jacobi fields on $\Sigma_0$
			and $\Sigma_{a_m}$, respectively. Then $\xi_m\to\xi$ smoothly.
			Comparing the first moments instead of the second moments by a similar
			argument, and applying the minimizing condition
			(\ref{eqn:reference-orthogonality}), we obtain
			\[
			0=\frac{1}{r_m}\int_{T_{r_0}}\langle y,\xi_m\rangle d\mu_\kappa
			=2\pi\int_{N\Sigma}\langle z,\xi_m\rangle\nu_m dz d\Vol_\Sigma
			+O_\xi(r_m).
			\]
			The second moment bound (\ref{eqn:rescaled-normal-moment-bounds}) controls the
			integral of $|z||\nu_m|$ over $|z|>R$ by $C/R$, so the weak convergence
			from Step 2 applies to the linear test function $\langle z,\xi_m\rangle$.
			Letting $m\to\infty$ proves (\ref{eqn:limiting-section-jacobi-orthogonality}).
		\end{proof}

		\subsection{The sharp \texorpdfstring{$L^2$}{L2} gradient estimate}

		\begin{lem}\label{lem:centre-dirichlet}
			The section $V$ in Prop. \ref{prop:centre-compactness} belongs to
			$W^{1,2}(\Sigma_0,\mathcal A_Q(N\Sigma_0))$. In the case $D^2=O(m)$,
			\begin{equation}\label{eqn:sharp-relative-dirichlet}
				\begin{split}
					\int_{\Sigma_0}\sum_a|\nabla V_a|^2 d\Vol_{\Sigma_0}
					\leq\liminf_m\frac{1}{2\pi m r_m^2}
					\int_{T_{r_0}}\Bigl(&|(F_\Phi-f)^{tn}|^2+|d^tu|^2\\
					&+|PF^{tn}|^2+|P\nabla^t\Phi|^2\Bigr) d\Vol_M.
				\end{split}
			\end{equation}
			In the case $D^2/m\to\infty$, the same inequality holds with the
			integrand on the RHS replaced by $|F^{tn}|^2+|\nabla^t\Phi|^2$.
			For every $0<r<r_0$ fixed independently of $m$, the inequality remains
			valid with $T_{r_0}$ on the RHS replaced by $T_r(\Sigma)$.
		\end{lem}
		
		\begin{proof}
			\noindent\emph{Step 1: The limiting flux.}
			Apply the normal and mixed decomposition used for $J$ to the closed current
			$\frac{1}{2\pi m}d\langle\Phi,F_A\rangle$.
			After rescaling, its normal component converges weakly to the atomic
			measure described in Prop. \ref{prop:centre-compactness}.
			
			We take a subsequence realising the liminf on the RHS. In the case
			$D^2=O(m)$, write
			\[
			B=\lim_m\frac{1}{2\pi m r_m^2}
			\int_{T_{r_0}}\bigl(|(F_\Phi-f)^{tn}|^2+|d^tu|^2
			+|PF^{tn}|^2+|P\nabla^t\Phi|^2\bigr) d\Vol_M\leq C.
			\]
			For $D^2/m\to\infty$, define $B$ by the same limit with integrand
			$|F^{tn}|^2+|\nabla^t\Phi|^2$. The bound follows from
			Cor. \ref{cor:reference-energy} in the first case and
			(\ref{eqn:coarse-energy}) in the second.

			When $D^2=O(m)$, Lemma \ref{lem:bounded-reference} bounds $f^{tn}$
			and $d^th$ uniformly. Since $B<\infty$, the Cauchy-Schwarz inequality
			shows that replacing
			the integrand in the definition of $B$ by
			$|F^{tn}|^2+|\nabla^t\Phi|^2$ changes its integral over $T_{Cr_m}$
			by $o(mr_m^2)$, for each fixed $C>0$.
			We now replace the tangential directions defined by the ambient metric
			orthogonal splitting with the horizontal lifts of the normal bundle
			connection. In Fermi coordinates, the lifts differ from their tangential
			projections by normal vector fields of size $O(r_m^2)$ on $T_{Cr_m}$,
			by (\ref{eqn:fermi-metric}). The $O(m)$ normal energy bound in
			(\ref{eqn:fibrewise-energy-l1}), together with the preceding
			$O(mr_m^2)$ horizontal energy bound, shows that this change of splitting
			alters the energy by $O(mr_m^3)=o(mr_m^2)$.
			After dilation, replacing the metric and volume form by the bundle
			metric and $d\Vol_\Sigma dz$ introduces a further $o(mr_m^2)$ error,
			by (\ref{eqn:fermi-metric}).

			For a normal vector $\xi$, the  Cauchy-Schwarz inequality gives
			\[
			\bigl|\langle\iota_{e_i}d\langle\Phi,F_A\rangle,*_n\xi^\flat\rangle\bigr|^2
			\leq\left(|\nabla_i\Phi|^2+\sum_\alpha|F_{i\alpha}|^2\right)
			\left(|\iota_\xi(*_nF^{nn})|^2
			+|\xi|^2|\nabla^n\Phi|^2-|\nabla_\xi\Phi|^2\right).
			\]
			The second factor is
			\[
			\frac{1}{2}|\xi|^2\bigl(|F^{nn}|^2+|\nabla^n\Phi|^2\bigr)
			+O\!\left(|\xi|^2(|F^{nn}|+|\nabla^n\Phi|)
			|*_nF^{nn}-\nabla^n\Phi|\right).
			\]
			The coefficient in front of the main term is important for the sharp
			estimate later. After dilation and division by $m$, the error term tends
			to zero in $L^1$ on each fixed normal ball, by
			(\ref{eqn:fibrewise-energy-l1}) and the Cauchy-Schwarz inequality. The contractions
			\[
			\left.\frac{1}{2\pi m}\iota_{e_i}\rho_m^*d\langle\Phi,F_A\rangle
			\right|_{N_x\Sigma}
			\]
			therefore define flux   measures with locally bounded total variation.
			Write $j_i$ for their local weak limits, with the sign convention used
			in the definition of $j_{m,i}$.
			
			Summing over $i$, applying the Cauchy-Schwarz inequality once more,
			and passing the inequality to the limit, we obtain for every smooth
			compactly supported family of normal test vector fields $\xi_i$
			on $N\Sigma_0$
			\[
			\left|\sum_i\int_{N\Sigma_0}\langle\xi_i,dj_i\rangle\right|
			\leq B^{1/2}
			\left(\int_{\Sigma_0} \sum_{i,a}|\xi_i(x,V_a)|^2 d\Vol_{\Sigma_0}\right)^{1/2}.
			\]
			Here the normal energy measures converge to
			$d\Vol_{\Sigma_0}(x)\sum_a\delta_{V_a(x)}$ by
			Prop. \ref{prop:centre-compactness} and (\ref{eqn:fibrewise-energy-l1}).
			The Riesz representation theorem therefore supplies
			densities $v_i$ such that
			\[
			j_i=v_i d\Vol_{\Sigma_0}(x)\sum_a\delta_{V_a(x)},\qquad
			\int_{\Sigma_0}\sum_{i,a}|v_i(x,V_a)|^2 d\Vol_{\Sigma_0}\leq B.
			\]
			
			\noindent\emph{Step 2: Derivatives of the limiting centres.}
			The argument is almost identical to \cite[proof of Prop. 6.2, Step 4]{LiOrriolsVortices}.
			Since $\frac{1}{2\pi m}d\langle\Phi,F_A\rangle$ is closed,
			its rescaled normal and mixed components satisfy a continuity equation
			of the form (\ref{eqn:monopole-continuity}).
			Passing to the limit yields
			\[
			\partial_i\left(\sum_a\zeta(x,V_a)\right)
			=\sum_a\bigl((\partial_i^{\mathrm h}\zeta)(x,V_a)
			+d_z\zeta(x,V_a)\cdot v_i(x,V_a)\bigr)
			\]
			in distributions, for each smooth test function $\zeta$ on $N\Sigma_0$
			with compact support in the normal direction.

			Apply the continuity equation criterion
			\cite[Lem. 8.1.2 and Thm. 8.3.1]{AmbrosioGigliSavare} to the probability measures
			$Q^{-1}\sum_a\delta_{V_a}$ along almost every coordinate line on $\Sigma_0$,
			using a parallel normal frame. Finite second moments and square
			integrable velocity follow from $V\in L^2$ and the bound in Step 1.
			For these atomic measures, the $2$-Wasserstein distance is $Q^{-1/2}$
			times the Almgren distance $d_{\mathcal A_Q}$. Thus the criterion gives
			absolute continuity of $V$ along these lines, with squared covariant
			speed at most $\sum_a|v_i(x,V_a)|^2$.
			In a smooth local normal frame, the difference between ordinary and
			covariant derivatives is linear in $V$, with bounded connection
			coefficients. Since $V\in L^2$, this difference also belongs to $L^2$.
			Absolute continuity on almost every coordinate line and the $L^2$
			bound on the derivatives therefore imply
			$V\in W^{1,2}(\Sigma_0,\mathcal A_Q(N\Sigma_0))$.
			Applying the same argument along the integral curves of each vector field
			in a local orthonormal frame on $\Sigma_0$ gives
			\[
			\sum_a|\nabla_iV_a|^2\leq\sum_a|v_i(x,V_a)|^2
			\quad\text{almost everywhere}.
			\]
			Here the covariant derivatives are understood in the $Q$-valued
			sense of \cite[Prop. 2.17]{DeLellisSpadaro}. Summing, integrating and using Step 1,
			\[
			\int_{\Sigma_0}\sum_a|\nabla V_a|^2 d\Vol_{\Sigma_0}
			\leq\int_{\Sigma_0}\sum_{i,a}|v_i(x,V_a)|^2 d\Vol_{\Sigma_0}
			\leq B,
			\]
			which proves (\ref{eqn:sharp-relative-dirichlet}).
			Under $y=r_mz$, the compact support of each fixed test vector field
			is contained in any fixed tubular neighbourhood of $\Sigma$ for all
			sufficiently large $m$. Thus the same argument proves the last assertion.
		\end{proof}

		\begin{rmk}
			The limiting section $V$ is constructed using the regularised current
			$J_m$, whose better localisation is useful for controlling the second
			moment. On the other hand, the closed current
			$\frac{1}{2\pi m}d\langle\Phi,F_A\rangle$ is better suited to obtaining
			the sharp constant in the $L^2$ gradient estimate.
		\end{rmk}

		\subsection{The Jacobi form}
		\label{sect:jacobi-form}
		
		We now compare the Dirichlet lower bound with the curvature term
		in calibrated second variation. Write
		\[
		\begin{split}
			\mathcal R_\Sigma(v,v)&=\sum_i\langle R(e_i,v)v,e_i\rangle
			+\sum_{i,j}\langle\mathrm{II}(e_i,e_j),v\rangle^2,\\
			\mathcal J_\Sigma(V)&=\int_\Sigma\sum_a
			\bigl(|\nabla V_a|^2-\mathcal R_\Sigma(V_a,V_a)\bigr) d\Vol_\Sigma.
		\end{split}
		\]
		Here $e_i$ is an orthonormal tangent frame and $\mathrm{II}$ is the
		second fundamental form of $\Sigma$. The following identity shows that
		$\mathcal J_\Sigma(V)$ is  nonnegative and vanishes precisely when the
		corresponding multivalued forms are harmonic. For a single valued normal
		vector field, this agrees with McLean's second variation formula
		\cite[Thms. 3.13 and 4.9]{McLean}.

		\begin{lem}\label{lem:multivalued-calibrated-weitzenbock}
			For a $W^{1,2}$ section $V$ of $\mathcal A_Q(N\Sigma)$, define the
			1-form $\alpha_a=(\iota_{V_a}\omega)|_\Sigma$ in the Calabi-Yau case
			and the self-dual 2-form $\beta_a=(\iota_{V_a}\varphi)|_\Sigma$
			in the $G_2$ case. Then
			\[
			\mathcal J_\Sigma(V)=
			\begin{cases}
				\displaystyle\int_\Sigma\sum_a
				(|d\alpha_a|^2+|d^*\alpha_a|^2) d\Vol_\Sigma,
				&\text{Calabi-Yau case},\\[4pt]
				\displaystyle\int_\Sigma\sum_a|d\beta_a|^2 d\Vol_\Sigma,
				&G_2\text{ case}.
			\end{cases}
			\]
			The $W^{1,2}$ section $V$ is approximately differentiable almost
			everywhere. The derivatives above are interpreted using its
			approximate differential.
		\end{lem}
		
		\begin{proof}
			The maps $v\mapsto(\iota_v\omega)|_\Sigma$ and
			$v\mapsto(\iota_v\varphi)|_\Sigma/\sqrt{2}$ are parallel isometries
			from $N\Sigma$ to $T^*\Sigma$ and $\Lambda^2_+T^*\Sigma$, respectively.
			Write $(d+d^*)^2=\nabla^*\nabla+\mathscr R$ on
			$\Lambda^*T^*\Sigma$. The pointwise curvature identities of
			Tsai--Wang \cite[Appendices A.1 and A.2.4]{TsaiWang} give
			\[
			-\mathcal R_\Sigma(v,v)=
			\begin{cases}
				\langle\mathscr R\alpha,\alpha\rangle,
				&\text{Calabi-Yau case},\\[2pt]
				\frac{1}{2}\langle\mathscr R\beta,\beta\rangle,
				&G_2\text{ case},
			\end{cases}
			\]
			where $\alpha=(\iota_v\omega)|_\Sigma$ and
			$\beta=(\iota_v\varphi)|_\Sigma$.
			Their coassociative convention uses anti-self-dual forms in place of
			our self-dual forms; see \cite[Remark A.1]{TsaiWang}.

			Apply the $Q$-valued Weitzenb\"ock formula \cite[Prop. 2.1]{LiPariseZhang}
			on the closed manifold $\Sigma$ to $\alpha_a$ or $\beta_a/\sqrt{2}$.
			The parallel isometries identify the covariant derivative terms,
			and the curvature identities identify the remaining terms.
			This proves the assertion, since in the $G_2$ case
			$*\beta_a=\beta_a$ gives $|d^*\beta_a|=|d\beta_a|$.
		\end{proof}

		\subsection{Energy comparison and harmonicity}
		
		The energy comparison in Section
		\ref{sect:reverse-Poincare} contains terms arising from the quadratic
		correction $-\frac{1}{2}\mathcal R_\Sigma(y,y)$ to the volume factor
		$\Jac_\Sigma$. We identify their normalised limit with the curvature
		term in $\mathcal J_{\Sigma_0}(V)$.

		\begin{lem}\label{lem:scalar-energy-moment}
			For each fixed sufficiently small $\ell>0$,
			\begin{equation}\label{eqn:scalar-energy-moment-limit}
				\begin{split}
					&\lim_m\frac{m}{D^2}\int\chi_\ell\mathcal R_\Sigma(y,y)
					\bigl(|du|^2+|P\nabla_A\Phi|^2\bigr) d\Vol_M
					\\
					&\hspace{18mm}=2\pi\int_{\Sigma_0}\sum_a\mathcal R_{\Sigma_0}(V_a,V_a) d\Vol_{\Sigma_0}.
				\end{split}
			\end{equation}
			Moreover,
			\begin{equation}\label{eqn:higgs-error-exterior-gradient-bound}
				\int_{M\setminus T_\ell}|du|^2 d\Vol_M=o_\ell(D^2/m).
			\end{equation}
		\end{lem}

		\begin{proof}
			Since $D\to\infty$ and $\mathcal E^t\leq CD^2$,
			Prop. \ref{prop:relative-scalar-l2} gives
			\[
			\norm{u}_2^2=o(D^2/m),\qquad
			\norm{h_\kappa+m-|\Phi|}_1=o(r_m^2).
			\]
			For every smooth compactly supported test function $\psi$, the bound
			on $\norm{h_\kappa+m-|\Phi|}_1$ implies
			\[
			\int\psi( d\mu- d\mu_\kappa)
			=-\int(h_\kappa+m-|\Phi|)\Lap\psi d\Vol_M=o_\psi(r_m^2).
			\]
			The two measures have equal total mass. Testing against a cutoff
			equal to one near $\Sigma$ and applying
			(\ref{eqn:exterior-regularised-decay}) therefore gives
			\begin{equation}\label{eqn:higgs-norm-measure-exterior-decay}
				\mu(M\setminus T_\ell)=o_\ell(r_m^2).
			\end{equation}
			The second moment comparison in the proof of
			Prop. \ref{prop:centre-compactness}, with $\mathcal R_\Sigma(y,y)$
			in place of $|y|^2$, gives
			\[
			\lim_m r_m^{-2}\int\chi_\ell\mathcal R_\Sigma(y,y) d\mu_\kappa
			=2\pi\int_{\Sigma_0}\sum_a\mathcal R_{\Sigma_0}(V_a,V_a) d\Vol_{\Sigma_0}.
			\]
			By (\ref{eqn:exterior-regularised-decay}), changing the cutoff on a fixed
			annulus introduces an $o(1)$ error in the normalised integral, so the
			comparison as $\ell\downarrow0$
			gives this limit for every fixed $\ell$. The preceding estimate for
			$\mu-\mu_\kappa$ gives the same limit with $\mu$ in place of $\mu_\kappa$.

			Apply (\ref{eqn:scalar-cancellation}) with
			$\psi=\chi_\ell\mathcal R_\Sigma(y,y)$. Its two errors satisfy
			\[
			\begin{gathered}
				\left|\int\psi h d\mu\right|\leq C_\ell D/m=o_\ell(D^2/m),\\
				\left|\int(\Lap\psi)u^2 d\Vol_M\right|=o_\ell(D^2/m).
			\end{gathered}
			\]
			The first bound follows from $|\psi h|\leq C_\ell|y|$ and the second
			moment bound (\ref{eqn:higgs-norm-measure-moment}); the second follows from
			the bound $\norm{u}_2^2=o(D^2/m)$ above. Combining
			(\ref{eqn:scalar-cancellation}) with these estimates and the preceding
			moment limit proves (\ref{eqn:scalar-energy-moment-limit}).
			
			Finally, test $\Lap u=\mu$ away from $\Sigma$
			against $-(1-\chi_\ell)u$. Integration by parts gives
			\[
			\begin{split}
				\int(1-\chi_\ell)|du|^2 d\Vol_M
				&=-\int(1-\chi_\ell)u d\mu
				+\frac{1}{2}\int\Lap(1-\chi_\ell)u^2 d\Vol_M\\
				&\leq(m+C_\ell)\mu(M\setminus T_{\ell/2})
				+C_\ell\norm{u}_{L^2(T_\ell\setminus T_{\ell/2})}^2\\
				&=o_\ell(D^2/m).
			\end{split}
			\]
			The boundary term at infinity vanishes for fixed $m$ by the decay used in
			Lemma \ref{lem:scalar-cancellation}. This proves
			(\ref{eqn:higgs-error-exterior-gradient-bound}).
		\end{proof}

		\begin{prop}\label{prop:signed-jacobi-bound}
			The limiting section satisfies $\mathcal J_{\Sigma_0}(V)=0$ and is
			harmonic and centred.  In particular, this alternative cannot occur for $Q=1$.
		\end{prop}

		\begin{proof}
			Fix $0<\ell<r_0/2$ and take $\chi=\chi_{2\ell}$ in
			Section \ref{sect:nonabelian-energy-estimate}, so that $\chi=1$ on $T_\ell$.
			The Jacobian factor in (\ref{eqn:tubular-volume}) has the following
			expansion in Fermi coordinates:
			\begin{equation}\label{eqn:jacobi-volume-expansion}
				\Jac_\Sigma=1-\frac{1}{2}\mathcal R_\Sigma(y,y)+O(|y|^3).
			\end{equation}
			For $D^2=O(m)$, we prove the \emph{sharper reverse Poincar\'e inequality}
			\begin{equation}\label{eqn:sharp-reverse-poincare}
			\begin{split}
				&\int_{T_\ell}\bigl\{|(F_\Phi-f)^{tn}|^2+|d^tu|^2
				+|PF^{tn}|^2+|P\nabla^t\Phi|^2\bigr\}d\Vol_M\\
				&\quad-\int_{T_\ell}\chi_\ell\mathcal R_\Sigma(y,y)
				\bigl(|du|^2+|P\nabla_A\Phi|^2\bigr)d\Vol_M
				\leq C\ell D^2/m+o_\ell(D^2/m),
			\end{split}
			\end{equation}
			where $C$ is independent of $\ell$.
			If $D^2/m\to\infty$, (\ref{eqn:sharp-reverse-poincare}) holds with
			the first integrand replaced by $|F^{tn}|^2+|\nabla^t\Phi|^2$.
			In the case $D^2=O(m)$, the inequality remains valid after adding
			\[
			\int_{M\setminus T_{2\ell}}\Bigl(\frac{1}{2}|F_\Phi-f|^2
			+|PF_A|^2+|P\nabla_A\Phi|^2\Bigr)d\Vol_M
			\]
			to the LHS.

			For $D^2=O(m)$, the strategy is to apply the energy formula
			(\ref{eqn:exact-relative-energy}); for $D^2/m\to\infty$, we apply
			the integral identity in Remark \ref{rmk:full-normal-current}.
			In both cases, the curvature integral in
			(\ref{eqn:sharp-reverse-poincare}) comes from the quadratic term in
			(\ref{eqn:jacobi-volume-expansion}).
			The two main sources of error are the boundary terms from
			integration by parts and the metric expansion in Fermi coordinates.
			The boundary errors on $T_{2\ell}\setminus T_\ell$ are $o_\ell(D^2/m)$,
			while the $O(|y|^3)$ remainder in
			(\ref{eqn:jacobi-volume-expansion}) gives an $O(\ell D^2/m)$ error.

			First suppose $D^2=O(m)$. Apply
			(\ref{eqn:exact-relative-energy}) with $\ell$ in place of $r_0$,
			so that $\chi=\chi_{2\ell}$. The energy $\mathcal E$ contains the
			first integral on the LHS of (\ref{eqn:sharp-reverse-poincare})
			with coefficient one.
			By (\ref{eqn:jacobi-volume-expansion}), the two Jacobian terms
			on $T_\ell$ satisfy
			\[
			\begin{aligned}
				&\int_{T_\ell}\Bigl\{(1-\Jac_\Sigma^{-2})|d^nu|^2
				-2(\Jac_\Sigma^{-1}-1)\langle P\nabla^n\Phi,*_nF^{nn}\rangle\Bigr\}d\Vol_M\\
				&\quad=-\int_{T_\ell}\mathcal R_\Sigma(y,y)
				\bigl(|du|^2+|P\nabla_A\Phi|^2\bigr)d\Vol_M+O(\ell D^2/m).
			\end{aligned}
			\]
			The curvature integral gives the second term in
			(\ref{eqn:sharp-reverse-poincare}). The error from replacing
			$P(*_nF^{nn})$ by $P\nabla^n\Phi$ is bounded using
			(\ref{eqn:weighted-relative-scalar}), Cor. \ref{cor:reference-energy}
			and the Cauchy--Schwarz inequality:
			\[
			\begin{aligned}
				&\int_{T_\ell}|y|^2|P\nabla^n\Phi|
				|P(*_nF^{nn}-\nabla^n\Phi)|d\Vol_M\\
				&\quad\leq \ell\norm{|y|P\nabla^n\Phi}_{L^2(T_\ell)}
				\norm{P(*_nF^{nn}-\nabla^n\Phi)}_{L^2(T_\ell)}
				\leq C\ell D^2/m.
			\end{aligned}
			\]
			Replacing normal derivatives by full derivatives has error
			$O(\ell^2D^2/m)$ by the horizontal energy bound in
			Cor. \ref{cor:reference-energy}.
			
			Now we estimate the terms away from $\Sigma$.
			Equations (\ref{eqn:higgs-error-exterior-gradient-bound}) and
			(\ref{eqn:higgs-norm-measure-exterior-decay}), together with
			$|P\nabla_A\Phi|^2d\Vol_M\leq m\,d\mu$, give
			\[
			\int_{M\setminus T_{\ell/2}}
			\bigl(|du|^2+|P\nabla_A\Phi|^2\bigr)d\Vol_M=o_\ell(D^2/m).
			\]
			On $M\setminus T_\ell$, Young's inequality gives
			\[
			2\langle F_\Phi-f,*(du\wedge\tilde{\Theta})\rangle-|du|^2
			\leq\frac{1}{2}|F_\Phi-f|^2+C_\ell|du|^2.
			\]
			The first term on the RHS is absorbed by half of the exterior
			curvature integral in $\mathcal E$.
			The integral of $C_\ell|du|^2$ is $o_\ell(D^2/m)$, as is the term
			containing $1-\chi^2$ on the RHS of (\ref{eqn:exact-relative-energy}).
			Moreover, (\ref{eqn:weighted-relative-scalar}) and
			Cor. \ref{cor:reference-energy} give
			$\int_{T_{2\ell}\setminus T_\ell}|PF_A|^2d\Vol_M\leq C_\ell D^2/m$.
			Using this curvature bound and the preceding estimate for
			$P\nabla_A\Phi$, the Cauchy--Schwarz inequality bounds both
			the integral containing $d(\chi^2)$ and the Jacobian integral
			over $T_{2\ell}\setminus T_\ell$ by $o_\ell(D^2/m)$.
			Inserting $\chi_\ell$ in the curvature integral also changes it by
			$o_\ell(D^2/m)$.
			
			The linear pairing and $C_{\mathrm{top}}$ on the RHS of
			(\ref{eqn:exact-relative-energy}) are $o_\ell(D^2/m)$ by
			Lemma \ref{lem:linear-comparison} and Cor. \ref{cor:reference-energy},
			since $D\to\infty$.
			Finally, the $O(|y|^3)$ remainder in the Fermi coordinate
			expansion gives an $O(\ell D^2/m)$ error by
			(\ref{eqn:weighted-relative-scalar}) and Cor. \ref{cor:reference-energy}.
			Combining these estimates in (\ref{eqn:exact-relative-energy})
			proves (\ref{eqn:sharp-reverse-poincare}), with the additional
			integral over $M\setminus T_{2\ell}$ on the LHS.
			\par
			
			Now suppose $D^2/m\to\infty$. Combining the identity in
			Remark \ref{rmk:full-normal-current} with the curvature bound
			(\ref{eqn:curvature-energy-on-compact-sets}) and completing the square, we obtain
			\[
			\begin{aligned}
			&\int_{T_{2\ell}}\chi^2\Bigl\{|*_nF^{nn}-\Jac_\Sigma^{-1}\nabla^n\Phi|^2
			+|F^{tn}|^2+|F^{tt}|^2+|\nabla^t\Phi|^2\\
			&\hspace{3em}+(1-\Jac_\Sigma^{-2})|\nabla^n\Phi|^2\Bigr\}d\Vol_M\\
			&\quad\leq C+\int_M(1-\chi^2)|\nabla_A\Phi|^2d\Vol_M
			-2\int_M\langle\nabla_A\Phi\wedge F_A\rangle
			\wedge d(\chi^2)\wedge\lambda.
			\end{aligned}
			\]
			Since $\chi=1$ on $T_\ell$, the terms $|F^{tn}|^2+|\nabla^t\Phi|^2$
			give the first integral in (\ref{eqn:sharp-reverse-poincare}).
			By (\ref{eqn:jacobi-volume-expansion}),
			$1-\Jac_\Sigma^{-2}=-\mathcal R_\Sigma(y,y)+O(|y|^3)$.
			Replacing normal derivatives by full derivatives in the curvature
			integral has error $O(\ell^2D^2/m)$ by (\ref{eqn:coarse-energy}).
			Since $|\nabla_A\Phi|^2-|du|^2-|P\nabla_A\Phi|^2
			=2\langle du,dh\rangle+|dh|^2$ and
			$\int_{T_{r_0}}|y|^2|dh|^2d\Vol_M\leq C$,
			the Cauchy--Schwarz inequality and
			(\ref{eqn:weighted-relative-scalar}) bound the error in replacing
			$|\nabla_A\Phi|^2$ by $|du|^2+|P\nabla_A\Phi|^2$ in this integral
			by $C(1+D/\sqrt m)=o(D^2/m)$.
			
			Now we estimate the boundary terms. The exterior estimate above
			and $\norm{dh}_{L^2(M\setminus T_{\ell/2})}=O_\ell(1)$ give
			\[
			\int_{M\setminus T_{\ell/2}}|\nabla_A\Phi|^2d\Vol_M
			\leq\int_{M\setminus T_{\ell/2}}
			\bigl(2|du|^2+|P\nabla_A\Phi|^2+2|dh|^2\bigr)d\Vol_M
			=o_\ell(D^2/m).
			\]
			This controls the term containing $1-\chi^2$ and the change from
			$\chi^2$ to $\chi_\ell$ in the curvature integral. Together with the
			curvature bound (\ref{eqn:coarse-energy}) on $T_{2\ell}\setminus T_\ell$,
			it also bounds the term containing $d(\chi^2)$ by $o_\ell(D^2/m)$.
			Finally, $\int_{T_{r_0}}|y|^2|\nabla_A\Phi|^2d\Vol_M\leq CD^2/m$
			by (\ref{eqn:weighted-relative-scalar}), (\ref{eqn:coarse-energy})
			and the weighted bound for $dh$. The $O(|y|^3)$ term in the
			expansion of $1-\Jac_\Sigma^{-2}$ therefore gives an $O(\ell D^2/m)$
			error. Since $D^2/m\to\infty$, (\ref{eqn:sharp-reverse-poincare}) follows.
			\par
			
			In both cases, divide (\ref{eqn:sharp-reverse-poincare}) by $2\pi D^2/m$.
			The gradient upper bound in Lemma \ref{lem:centre-dirichlet} and the
			convergence of the curvature integral in Lemma \ref{lem:scalar-energy-moment} give
			$\mathcal J_{\Sigma_0}(V)\leq C\ell$, with $C$ independent of $\ell$.
			Letting $\ell\downarrow0$ and applying
			Lemma \ref{lem:multivalued-calibrated-weitzenbock} gives
			$\mathcal J_{\Sigma_0}(V)=0$ and harmonicity.
			The sum $\sum_jV_j$ is therefore a Jacobi field by elliptic regularity.
			Taking $\xi=\sum_jV_j$ in (\ref{eqn:limiting-section-jacobi-orthogonality}) gives
			$\sum_jV_j=0$, which contradicts (\ref{eqn:limiting-section-l2-normalisation}) when $Q=1$.
		\end{proof}


		\begin{proof}[Proof of Thm. \ref{thm:exterior-convergence}]
			By Cor. \ref{cor:exterior-regularity} and
			Prop. \ref{prop:exterior-identification}, it remains to show that the
			defect measure on $M\setminus\Sigma_0$ vanishes.
			Fix a compact $K\subset M\setminus\Sigma_0$ and choose $r_0$ so that
			$T_{2r_0}(\Sigma)$ is disjoint from $K$.
			If $D^2/m\to0$, Cor. \ref{cor:reference-energy} and
			(\ref{eqn:weighted-relative-scalar}) show that
			$F_\Phi-f$, $PF_A$, $P\nabla_A\Phi$ and $du$
			converge to zero in $L^2(K)$.
			It remains to consider a subsequence on which $D^2/m$ is bounded
			above and away from zero. Then $D\to\infty$.
			
			Keeping the nonnegative exterior terms in the proof of
			Prop. \ref{prop:signed-jacobi-bound} gives
			\[
			\mathcal J_{\Sigma_0}(V)
			+\limsup_m\frac{m}{2\pi D^2}
			\int_K\Bigl\{\frac{1}{2}|F_\Phi-f|^2+|F|^2-|F_\Phi|^2
			+|\nabla\Phi|^2-|d|\Phi||^2\Bigr\} d\Vol_M\leq C\ell.
			\]
			Here we first choose a subsequence realizing the limsup, then pass
			to a further subsequence to obtain the limiting section $V$.
			Since $\mathcal J_{\Sigma_0}(V)\geq0$, letting $\ell\downarrow0$ shows
			that the integral over $K$ is $o(D^2/m)$ and hence tends to zero.
			The gradient of $u$ tends to zero in $L^2(K)$ by
			(\ref{eqn:higgs-error-exterior-gradient-bound}).
			
			In either case, recombining the components  parallel and orthogonal
			to $\Phi$ gives
			\[
			|F_A|^2+|\nabla_A\Phi|^2\to|f^0|^2+|dh^0|^2
			\quad\text{in }L^1(K).
			\]
			Thus the defect measure vanishes. Hence $\varepsilon$-regularity
			gives the asserted smooth convergence modulo gauge on $M\setminus\Sigma_0$.
			
		\end{proof}


		\section{Convergence to a Fueter section}
		\label{sect:fueter-limit}

		Throughout this section, assume $\sup_m D<\infty$ and let
		$\Sigma$ be the minimizing reference submanifold from Section
		\ref{sect:choosing-reference-submanifold}. Our goal here is to prove alternative (1) of the main Theorem \ref{thm:convergence-alternative}.

		The strategy here shares many common ingredients with our companion project on the abelian Higgs equation \cite{LiOrriolsVortices}. The main idea is to introduce a \emph{gauge invariant distance function} $d_{2,R}$    between  field configurations $(A,\Phi)$ on the normal fibres together with some framing data. On most normal fibres, these fibrewise restrictions $(A_x, \Phi_x) $ are well approximated by charge $Q$-monopoles, according to the energy identity in \cite{Li}. The framing data is induced by radial parallel transport, and $(A_x,\Phi_x)$ at large radius on the rescaled normal fibres is well approximated by the Dirac framing.

		On the other hand, the $L^2$-gradients of these distance functions from reference monopole configurations $q$ are controlled by the horizontal part of the energy, which has a uniform bound by the reverse Poincar\'e inequality. By Rellich compactness, a subsequence of these distance functions converges weakly in $W^{1,2}$ and strongly in $L^2$, giving a limiting $W^{1,2}$ section $\sigma$ of the framed monopole moduli bundle $\underline{\mathcal M}_Q \to \Sigma_0$.

		By taking the horizontal component of the $G_2$ (resp. CY) monopole equation, we get a linear relation involving the mixed curvature and the tangential derivative of the Higgs field (\cf Prop. \ref{prop:normal-profiles}) up to $L^2$-small error. By passing to the weak limit, this shows the $W^{1,2}$ section $\sigma$ is in fact a \emph{Fueter section} (\cf Prop. \ref{prop:limiting-fueter}).



		\subsection{Monopole approximation at the mass scale}
		\label{sect:monopole-approximation-mass-scale}
		
		The energy identity \cite[Thm. 5.5]{Li} shows that the rescaled
		fields on most normal fibres can be approximated by monopoles on $\R^3$. Since $D$ is bounded, the second moment bound
		allows most of the approximating monopoles to be chosen in a compact
		subset of $\mathcal M_Q$. We also obtain an $L^2$ bound for the
		horizontal derivatives over all fibres.
		
		\begin{Notation}
			In Fermi coordinates, set $z=my$ and write
			$(\tilde{A},\tilde{\Phi})$ for the pullback of $(A,\Phi/m)$
			under $(x,z)\mapsto\exp_x(z/m)$. Unless otherwise stated, integrals in $(x,z)$
			are taken with respect to $d\Vol_\Sigma dz$.
			Write $B_R(N\Sigma)=\{|z|<R\}$ and
			$A_R(N\Sigma)=\{R/2<|z|<R\}$ for the disk and annulus bundles
			in $N\Sigma$.
			
			Write $(\dot A_j,\dot\Phi_j)=((F_{\tilde{A}})_{j\alpha},
			\nabla_{\tilde{A},j}\tilde{\Phi})$ for the covariant horizontal
			variation of the connection and Higgs field restricted to a normal
			fibre. The quaternionic actions $I_1,I_2,I_3$ on pairs of adjoint valued
			1-forms and functions on the normal fibres induce the complex structures
			in (\ref{eqn:fueter-equation}).
		\end{Notation}


		\begin{prop}\label{prop:normal-profiles}
			Assume $\sup_m D<\infty$.
			For every fixed normal radius $R$,
			\begin{equation}\label{eqn:rescaled-horizontal-variation-bound}
				\limsup_{m\to\infty}\int_\Sigma\int_{B_R}\sum_j\bigl(|\dot A_j|^2+|\dot\Phi_j|^2\bigr) d z d\Vol_\Sigma\leq C,
			\end{equation}
			where $C$ is independent of $R$. In $L^2(B_R(N\Sigma))$,
			\begin{equation}\label{eqn:approximate-fueter-equation}
				\begin{cases}
					\sum_{j=1}^3 I_j(\dot A_j,\dot\Phi_j)\to0,
					&\text{Calabi-Yau case},\\
					(\dot A_0,\dot\Phi_0)-\sum_{j=1}^3 I_j(\dot A_j,\dot\Phi_j)\to0,
					&G_2\text{ case}.
				\end{cases}
			\end{equation}
			For every $\delta>0$, there are measurable good sets
			$\mathcal G_m^\delta\subset\Sigma$ such that
			\[
			\Vol(\Sigma\setminus\mathcal G_m^\delta)\leq\delta+o(1).
			\]
			Writing $(\tilde{A}_x,\tilde{\Phi}_x)$ for the restriction to the
			normal fibre over $x$, for every fixed $R<\infty$ and integer $k\geq0$,
			\[
			\sup_{x\in\mathcal G_m^\delta}
			\inf_{\substack{[(a,\phi)]\in \mathcal M_Q\\
					g\in C^\infty(B_R,SU(2))}}
			\norm{g\cdot(\tilde{A}_x,\tilde{\Phi}_x)
				-(a,\phi)}_{C^k(B_R)}\to0.
			\]
			Here we identify the normal fibres with $\R^3$ using local orthonormal frames. The approximating monopoles may be
			chosen in a rotation invariant compact subset of $\mathcal M_Q$
			depending on $\delta$ and $\sup_m D$.
		\end{prop}

		\begin{proof}
			\noindent\emph{Step 1: Horizontal variation.}\par\nopagebreak
			
			We recall from Cor. \ref{cor:reference-energy} that,
			on $T_{r_0}(\Sigma)$,
			\begin{gather}
				\begin{split}
					&\int\Bigl\{|(F_\Phi-f)^{tn}|^2+|(F_\Phi-f)^{tt}|^2+|d^tu|^2\\
					&\qquad+|PF^{tn}|^2+|PF^{tt}|^2+|P\nabla^t\Phi|^2\Bigr\} d\Vol_M
					\leq\frac{C}{m},
				\end{split}
				\label{eqn:mass-scale-horizontal-relative-energy}\\
				\int|y|^2\left\{\left|F_A-\frac{\Phi}{|\Phi|}f\right|^2
				+|du|^2+|P\nabla_A\Phi|^2\right\} d\Vol_M\leq C/m.
				\label{eqn:mass-scale-weighted-relative-energy}
			\end{gather}
			The definition of $\mathcal E$ bounds the LHS of
			(\ref{eqn:mass-scale-weighted-relative-energy}) by
			\[
			Cr_0^2\mathcal E+C\int_{T_{r_0}}|y|^2
			(|du|^2+|P\nabla_A\Phi|^2)d\Vol_M\leq C/m,
			\]
			where the last inequality follows from
			(\ref{eqn:weighted-relative-scalar}),
			(\ref{eqn:relative-horizontal-control}) and Cor. \ref{cor:reference-energy}.
			For every fixed $R$, (\ref{eqn:mass-scale-horizontal-relative-energy}) and the
			boundedness of $f^{tn}$, $f^{tt}$ and $d^th$ give
			\[
			\int_{T_{R/m}}(|F^{tn}|^2+|F^{tt}|^2+|\nabla^t\Phi|^2)d\Vol_M
			\leq C/m+C_R/m^3.
			\]
			Upon the dilation $z=my$, this implies
			(\ref{eqn:rescaled-horizontal-variation-bound}).
			
			We now derive (\ref{eqn:approximate-fueter-equation}) from the $G_2$
			(resp. Calabi--Yau) monopole equation.
			In orthonormal frames compatible with the calibration, we have
			\[
			\sum_{j=1}^3 I_j(F_{j\alpha},\nabla_{A,j}\Phi)
			=\begin{cases}
			0,&\text{Calabi-Yau case},\\
			(F_{0\alpha},\nabla_{A,0}\Phi),&G_2\text{ case}.
			\end{cases}
			\]
			In the Calabi-Yau case, the scalar component is the primitivity
			condition $F_A\wedge\omega^2=0$, and the three 1-form components
			are the tangential components of the Calabi--Yau monopole equation.
			In the $G_2$ case, all four components come from the tangential components of the
			$G_2$ monopole equation.

			We now compare the ambient metric orthogonal splitting with the
			horizontal splitting of $N\Sigma$. By
			(\ref{eqn:fermi-metric}), the horizontal lifts differ from their
			orthogonal projections by normal vectors of size $O(R^2/m^2)$.
			After rescaling, (\ref{eqn:rescaled-horizontal-variation-bound}),
			(\ref{eqn:curvature-energy-on-compact-sets}) and the $G_2$ (resp. Calabi--Yau)
			monopole equation bound the resulting error by $O_R(m^{-1})$ in $L^2(B_R(N\Sigma))$,
			proving (\ref{eqn:approximate-fueter-equation}).

			\noindent\emph{Step 2: Compactness on most fibres.}\par\nopagebreak
			
			Apply the monopole extraction and energy identity in
			\cite[Thm. 5.5 and its proof]{Li} on the normal fibres of $\Sigma$.
			Except on a subset of $\Sigma$ of volume $o(1)$, the rescaled fields admit smooth
			approximation by monopoles of mass one and charge at most $Q$ near
			the curvature concentration regions. By a diagonal choice, these
			approximations hold on balls of radius $R_m$ in the rescaled coordinates
			$z=my$, with $R_m\to\infty$ and errors tending to zero in every fixed
			$C^k$ norm. The corresponding radius before rescaling is $R_m/m$.
			The monopole bubbles account for the full limiting normal energy $2\pi Q$.
			
			The definition of $D$ and Chebyshev's inequality allow us to discard
			a further set of volume at most $\delta$ so that
			\[
			\int_{B_{mr_0}}\chi_{r_0}(z/m)^2|z|^2
			|\nabla_{\tilde A}^n\tilde\Phi|_\kappa^2dz
			\leq C\delta^{-1}\sup_m D^2.
			\]
			Here $|\cdot|_\kappa^2$ is
			defined by the Hessian of $v\mapsto\kappa(|v|)$ at $v=\tilde\Phi$.
			Let $\mathcal G_m^\delta\subset\Sigma$ denote the set of remaining base points.
			Then $\Vol(\Sigma\setminus\mathcal G_m^\delta)\leq\delta+o(1)$.
			
			Taubes' estimates recalled in Section \ref{sect:monopoles-r3}
			place the monopole clusters in balls of uniformly bounded radius.
			The boundary flux estimate in (\ref{eqn:monopole-clusters}) also gives
			$\int_{B_j}|\nabla_a\phi|_\kappa^2dz\geq\pi q_j$, since
			$\kappa(s)=s$ near the boundary. In particular, integrating
			$|p_j|^2\leq2|z|^2+2r_j^2$ over these balls yields
			\begin{equation}\label{eqn:monopole-centres-second-moment}
			\sum_jq_j|p_j|^2\leq C_Q\left(1+\int_{\R^3}|z|^2
			|\nabla_a\phi|_\kappa^2dz\right).
			\end{equation}
			On each cluster ball $B_j$ where the fields are smoothly approximated
			by a monopole, we have
			$\int_{B_j}|\nabla_{\tilde A}^n\tilde\Phi|_\kappa^2dz\geq c q_j$.
			The same computation, using the uniform radius bound and the
			second moment bound, gives
			$\sum_jq_j|p_j|^2\leq C_Q(1+\delta^{-1}\sup_m D^2)$ for
			$x\in\mathcal G_m^\delta$.
			The energy identity and (\ref{eqn:monopole-clusters}) show that their
			charges add up to $Q$.

			Since the cluster centres remain uniformly bounded, a single ball on
			which the monopole approximation holds suffices: as $R_m\to\infty$,
			it contains all the cluster balls and every fixed $B_R(0)$. Their total charge is
			$Q$, so the approximating monopole has charge exactly $Q$ and no
			additional clusters.
			The compactness criterion in Section \ref{sect:monopoles-r3}
			therefore places these monopoles in a compact subset of $\mathcal M_Q$
			depending on $\delta$ and $\sup_m D$. Without loss of generality,
			this compact set is invariant under the $\SO(3)$ and $S^1$ actions.
			For every fixed $R$ and $k$, the rescaled fields differ,
			after gauge transformations, from monopoles in this compact set by
			$o(1)$ in $C^k(B_R)$, uniformly for $x\in\mathcal G_m^\delta$.
		\end{proof}


		\subsection{Framing on normal annuli}
		\label{sect:framing-normal-annuli}
		
		The monopole approximation in Prop. \ref{prop:normal-profiles} leaves
		the framing unspecified. The connection on the framing line bundle in
		Def. \ref{Def:monopole-framing} induces a reducible $SU(2)$ connection
		on $S(N\Sigma)$. Let $A_D$ denote its radial pullback to the punctured
		normal bundle.
		Radial parallel transport as in Lemma \ref{lem:dirac-framing}
		identifies the underlying Dirac model bundle with $L\oplus L^{-1}$.

		We construct an $SU(2)$ bundle
		isomorphism $\iota:L\oplus L^{-1}\to E$ over
		$\{0<|z|<mr_0\}\subset N\Sigma$, as follows.
		On a fixed normal sphere bundle in $T_{r_0}(\Sigma)$,
		Thm. \ref{thm:exterior-convergence} and the smooth dependence of the
		line bundle connection on $\Sigma$ give a bundle identification
		from $L\oplus L^{-1}$ to $E$. We extend this identification along
		normal rays by parallel transport with $A_D$ on $L\oplus L^{-1}$ and $A$
		on $E$, then dilate by $z=my$ to obtain $\iota$.

		In local trivializations, the covariant derivative of $\iota$ is
		\[
		\nabla\iota=d\iota+\tilde A\,\iota-\iota A_D.
		\]
		We denote the covariant derivatives of $\iota$ along the horizontal
		lifts defined by the normal bundle connection and along the normal fibres
		by $\nabla_\Sigma\iota$ and $\nabla_z\iota$, respectively.

		\begin{prop}\label{prop:framed-approximation}
			Fix $\delta>0$, and let $K\subset\mathcal M_Q$ and
			$\mathcal G_m^\delta$ be as in Prop. \ref{prop:normal-profiles}, with
			$K$ invariant under the $S^1$ action. The monopole approximations
			can be framed to match $\iota$: for every fixed $R>0$ and local
			trivialization over $U\subset\Sigma$,
			\begin{equation}\label{eqn:framed-monopole-approximation}
			\lim_{m\to\infty}\int_{U\cap\mathcal G_m^\delta}
			\inf_{q\in K}d_{2,R}((\tilde A_x,\tilde\Phi_x,\iota_x),q)^2
			\,d\Vol_\Sigma=0.
			\end{equation}
			Moreover, on the whole base, the identification $\iota$ satisfies
			\begin{equation}\label{eqn:framing-annular-derivative-bound}
				\limsup_{m\to\infty}
				R^{-3}\int_\Sigma\int_{A_R}
				\bigl(|\nabla_\Sigma\iota|^2+|z|^2|\nabla_z\iota|^2\bigr)
				d z d\Vol_\Sigma\leq C/R
			\end{equation}
			for every fixed sufficiently large $R$, with $C$ independent of $R$.
		\end{prop}

		\begin{proof}
			Pull back $A$ to $S(N\Sigma)\times(0,r_0)$ by
			$(x,\nu,\rho)\mapsto\exp_x(\rho\nu)$ and use the bundle
			identifications above. Then $A$ and $A_D$ have zero radial
			components, and $A_D$ is independent of $\rho$. Write $A(\rho)$
			for the restriction of $A$ to $S(N\Sigma)\times\{\rho\}$,
			viewed as a connection on the fixed bundle over $S(N\Sigma)$.
			Using the horizontal subbundle defined by the normal bundle connection,
			we equip $S(N\Sigma)$ with the orthogonal sum of the metric on $\Sigma$
			and the round metric on each fibre. The bounds
			(\ref{eqn:mass-scale-horizontal-relative-energy}) and
			(\ref{eqn:mass-scale-weighted-relative-energy}), together with the metric comparison
			in (\ref{eqn:fermi-metric}), give
			\begin{equation}\label{eqn:radial-curvature-error-bound}
			\int_0^{r_0}\rho^2
			\norm{\left(F_A-\frac{\Phi}{|\Phi|}f\right)
			(\partial_\rho,\cdot)}_{L^2(S(N\Sigma))}^2d\rho\leq\frac{C}{m}.
			\end{equation}
			
			For each fixed $0<\ell<r_0$, $A(\ell)$ converges in $C^\infty$
			to the restriction at radius $\ell$ of the limiting reducible
			connection $A_\infty$. This restriction differs from its Dirac
			framing connection by $O(\ell)$, as shown in the proof of
			Lemma \ref{lem:dirac-framing}. Since the framing connections
			vary smoothly with $\Sigma$, we obtain
			$\norm{A(\ell)-A_D}_{L^2(S(N\Sigma))}\leq C\ell+o_\ell(1)$
			as $m\to\infty$.
			For $0<\rho<\ell<r_0$, integration in the radial variable gives
			\[
			A(\rho)-A_D=A(\ell)-A_D
			-\int_\rho^\ell F_A(\partial_r,\cdot)\,dr.
			\]
			The leading Dirac term in the reference curvature $f$ satisfies
			$\iota_{\partial_r}(*_n d^n(r^{-1}))=0$. Thus Lemma
			\ref{lem:bounded-reference} bounds $f(\partial_r,\cdot)$ uniformly
			on $S(N\Sigma)$, and
			\[
			\left\|\int_\rho^\ell\frac{\Phi}{|\Phi|}
			 f(\partial_r,\cdot)\,dr\right\|_{L^2(S(N\Sigma))}
			\leq C(\ell-\rho)\leq C\ell.
			\]
			Splitting $F_A=(F_A-(\Phi/|\Phi|)f)+(\Phi/|\Phi|)f$ in the
			integral, (\ref{eqn:radial-curvature-error-bound}) and the Cauchy--Schwarz
			inequality give
			\[
			\norm{A(\rho)-A_D}_{L^2(S(N\Sigma))}
			\leq\frac{C}{\sqrt{m\rho}}+C\ell+o_\ell(1).
			\]

			Set $s=m\rho$ and consider $R/2\leq s\leq R$.
			Since $\iota^{-1}\nabla\iota=\iota^*\tilde A-A_D$,
			the preceding estimate gives, after pulling back to the unit sphere,
			\[
			\int_{S(N\Sigma)}\bigl(|\nabla_\Sigma\iota(x,s\nu)|^2
			+s^2|\nabla_z\iota(x,s\nu)|^2\bigr)\,dS\,d\Vol_\Sigma
			\leq\frac{C}{s}+C\ell^2+o_{\ell,R}(1),
			\]
			uniformly for $s\in[R/2,R]$. Integrating over the annulus with
			volume element $s^2ds\,dS\,d\Vol_\Sigma$, then letting
			$m\to\infty$ and $\ell\to0$, proves (\ref{eqn:framing-annular-derivative-bound}).
			
			Fix $R'>2R$ and take the monopole approximations of
			Prop. \ref{prop:normal-profiles} on $E|_{B_{2R'}}$.
			Radial parallel transport of their framings at infinity gives
			identifications $\iota^\prime:L\oplus L^{-1}\to E$ over
			$B_{2R'}\setminus\{0\}$. Since $Q\geq1$, the stabilizer of $A_D$ is $S^1$,
			acting diagonally on $L\oplus L^{-1}$. The Poincar\'e inequality
			applied to the $SU(2)$ bundle automorphism $(\iota^\prime)^{-1}\iota$ gives
			\[
			(R')^{-3}\inf_{\theta\in S^1}
			\norm{\iota-\iota^\prime\theta}_{L^2(A_{R'})}^2
			\leq\frac{C}{R'}\int_{A_{R'}}
			(|\nabla_z\iota|^2+|\nabla_z\iota^\prime|^2)\,dz.
			\]
			Since $K$ is $S^1$ invariant, we may choose the monopole framing
			so that its radial identification is $\iota^\prime\theta$, where
			$\theta$ minimizes the LHS. Radial parallel transport and the monopole
			approximation on $B_{2R'}$ from Prop. \ref{prop:normal-profiles} give
			\[
			R^{-3}\norm{\iota-\iota^\prime\theta}_{L^2(A_R)}^2
			\leq C (R')^{-3}\norm{\iota-\iota^\prime\theta}_{L^2(A_{R'})}^2+o_{R'}(1).
			\]
			By (\ref{eqn:framing-annular-derivative-bound}) and the monopole decay estimate
			$|\nabla_z\iota^\prime|\leq C_K|z|^{-2}+o_{R'}(1)$, the two inequalities
			above bound the limsup of the integral in (\ref{eqn:framed-monopole-approximation})
			by $C/R'+C_K/(R')^2$. Here we used that the $L^2(B_R)$ differences of
			the connections and Higgs fields tend to zero by
			Prop. \ref{prop:normal-profiles}. Letting $R'\to\infty$ proves the assertion.
		\end{proof}

		\subsection{$W^{1,2}$ limiting section}
		\label{sect:w12-limiting-section}
		
		We now extract the limiting section from the framed monopole
		approximations in Section \ref{sect:framing-normal-annuli}. The horizontal energy
		bound gives compactness over $\Sigma$ through distance functions,
		following the argument for vortices in \cite{LiOrriolsVortices}.
		
		Let $e_m^F$ and $e_m^\Phi$ be the rescaled energy densities
		defined in Thm. \ref{thm:convergence-alternative}.


		\begin{prop}\label{prop:framed-compactness}
		After passing to a subsequence, there is a $W^{1,2}$ section
		$\sigma$ of the framed monopole moduli bundle
		$\underline{\mathcal M}_Q$ with the following
		convergence properties. Write $(a_x,\phi_x)$ for a representative
		of $\sigma(x)$. For every fixed $R>0$ and integer $k\geq0$,
		\[
		\begin{aligned}
		d_{2,R}((\tilde A_x,\tilde\Phi_x,\iota_x),\sigma(x))&\to0,\\
		d_{C^k(B_R)}((\tilde A_x,\tilde\Phi_x),(a_x,\phi_x))&\to0
		\end{aligned}
		\quad\text{in measure on }\Sigma_0.
		\]
		Moreover, with respect to $d\Vol_{\Sigma_0}dz$ on $N\Sigma_0$,
		\begin{equation}\label{eqn:rescaled-energy-density-l1}
		e_m^F\to|F_{a_x}|^2,\qquad
		e_m^\Phi\to|\nabla_{a_x}\phi_x|^2
		\quad\text{strongly in }L^1.
		\end{equation}
		\end{prop}
		
		\begin{proof}
		Fix a sufficiently large radius $R$ and work in a local
		trivialization over a coordinate ball $U\subset\Sigma$.
		We shall apply Rellich compactness to the real valued functions
		\[
		x\longmapsto d_{2,R}((\tilde A_x,\tilde\Phi_x,\iota_x),q),
		\]
		where $q$ ranges over a countable dense family of framed monopoles
		in the local trivialization. The horizontal energy and the bound
		on the variation of $\iota$ control their $L^2$ derivatives on the
		whole base. Prop. \ref{prop:framed-approximation} then identifies
		the limit as a section of the framed monopole moduli bundle.

		To estimate the derivative of this distance in the horizontal direction $e_j$,
		identify the fibres of the normal bundle and the Dirac model bundle
		by parallel transport along the integral curves of $e_j$, and choose
		a gauge satisfying $\tilde A(e_j)=0$.
		In these identifications and gauge,
		\[
		\partial_j\tilde A_\alpha=(F_{\tilde A})_{j\alpha},\qquad
		\partial_j\tilde\Phi=\nabla_{\tilde A,j}\tilde\Phi.
		\]
		Hold $q$ fixed in these identifications, and write
		$\dot\iota_j=(\nabla_{e_j}\iota)\iota^{-1}$ for the framing variation.
		The distance to $q$ changes by at most the distance between the
		framed configurations, so
		\begin{equation}\label{eqn:framed-distance-derivative}
		|\partial_j d_{2,R}((\tilde A,\tilde\Phi,\iota),q)|^2
		\leq\norm{(\dot A_j,\dot\Phi_j)}_{L^2(B_R)}^2
		+R^{-3}\norm{\dot\iota_j}_{L^2(A_R)}^2.
		\end{equation}
		This estimate holds on every fibre. The integral of the RHS is
		bounded by (\ref{eqn:rescaled-horizontal-variation-bound}) and
		(\ref{eqn:framing-annular-derivative-bound}), hence
		\[
		\limsup_{m\to\infty}\int_U\sum_j
		|\partial_j d_{2,R}((\tilde A,\tilde\Phi,\iota),q)|^2
		\,d\Vol_\Sigma\leq C_{q,R}.
		\]

		Choose $\delta<\Vol(U)/4$. By
		(\ref{eqn:framed-monopole-approximation}) and compactness of $K$,
		each distance function is uniformly bounded in
		$L^2(U\cap\mathcal G_m^\delta)$. Since
		$\Vol(U\cap\mathcal G_m^\delta)\geq\frac{1}{2}\Vol(U)$ for large $m$,
		the Poincar\'e inequality and the derivative bound give \emph{uniform
		$W^{1,2}(U)$ bounds} for $d_{2,R}((\tilde A,\tilde\Phi,\iota),q)$.
		Rellich compactness and a diagonal argument give strong $L^2(U)$
		and pointwise convergence of the distance functions, first for $q$
		in the chosen countable dense family and hence for all $q$ by
		approximation.

		Since $\delta$ can be taken arbitrarily small and
		$\Vol(\Sigma\setminus\mathcal G_m^\delta)\leq\delta+o(1)$,
		for almost every $x$ we can choose a $\delta$ with
		$x\in\mathcal G_m^\delta$ for infinitely many $m$.
		By (\ref{eqn:framed-monopole-approximation}) and the diagonal choice above,
		there are then monopoles $q_m(x)$ in a compact subset of $\mathcal M_Q$
		satisfying, along these indices and simultaneously for every fixed
		integer radius $R$,
		\[
		d_{2,R}((\tilde A_x,\tilde\Phi_x,\iota_x),q_m(x))\to0.
		\]

		For each such $x$, we may pass to a further subsequence with
		$q_m(x)\to\sigma(x)$ in $\mathcal M_Q$.
		This subsequence may a priori depend on $x$.
		By continuity of $d_{2,R}$ on $\mathcal M_Q$,
		\[
		d_{2,R}((\tilde A_x,\tilde\Phi_x,\iota_x),q)
		\to d_{2,R}(\sigma(x),q)
		\]
		for every fixed $q$ along this further subsequence. But on the fixed
		subsequence, we already achieved pointwise convergence of these
		distance functions for all $q$ outside a fixed null set, so the limit
		$d_{2,R}(\sigma(x),q)$ is independent of the further subsequence.
		In particular, $\sigma(x)$ is uniquely determined by the fixed
		subsequence, since $q$ and $R$ are arbitrary. We thus
		obtain a well defined measurable section $\sigma$.
		Taking $q=\sigma(x)$ in the
		pointwise distance limit proves convergence in $d_{2,R}$ along the
		fixed subsequence.

		The local limits agree on overlaps and define $\sigma$ globally.
		Convergence of the approximating monopoles in $\mathcal M_Q$
		gives smooth convergence modulo gauge on bounded sets and convergence
		of the framing data $\iota$ on fixed annuli.
		Together with Prop. \ref{prop:normal-profiles} and
		(\ref{eqn:framed-monopole-approximation}), this proves the asserted
		convergences in measure for every fixed radius and every $k$.
		
		The field convergence and (\ref{eqn:fibrewise-energy-l1}) give
		convergence of the energy densities in measure on every bounded
		normal ball. By (\ref{eqn:curvature-energy-on-compact-sets}),
		(\ref{eqn:intermediate-energy-class}) and energy concentration along
		$\Sigma_0$, their integrals converge to $2\pi Q\Vol(\Sigma_0)$,
		which is also the integral of each limiting density. Hence the
		convergence is strong in $L^1$, which proves
		(\ref{eqn:rescaled-energy-density-l1}).

		To prove $W^{1,2}$ regularity, fix any compact subset
		$K\subset\mathcal M_Q$ and take $R$ sufficiently large.
		The $W^{1,2}$ distance function estimates imply that $\sigma$ is approximately
		differentiable almost everywhere
		\cite[Propositions 1.13 and 2.2]{ConventVanSchaftingen}.
		Lemma \ref{lem:finite-ball-moduli} with $\eta=1/2$ and weak lower
		semicontinuity give
		\[
		\begin{split}
		&\int_{\sigma\in K}|\nabla\sigma|^2d\Vol_{\Sigma_0}\\
		&\quad\leq4\liminf_{m\to\infty}\int_\Sigma\sum_j
		\left(\norm{(\dot A_j,\dot\Phi_j)}_{L^2(B_R)}
		+C_KR^{-3/2}\norm{\dot\iota_j}_{L^2(A_R)}\right)^2
		d\Vol_\Sigma\leq C.
		\end{split}
		\]
		The last inequality follows from
		(\ref{eqn:rescaled-horizontal-variation-bound}) and
		(\ref{eqn:framing-annular-derivative-bound}) for sufficiently large $R$ depending
		on $K$, with $C$ \emph{independent of $K$}.
		Since $K$ is arbitrary,
		$\int_{\Sigma_0}|\nabla\sigma|^2d\Vol_{\Sigma_0}\leq C$.
		By the second moment bound and Prop. \ref{prop:monopole-rotations},
		the difference between $\nabla\sigma$ and the derivatives of $\sigma$
		in local trivializations lies in $L^2$, so $\sigma\in W^{1,2}$.
		\end{proof}

		\begin{rmk}\label{rmk:radial-strong-convergence}
		Over a coordinate neighbourhood $U\subset\Sigma_0$, use the identifications
		$\iota$ from Section \ref{sect:framing-normal-annuli}, and write
		$(a_x,\phi_x)$ for $\sigma(x)$ in radial gauge. We claim
		$(\tilde A_x,\tilde\Phi_x)$ converge strongly to $(a_x,\phi_x)$ in
		$L^2(U\times A_R)$ for every fixed $R$.

		Indeed, fix $R'>2R$ and pull the restrictions at radius $R'$
		back to the unit sphere. By a similar argument to the proof of
		Prop. \ref{prop:framed-approximation},
		\[
		\begin{aligned}
		\limsup_{m\to\infty}\int_U
		\norm{\tilde A_x(R')-A_D}_{L^2(S^2)}^2\,d\Vol_{\Sigma_0}(x)
		&\leq\frac{C}{R'},\\
		\int_U\norm{a_x(R')-A_D}_{L^2(S^2)}^2\,d\Vol_{\Sigma_0}(x)
		&\leq\frac{C}{R'}.
		\end{aligned}
		\]
		On the good fibres, Prop. \ref{prop:framed-compactness} and
		Section \ref{sect:framing-normal-annuli} show that
		$(\tilde A_x,\tilde\Phi_x)$ is $C^1$-close to $(a_x,\phi_x)$ on
		$B_{2R'}\setminus B_{R/2}$ in a suitable gauge, and the framings are
		$L^2$-close in this gauge. Hence 
		 radial parallel transport
		propagates the closeness at $R'$ inward to $A_R$ in the identifications $\iota$.
		On the bad fibres, the radial integration formula bounds the squared
		$L^2$ error by the same boundary term and
		$C_{R,R'}\int_{U\setminus\mathcal G_m^\delta}\int_{R/2<|z|<R'}
		(|F_{\tilde A}^{nn}|^2+|F_{a_x}|^2)\,dz\,d\Vol_{\Sigma_0}$.
		By (\ref{eqn:rescaled-energy-density-l1}), this integral is uniformly small
		when the set of fibres has small measure. Thus, letting that measure tend
		to zero with $R'$ fixed, we obtain
		\[
		\limsup_{m\to\infty}\int_U
		\norm{\tilde A_x-a_x}_{L^2(A_R)}^2\,d\Vol_{\Sigma_0}(x)
		\leq\frac{C_R}{R'},
		\]
		with $C_R$ independent of $R'$. Letting $R'\to\infty$ proves convergence
		of the connections. The same comparisons give convergence of the Higgs
		fields, which is strong in $L^2$ since $|\tilde\Phi_x|,|\phi_x|\leq1$.
		\end{rmk}


		\subsection{The limiting equation}
		\label{sect:limiting-equation}
		
		We now pass (\ref{eqn:approximate-fueter-equation}) to the limit to
		identify the equation satisfied by $\sigma$.

		\begin{Notation}
		Over a coordinate neighbourhood $U\subset\Sigma_0$, use $\iota$
		and the reference connection $A_D$ fixed in Section
		\ref{sect:framing-normal-annuli}. Write $q=(a,\phi)$ for the representative
		of $\sigma$ in radial gauge. The reference data on $\Sigma_{a_m}$ converge smoothly
		to those on $\Sigma_0$; we suppress this dependence in the notation.
		\end{Notation}

		\begin{prop}\label{prop:limiting-fueter}
		The section $\sigma$ obtained in Prop. \ref{prop:framed-compactness}
		satisfies the Fueter equation (\ref{eqn:fueter-equation}) almost
		everywhere.
		\end{prop}
		
		\begin{proof}
		To pass (\ref{eqn:approximate-fueter-equation}) to the limit, we identify
		the pairings of the weak limits of the horizontal variations with
		tangent vectors in Coulomb gauge.

		\noindent\emph{Step 1: Identification of weak derivatives.}\par\nopagebreak

		Set $B_{m,j}=(\tilde A-A_D)(e_j)$. It represents
		$\nabla_j\iota$, so
		(\ref{eqn:framing-annular-derivative-bound}) bounds it in $L^2$ on fixed annuli.
		Both connections have zero radial component, and
		$\partial_r B_{m,j}=F_{\tilde A}(\partial_r,e_j)$.
		Radial integration and the Cauchy--Schwarz inequality therefore give,
		for a fixed sufficiently large $R$,
		\[
		\norm{B_{m,j}}_{L^2(U\times B_R)}^2
		\leq C_R\left(\norm{B_{m,j}}_{L^2(U\times A_{2R})}^2
		+\norm{F_{\tilde A}(\partial_r,e_j)}_{L^2(U\times B_{2R})}^2\right).
		\]
		The RHS is bounded by (\ref{eqn:rescaled-horizontal-variation-bound}) and
		(\ref{eqn:framing-annular-derivative-bound}). Passing to a subsequence, write
		\[
		B_{m,j}\rightharpoonup B_j,\qquad
		(\dot A_j,\dot\Phi_j)\rightharpoonup(\dot a_j,\dot\phi_j)
		\quad\text{weakly in }L^2.
		\]
		Let $\nabla^{\mathrm{ref}}$ be the derivative induced by the connection
		on $N\Sigma_0$ and $A_D$. Since $A_D$ has zero mixed curvature by
		Lemma \ref{lem:dirac-framing}, the curvature and covariant derivative
		identities give
		\begin{equation}\label{eqn:horizontal-variation-gauge-identity}
		\begin{aligned}
		\nabla_j^{\mathrm{ref}}(\tilde A_x,\tilde\Phi_x)
		&=(\dot A_j,\dot\Phi_j)+(\nabla_{\tilde A_x}B_{m,j},[\tilde\Phi_x,B_{m,j}]),\\
		\nabla_j^{\mathrm{ref}}(a,\phi)
		&=(\dot a_j,\dot\phi_j)+\mathcal D_qB_j.
		\end{aligned}
		\end{equation}
		The second identity holds distributionally on the whole of $U$ over
		any fixed normal annulus: the commutators pass to the limit
		by strong $L^2$ convergence of $(\tilde A_x,\tilde\Phi_x)$ from
		Remark \ref{rmk:radial-strong-convergence} and weak $L^2$ convergence
		of $B_{m,j}$.

		\noindent\emph{Step 2: The Fueter equation.}\par\nopagebreak

		Choose a smooth test function supported in $U$ and a smooth vector
		field on $\mathcal M_Q$ with compact support $K$. Along $\sigma$,
		let $k=(\dot a,\dot\phi)$ denote the global $L^2$ Coulomb
		representative on $\R^3$ of this vector field, multiplied by the
		test function. The derivative of $q$ in
		(\ref{eqn:horizontal-variation-gauge-identity}) represents $\nabla_j\sigma$
		in the framed gauge quotient. Its $L^2$ pairing with $k$ is therefore
		$\langle\nabla_j\sigma,k\rangle_{\mathcal M_Q}$.
		It remains to remove $\mathcal D_qB_j$ from the pairing.

		On the normal fibre, let $\eta_R$ equal one on $B_{R/2}$ and vanish
		outside $B_R$, with $|d\eta_R|\leq C/R$, and let $\chi_\varepsilon$
		vanish on $B_\varepsilon$ and equal one outside $B_{2\varepsilon}$,
		with $|d\chi_\varepsilon|\leq C/\varepsilon$. Since
		$\mathcal D_q^*k=0$, integration by parts gives
		\begin{equation}\label{eqn:coulomb-gauge-integration-by-parts}
		\begin{aligned}
		&\int_U\int_{\R^3}
		\langle\mathcal D_qB_j,\eta_R\chi_\varepsilon k\rangle
		\,dz\,d\Vol_{\Sigma_0}\\
		&\qquad=-\int_U\int_{\R^3}
		\langle B_j,\dot a(\nabla(\eta_R\chi_\varepsilon))\rangle
		\,dz\,d\Vol_{\Sigma_0}.
		\end{aligned}
		\end{equation}
		Step 1 and the bounds for $k$ near the origin and at infinity give
		an inner cutoff error of $O_K(\varepsilon^{1/2})$ and an outer
		cutoff error of $O_K(R^{-1/2})$.
		Letting $\varepsilon\downarrow0$ and $R\to\infty$ gives
		\begin{equation}\label{eqn:moduli-section-derivative-pairing}
		\int_U\int_{\R^3}\langle(\dot a_j,\dot\phi_j),k\rangle\,dz\,d\Vol_{\Sigma_0}
		=\int_U\langle\nabla_j\sigma,k\rangle_{\mathcal M_Q}d\Vol_{\Sigma_0}.
		\end{equation}

		Passing (\ref{eqn:approximate-fueter-equation}) to the weak limits and
		applying (\ref{eqn:moduli-section-derivative-pairing}) with $k$ and $I_jk$
		proves the weak formulation of the Fueter equation.
		\end{proof}

	\end{document}